\documentclass[12pt]{amsart}
\usepackage[a4paper,text={150.4mm,245.5mm},centering,
  headheight=12pt,headsep=6mm,footskip=12mm]{geometry}
\usepackage{amsmath,amssymb,amscd,amsthm}
\usepackage{xcolor}
\definecolor{citegold}{HTML}{966e09}
\usepackage[colorlinks=true,linkcolor=citegold,citecolor=citegold,urlcolor=citegold,breaklinks,pagebackref]{hyperref}
\renewcommand*{\backrefalt}[4]{\ifnum#1>0\relax$\uparrow$#2\fi}

\IfFileExists{needspace.sty}{\usepackage{needspace}}{\newcommand{\Needspace}[1]{}}

\makeatletter
\renewcommand{\subsection}{\@startsection{subsection}{2}%
  \z@{.7\linespacing\@plus.5\linespacing}{.35\linespacing}%
  {\normalfont\bfseries\raggedright}}
\renewcommand{\subsubsection}{\@startsection{subsubsection}{3}%
  \z@{.7\linespacing\@plus.5\linespacing}{.35\linespacing}%
  {\normalfont\bfseries\raggedright}}
\makeatother

\theoremstyle{definition}
\newtheorem{definition}{Definition}[section]
\newtheorem{example}[definition]{Example}
\newtheorem{construction}[definition]{Construction}

\theoremstyle{plain}
\newtheorem{maintheorem}{Theorem}

\newtheorem{theorem}[definition]{Theorem}
\newtheorem{proposition}[definition]{Proposition}
\newtheorem{lemma}[definition]{Lemma}
\newtheorem{corollary}[definition]{Corollary}

\newtheorem*{theorem*}{Theorem}
\newtheorem*{lemma*}{Lemma}

\theoremstyle{remark}

\newtheorem*{remark*}{Remark}
\newtheorem*{Ac}{Acknowledgement}
\newtheorem*{AIdisclosure}{AI disclosure}

\def\C{\mathbb{C}}
\def\R{\mathbb{R}}
\def\Z{\mathbb{Z}}
\def\A{\mathbb{A}}

\def\GL{\mathrm{GL}}
\def\PGL{\mathrm{PGL}}
\def\SL{\mathrm{SL}}

\def\SO{\mathrm{SO}}
\def\GSO{\mathrm{GSO}}

\def\Sp{\mathrm{Sp}}
\def\GSp{\mathrm{GSp}}
\def\Spin{\mathrm{Spin}}
\def\PGSO{\mathrm{PGSO}}
\def\PGSp{\mathrm{PGSp}}

\def\Cc{C_c^{\infty}}

\DeclareMathOperator{\diag}{diag} 

\DeclareMathOperator{\Res}{Res}
\DeclareMathOperator{\Hom}{Hom}
\DeclareMathOperator{\Aut}{Aut}

\DeclareMathOperator{\Cent}{Cent}
\DeclareMathOperator{\Ad}{Ad}
\DeclareMathOperator{\Std}{Std}
\DeclareMathOperator{\tr}{tr}
\DeclareMathOperator{\Int}{Int}

\newcommand{\fa}{\mathfrak{a}}

\newcommand{\fh}{\mathfrak{h}}

\newcommand{\bS}{\mathbb{S}}

\newcommand{\cE}{\mathcal{E}}
\newcommand{\cF}{\mathcal{F}}
\newcommand{\cG}{\mathcal{G}}
\newcommand{\cH}{\mathcal{H}}
\newcommand{\cI}{\mathcal{I}}
\newcommand{\cJ}{\mathcal{J}}

\newcommand{\cL}{\mathcal{L}}
\newcommand{\cM}{\mathcal{M}}

\newcommand{\cR}{\mathcal{R}}

\newcommand{\cT}{\mathcal{T}}

\newcommand{\bfa}{\mathbf{a}}

\numberwithin{equation}{section}
\newcommand{\disc}{\mathrm{disc}}

\newcommand{\temp}{\mathrm{temp}}

\newcommand{\rG}{\mathrm{G}}
\newcommand{\mbf}[1]{\mathbf{#1}}
\newcommand{\mrm}[1]{\mathrm{#1}}

\newcommand{\GSpin}{\mathrm{GSpin}}

\newcommand{\Norm}{\mathrm{Norm}}

\newcommand{\Trans}{\mathrm{Trans}}

\title{Twisted endoscopy and triality}
\author{Wee Teck Gan}
\address[Wee Teck Gan]{Department of Mathematics, National University of Singapore,\newline 10 Lower Kent Ridge Road, Singapore 119076}
\email{matgwt@nus.edu.sg}

\author{Sug Woo Shin}
\address[Sug Woo Shin]{Department of Mathematics, UC Berkeley,\newline Berkeley, CA 94720, USA\newline Korea Institute for Advanced Study, Seoul 02455, Republic of Korea}
\email{sug.woo.shin@berkeley.edu}

\author{Yugo Takanashi}
\address[Yugo Takanashi]{Department of Mathematics, Graduate School of Science,\newline Kyoto University, Kitashirakawa Oiwake-cho, Sakyo-ku, Kyoto 606-8502, Japan}
\email{takanashi.yugo.7s@kyoto-u.ac.jp}
\date{}

\begin{document}

\maketitle
\setcounter{tocdepth}{2} 
\tableofcontents
\bigskip

\section*{Introduction}
This paper serves as the initiation of our project to establish an endoscopic classification for the exceptional group $\rG_2$ over a number field $F$. The ultimate goal of this project is thus to provide a classification of the automorphic discrete spectrum of $\rG_2$ in terms of the automorphic spectra of general linear groups, using Arthur parameters ($A$-parameters).
In particular, since one has a natural embedding of  Langlands dual groups
\begin{align*}
  f\colon \rG_2^{\vee} = \rG_2(\C) \longrightarrow \GL_7(\C) = \GL_7^{\vee},
\end{align*}
one expects to classify the automorphic discrete spectrum of $\rG_2$ in terms of the automorphic spectrum of $\GL_7$.  A first step would naturally be the construction of the weak functorial transfer associated with $f$, after which one would need to identify its image and to understand its fibers.

\vskip 5pt

For the case of symplectic, orthogonal and unitary groups which are quasi-split, such an endoscopic classification has been established by Arthur \cite{Arthur2013-EndoscopicClassificationRepresentations} and Mok \cite{Mok2015-EndoscopicClassificationRepresentationsQuasiSplitUnitaryGroups}, via the theory of twisted endoscopy and the stabilization of the twisted trace formula for the outer automorphism of $\GL_N$.
 Our approach for the case of $\rG_2$ will be via the theory of twisted endoscopy for the triality automorphism $\theta$ of the adjoint group $\PGSO_8$ of type $D_4$. Indeed, as computed in \cite[Proposition 3.2]{Gan2026-TrialityAdjointLiftingGL3}, the twisted space $\PGSO_8 \rtimes \theta$ has three elliptic endoscopic groups: $\rG_2$, $\SO_4$ and $\SL_3$. Hence, by the stabilization of the twisted trace formula for $\PGSO_8 \rtimes \theta$, its discrete part is expressed in terms of the stable distributions on these three groups. This should allow one to understand the automorphic discrete spectrum of $\rG_2$ in terms of the $\theta$-invariant part of the automorphic spectrum of $\PGSO_8$,  which can in turn be related to the automorphic spectrum  of $\GL_8$ via the morphisms of Langlands dual groups
\begin{align*}
  \begin{CD}
    \Spin_8(\C) @>>> \SO_8(\C) @>>> \GL_8(\C) \\
    @| @| @| \\
    \PGSO_8^{\vee} @. \SO_8^{\vee} @. \GL_8^{\vee}
  \end{CD}
\end{align*}
 Here the transfer associated to the first map is just the pullback of automorphic forms from $\PGSO_8$ to $\SO_8$, whereas the second is the transfer from $\SO_8$ to $\GL_8$ due to Arthur.  It is expected that the automorphic representations of $\GL_8$ which intervene in this description will contain the trivial representation (of $\GL_1$) as an isobaric summand, from which one can then extract the desired transfer to $\GL_7$. 
\vskip 5pt

From the above brief  (and optimistic) discussion, it should be clear to the reader  that our project will involve a detailed study of the stabilization of the twisted trace formula for $\PGSO_8 \rtimes \theta$ and the stable trace formulae of the twisted endoscopic groups.  We will however not be starting from ground zero. Indeed,  there has been much work on various aspects of the local and global representation theory of $\rG_2$ in recent years, which we shall use as important ingredients  for our project. Let us briefly mention some of these here:
\vskip 5pt

\begin{itemize}
\item[(i)]  Local Langlands correspondence (LLC): An LLC for $\rG_2$ over a $p$-adic field $F$ has been established in \cite[Main Theorem]{GanSavin2023-LocalLanglandsConjectureG2} using exceptional theta correspondence.    
This LLC provides a classification of irreducible smooth representations of $\rG_2(F)$ in terms of enhanced $L$-parameters, and can be uniquely characterized in various ways.  
 In a recent preprint \cite[Theorem 31.1(1)]{takanashi2026endoscopicdescriptionlocallanglands} by the third author, the expected endoscopic character relations for the $L$-packets constructed in \cite{GanSavin2023-LocalLanglandsConjectureG2} were established for generic $L$-parameters, thus bringing the LLC for $\rG_2$ to a very satisfactory state.
\vskip 5pt

\item[(ii)]  Global $L$-parameters: in the global setting, the exceptional theta correspondence also allows one to construct the functorial lifting of globally generic cuspidal representations from $\rG_2$ 
to $\GL_7$. Extending earlier work of Hundley--Liu \cite{HundleyLiu2023-AutomorphicDescentGL7G2}, the first author and Lapid have characterized the image of this lifting in terms of analytic properties of the exterior cube $L$-function of $\GL_7$. This provides us with the anticipated notion of global generic $A$-parameters for $\rG_2$, i.e., those with trivial Arthur $\SL_2$.

\vskip 5pt

\item[(iii)]  Non-generic $A$-packets: going further back in time,  the non-generic $A$-parameters of $\rG_2$ have been classified and described in \cite{GanGurevich2006-NontemperedAPacketsG2LiftingsSL2}. Moreover, all but one family (the so-called long root $A$-parameters) of the associated $A$-packets have been constructed using various theta correspondences, with the anticipated Arthur multiplicity formula established (see for example \cite{GanGurevichJiang2002-CubicUnipotentArthurParametersMultiplicitiesSquareIntegrableAutomorphicForms,Gan2005-MultiplicityFormulaCubicUnipotentArthurPackets,GanGurevich2006-NontemperedAPacketsG2LiftingsSL2}). In a recent preprint of the third author \cite[Definition 12.1 and Theorem 12.3]{Takanashi2026-ArthurPacketsG2PadicFields}, all the local $A$-packets (at least over $p$-adic fields) have been defined  and the anticipated endoscopic character relations verified. 

\vskip 5pt

\item[(iv)]  Stable trace formula: A systematic study of the stable trace formula of $\rG_2$ has been initiated in \cite{takanashi2026endoscopicdescriptionlocallanglands}, leading in particular to the
proof of  the  endoscopic character relations mentioned in (i) and (iii)  above.  The Arthur multiplicity formula for some endoscopic $L$-packets of $\rG_2$ was also established there. 
For our project, we will need to complete this study of the stable trace formula of $\rG_2$ (as well as $\SO_4$ and $\SL_3$).
 \vskip 5pt

\item[(v)]  Triality: The first author initiated the study of the stabilization of the twisted trace formula for triality in \cite{Gan2026-TrialityAdjointLiftingGL3}.  The main application pursued there is the weak adjoint lifting from $\GL_3$ to $\GL_8$, exploiting the fact that $\SL_3$ is an endoscopic group of $\PGSO_8 \rtimes \theta$. 
\end{itemize}

\vskip 5pt

In this paper, we continue this study of triality and lay some more groundwork that we will need later. Let us give a summary of our main results.
\vskip 5pt

When applying the stabilization of the twisted trace formula to prove functorial transfer, one encounters the issue of potential cancellation of the contributions from different twisted endoscopic groups. 
 In \cite{Arthur2013-EndoscopicClassificationRepresentations}, Arthur proved global and local vanishing theorems which ensure that such undesirable cancellation does not happen under certain nonnegativity hypotheses.
 However, the statement and proof of these results were written in the setting of twisted endoscopy for the outer automorphism of $\GL_N$.  
 Though it may be clear to experts that the same statement and proof should extend to the twisted spaces considered here, we find it necessary to write down a precise statement and verify the details of the proof. 
 In particular,  the first main result of this paper is:  
   \vskip 5pt
 
 \begin{maintheorem}\label{T:main1}
  Let $F$ be a local field of characteristic $0$ or a number field.
  Let $G$ be a quasi-split connected reductive group over $F$ and let $\theta$ be an $F$-automorphism of finite order preserving an $F$-pinning of $G$.
  Let $K\widetilde G$ be the $K$-space associated to the twisted space $\widetilde G = G \rtimes \theta$ as in Definition~\ref{notation:K-space}.
  If $F$ is a local field, then the analogue of \cite[Lemma 3.5.2]{Arthur2013-EndoscopicClassificationRepresentations} holds for $K\widetilde G$.
  If $F$ is a number field, then the analogue of \cite[Proposition 3.5.1]{Arthur2013-EndoscopicClassificationRepresentations} holds for $K\widetilde G$.
 \end{maintheorem}
 \vskip 5pt
 
 \noindent   As the precise statement is rather technical, we refer the reader to Theorems~\ref{theorem:Arthur-3.5.2} and \ref{theorem:Arthur-3.5.1} below, and content ourselves with the impressionistic statement here.
In Section~\ref{section:notation}, we fix the notation and assumptions for twisted endoscopy and recall the definitions of elliptic triples and elliptic characters.
In Section~\ref{section:vanishing}, we use the description of the image of local twisted endoscopic transfer in \cite[I.4]{MoeglinWaldspurger2016-StabilisationFormuleTracesTordue1} and the local spectral theory of \cite{MoeglinWaldspurger2018-FormuleTracesLocaleTordue}.
The local and global vanishing theorems are proved in Sections~\ref{subsection:local} and~\ref{subsection:global}, respectively.

 \vskip 5pt

 In Section~\ref{section:triality}, we specialize to the case of twisted endoscopy for a triality automorphism $\theta$ of $G = \PGSO_8$.
 We use the notion of a weak lift in Definition~\ref{definition:weak-lift} below.
 As an application of the vanishing theorems above, we show the following theorem (which is Theorem~\ref{theorem:weak-lifting} in Section~\ref{subsection:weak-liftings}).
 \vskip 5pt
 
 \begin{maintheorem}\label{T:main2}
  Let $H$ be an elliptic endoscopic group of the twisted space $\widetilde G = G \rtimes \theta$ with endoscopic embedding $\iota_H^G$.
  Then, every discrete automorphic representation of $H(\A_F)$ has a weak lift to $G_z(\A_F)$ with respect to $\iota_H^G$ for some component $\widetilde G_z = G_z \rtimes \theta_z$ of the global $K$-space of $\widetilde G$.
 \end{maintheorem}
\vskip 5pt

In Section~\ref{subsection:endoscopic}, we first construct the weak lifts to $G$ from the proper Levi subgroups and proper elliptic endoscopic groups of $H$ on a case-by-case basis.
In Section~\ref{subsection:weak-liftings}, we use these weak lifts and Theorem~\ref{theorem:Arthur-3.5.1} to prove Theorem~\ref{theorem:weak-lifting}.
For classical groups, the corresponding argument proceeds by a systematic induction as in \cite[Section 3.5]{Arthur2013-EndoscopicClassificationRepresentations} and \cite[Section 2.5]{Shin2024-WeakTransferClassicalGroupsGeneralLinearGroups}.
In the case of triality, however, the sporadic nature of the geometry of exceptional groups precludes such an induction and necessitates the case-by-case treatment of Section~\ref{subsection:endoscopic}.
\vskip 5pt

In Section~\ref{subsection:lifts}, we deduce the weak transfer to $\GL_8$ by applying Proposition~\ref{proposition:orthogonal-standard-transfer}.
Let us highlight two applications of Corollary~\ref{corollary:endoscopic-standard-weak-lift}.
\vskip 5pt

\paragraph{\textbf{When $H = \rG_2$.}} Corollary~\ref{corollary:endoscopic-standard-weak-lift} gives the weak transfer of discrete automorphic representations of $\rG_2$ to $\GL_8$, extending the previously known case of globally generic cuspidal representations. This weak transfer is the first step of our envisioned endoscopic classification. If a cuspidal representation $\pi$ of $\rG_2$ transfers to $\Pi$ on $\GL_8$, then one has the (partial)  $L$-function identity:
\begin{align*}
  L^S(s, \Pi, \mathrm{std}) = \zeta^S(s) \cdot L^S(s, \pi, \mathrm{std}),
\end{align*}
where the last $L$-function is the degree $7$ standard $L$-function for $\rG_2$. To obtain the weak lift of $\pi$ to $\GL_7$, it suffices to show that $L^S(s, \pi, \mathrm{std})$ is holomorphic and nonzero at $s = 1$.
Indeed, the displayed identity then gives a pole of $L^S(s, \Pi, \mathrm{std})$ at $s = 1$.
Removing the resulting trivial isobaric summand of $\Pi$ gives the transfer of $\pi$ to $\GL_7$.

\vskip 5pt

\paragraph{\textbf{When $H = \SL_3$}.}  Corollary~\ref{corollary:GL3-unitary-adjoint-weak-lift} gives the weak adjoint lift of cuspidal automorphic representations of $\GL_3$ to $\GL_8$. Recall that this adjoint lifting has been shown in  \cite[Theorem 7.2]{Gan2026-TrialityAdjointLiftingGL3} (using the stabilization of the twisted trace formula for triality) for those cuspidal representations of $\GL_3$ with at least one discrete series local component. This local hypothesis was imposed there precisely to avoid undesirable cancellation with the contributions from the other twisted endoscopic groups (namely $\rG_2$ and $\SO_4$). The proof in the general case was sketched in \cite[Section 7.4]{Gan2026-TrialityAdjointLiftingGL3}, assuming a generalization of \cite[Proposition 3.5.1]{Arthur2013-EndoscopicClassificationRepresentations} and the weak lifts constructed in Proposition~\ref{proposition:known-PGSO8-lifts}.
Thus, we obtain the weak adjoint lifting for $\GL_3$ in full generality. 

\vskip 5pt

\paragraph{\textbf{On stabilization of twisted trace formulas and endoscopic classification}.}
The stabilization of the twisted trace formula and the
endoscopic classification used below are now unconditional
in the number-field setting.
Halleck-Dub\'e's results on the weighted fundamental lemma
and the nonstandard weighted fundamental lemma remove the
corresponding hypotheses in the stabilization of
M{\oe}glin--Waldspurger; see
\cite[Theorems 1.1 and 1.4, Section 1.14, p.~15]{HalleckDube2026-WeightedFundamentalLemmaNonSplitGroups}.

The work of Atobe--Gan--Ichino--Kaletha--Minguez--Shin
\cite[p.~5]{atobe2026localintertwiningrelationscotempered}
supplies the local inputs previously assumed in the inductive proofs of
Arthur \cite{Arthur2013-EndoscopicClassificationRepresentations} and
Mok \cite{Mok2015-EndoscopicClassificationRepresentationsQuasiSplitUnitaryGroups}.
In particular, the endoscopic classification of quasi-split classical
groups over number fields is unconditional.
We use the weak transfer from special orthogonal groups in Section~\ref{subsection:lifts}.

\section{Notation and assumptions}\label{section:notation}

For twisted endoscopy, we follow \cite[I.1--I.4]{MoeglinWaldspurger2016-StabilisationFormuleTracesTordue1}.
For the local spectral theory, we follow \cite[Chapter 1]{MoeglinWaldspurger2018-FormuleTracesLocaleTordue}.

\subsection{Twisted spaces and Levi subspaces}\label{subsection:local-notations}

Let $F$ be a local field of characteristic $0$, let $W_F$ be its Weil group, and let $\Gamma_F$ be its absolute Galois group.
Let $G$ be a connected reductive group over $F$ with complex dual group $\widehat G$, and let $\widetilde G$ be a twisted space under $G$ over $F$ as in \cite[I.1.1]{MoeglinWaldspurger2016-StabilisationFormuleTracesTordue1}.
We write $G_{\mathrm{sc}}$ for the simply connected cover of the derived group of $G$.
As in \cite[I.1.5]{MoeglinWaldspurger2016-StabilisationFormuleTracesTordue1}, we assume that $\widetilde G(F) \ne \varnothing$ and that the induced automorphism of the based root datum has finite order.
We write $\theta$ for the automorphism of $Z(G)$ induced by conjugation by any geometric point of $\widetilde G$.
Let $\bfa \in H^1(W_F,Z(\widehat G))$ and let $\omega$ be the character of $G(F)$ associated to $\bfa$ as in \cite[I.1.5, I.1.13]{MoeglinWaldspurger2016-StabilisationFormuleTracesTordue1}.
We assume that $\omega$ is unitary and trivial on $Z(G)(F)^\theta$.

For Levi subspaces of $\widetilde G$, we follow \cite[I.3.1]{MoeglinWaldspurger2016-StabilisationFormuleTracesTordue1}.
We denote by $\cL$ the set of $G(F)$-conjugacy classes of Levi subspaces of $\widetilde G$ defined over $F$.
For a Levi subspace $\widetilde M$ under $M$, let $A_{\widetilde M}$ be the maximal $F$-split torus in $Z(M)^\theta$, where $\widetilde M$ induces the action of $\theta$ on $Z(M)$.
We set $\fa_{\widetilde M} = X_*(A_{\widetilde M}) \otimes_{\Z} \R$ and write $\fa_{\widetilde M}^{\widetilde G}$ for its quotient by $\fa_{\widetilde G}$.
We also set
\begin{align*}
  W(\widetilde{M}) = \Norm_{G(F)}(\widetilde{M})/M(F).
\end{align*}

We assume that $\widetilde G$ is obtained by a pure inner twist from a component $\widetilde G^*$ of a quasi-split disconnected group with identity component $G^*$, as in \cite[Section 4.1]{Kaletha2022-LocalLanglandsConjecturesDisconnectedGroups}.
The pinning-preserving representative of $\widetilde G^*$ defines an $F$-point of $Z(\widetilde G^*)$ in the notation of \cite[I.1.2]{MoeglinWaldspurger2016-StabilisationFormuleTracesTordue1}.
Since conjugation by $G^*$ fixes its class, we obtain an $F$-point of $Z(\widetilde G)$.
For the twisted space $G \rtimes \theta$ we use the class of $\theta$.

\begin{construction}\label{construction:norm}
  We fix a $\Gamma_F$-stable pinning of $\widehat G$ with maximal torus $\widehat T$.
  We denote by $\widehat\theta$ the automorphism of $\widehat G$ preserving this pinning and dual to the action of $\widetilde G$ on the based root datum of $G$.
  We choose a norm $\|\cdot\|$ on $X_*(\widehat T) \otimes_{\Z} \R$ defined by a positive definite inner product invariant under the Weyl group $W(\widehat G,\widehat T)$, $\Gamma_F$, and $\widehat\theta$.

  For a Levi subgroup $L$ of an endoscopic group, let $X_F^*(L)$ be the group of $F$-rational characters of $L$, and let $\fa_L^* = X_F^*(L) \otimes_{\Z} \R$.
  After conjugating the embedding $\widehat L \hookrightarrow \widehat G$, we may assume that $Z(\widehat L)^0 \subset \widehat T$.
  Via the identification $\fa_L^* \simeq (X_*(Z(\widehat L)^0) \otimes_{\Z} \R)^{\Gamma_F}$, we obtain a norm on $\fa_L^*$ by restriction.
  Weyl invariance makes the restriction independent of the choice of conjugation into $\widehat T$.
\end{construction}

\subsection{\texorpdfstring{$K$-spaces}{K-spaces}}\label{subsection:K-spaces}

\begin{definition}\label{notation:K-space}
  Let $k$ be $\R$ or a number field.
  For $k = \R$, let $G$ and $\widetilde G$ be as in Section~\ref{subsection:local-notations}.
  For a number field $k$, let $G$ be a quasi-split connected reductive group over $k$ and let $\widetilde G = G \rtimes \theta$, where $\theta$ is a $k$-automorphism of finite order preserving a $k$-pinning of $G$.
  In both cases, we write $\theta$ for the action on $H^1(k, G)$ induced by conjugation by any element of $\widetilde G(k)$.
  We denote by $\pi_{\mathrm{sc}}$ the map $H^1(k, G_{\mathrm{sc}}) \to H^1(k, G)$ induced by $G_{\mathrm{sc}} \to G$.
  Following \cite[I.1.11, pp.~16--17]{MoeglinWaldspurger2016-StabilisationFormuleTracesTordue1} in the local case and \cite[VI.1.16, pp.~616--618]{MoeglinWaldspurger2016-StabilisationFormuleTracesTordue2} in the global case, we write the $K$-space over $k$ with base point $\widetilde G$ as
  \begin{align*}
    K\widetilde G = \bigsqcup_z \widetilde G_z, \qquad
    z \in \pi_{\mathrm{sc}}H^1(k, G_{\mathrm{sc}}) \cap H^1(k, G)^\theta,
  \end{align*}
  where $(G_z,\widetilde G_z)$ is the inner twist of $(G,\widetilde G)$ corresponding to $z$.
  For a local field $k \ne \R$, we put $K\widetilde G = \widetilde G$.
\end{definition}

\subsection{Endoscopic data}\label{subsection:endoscopic-data}

We return to the local setting of Section~\ref{subsection:local-notations}.

\begin{definition}\label{definition:endoscopic-data}
  We use the endoscopic data of \cite[I.1.5]{MoeglinWaldspurger2016-StabilisationFormuleTracesTordue1}, writing $\mbf{G'} = (G',\cG',\widetilde s,\xi)$ to indicate the $L$-embedding $\xi\colon \cG' \to {}^LG$.
  Here $G'$ is quasi-split, $\cG'$ is a split extension of $W_F$ by $\widehat{G'}$, and $\widetilde s \in \widehat G\widehat\theta$ is semisimple.
  In particular, $\xi(\widehat{G'}) = \Cent(\widetilde s,\widehat G)^0$ and $\Int(\widetilde s) \circ \xi = a \cdot \xi$ for a cocycle $a$ representing $\bfa$.
  We say that $\mbf{G'}$ is elliptic if $\xi(Z(\widehat{G'})^{\Gamma_F, 0}) = Z(\widehat{G})^{\Gamma_F, \widehat{\theta}, 0}$.

  We use equivalence of endoscopic data in the sense of \cite[I.1.5]{MoeglinWaldspurger2016-StabilisationFormuleTracesTordue1}.
  Thus, an equivalence from $\mbf{G'}_1$ to $\mbf{G'}_2$ is an element $g \in \widehat G$ such that $g\xi_1(\cG'_1)g^{-1} = \xi_2(\cG'_2)$ and $g\widetilde s_1g^{-1} \in \widetilde s_2 Z(\widehat G)$.
  Let $\cE(\widetilde G,\bfa)$ be the set of equivalence classes of endoscopic data, and let $\cE_{\mathrm{ell}}(\widetilde G,\bfa)$ be the subset of elliptic classes.
  We also use these symbols for chosen sets of representatives.
  We write $\Aut(\mbf{G'})$ for the group of equivalences from $\mbf{G'}$ to itself.
\end{definition}

\begin{construction}\label{construction:auxiliary-data}
  In \cite[I.1.7]{MoeglinWaldspurger2016-StabilisationFormuleTracesTordue1}, we take the image of the point of $Z(\widetilde G)(F)$ fixed in Section~\ref{subsection:local-notations} as the identity of $G'$.
  We recall that $\mbf{G'}$ is relevant for $(\widetilde G,\bfa)$ if there exist semisimple elements $\delta \in G'(F)$ and $\gamma \in \widetilde G(F)$ whose geometric conjugacy classes correspond, with $\gamma$ strongly regular in $\widetilde G$ \cite[I.1.8]{MoeglinWaldspurger2016-StabilisationFormuleTracesTordue1}.
  For each relevant datum $\mbf{G'}$, we choose unitary auxiliary data as in \cite[I.7.1]{MoeglinWaldspurger2016-StabilisationFormuleTracesTordue1}.
  We write $p\colon G'_1 \to G'$ for the central extension of \cite[I.2.1]{MoeglinWaldspurger2016-StabilisationFormuleTracesTordue1} and call $G'_1$ the auxiliary group.
  The kernel $C_1$ of $p$ is an induced torus with associated unitary character $\lambda_1$ of $C_1(F)$.
  These data give $L$-embeddings ${}^LG'_1 \leftarrow \cG' \xrightarrow{\xi} {}^LG$.

  As in \cite[I.2.4]{MoeglinWaldspurger2016-StabilisationFormuleTracesTordue1}, we take smooth functions $f_1$ on $G'_1(F)$ with compact support modulo $C_1(F)$ such that $f_1(ch) = \lambda_1(c)^{-1}f_1(h)$ for $c \in C_1(F)$ and $h \in G'_1(F)$.
  For two choices of auxiliary data, let $\lambda_{12}$ be the character of $(G'_1 \times_{G'} G'_2)(F)$ defined in \cite[I.2.5]{MoeglinWaldspurger2016-StabilisationFormuleTracesTordue1}.
  It is unitary by \cite[I.7.7]{MoeglinWaldspurger2016-StabilisationFormuleTracesTordue1}.
  We identify the spaces of test functions and their invariant and stable quotients by the isomorphisms of \cite[I.2.5]{MoeglinWaldspurger2016-StabilisationFormuleTracesTordue1}.
  We denote these spaces by $\Cc(\mbf{G'})$, $\cI(\mbf{G'})$, and $\mathcal{SI}(\mbf{G'})$, respectively.
  The invariant and stable quotients are taken modulo the kernels of the ordinary and stable orbital integrals, respectively, with the prescribed central character.

  Let $\pi_i$ be representations of $G'_i(F)$ on a common vector space such that $C_i(F)$ acts by $\lambda_i$ for $i = 1,2$.
  We identify $\pi_1$ and $\pi_2$ if, for all $(h_1,h_2) \in (G'_1 \times_{G'} G'_2)(F)$, we have
  \begin{align*}
    \pi_2(h_2) = \lambda_{12}(h_1, h_2)^{-1}\pi_1(h_1).
  \end{align*}
  By \cite[IV.2.1 and the remark there]{MoeglinWaldspurger2016-StabilisationFormuleTracesTordue1}, this gives an exact equivalence of categories over both archimedean and non-archimedean fields.
  We write $\Pi(\mbf{G'})$ for the resulting set of isomorphism classes of irreducible admissible representations with the prescribed character on $C_i(F)$.

  We fix one transfer factor and normalize the others so that the function relating the factors for $G'_i$ and $G'_j$ in \cite[I.2.5, pp.~35--38]{MoeglinWaldspurger2016-StabilisationFormuleTracesTordue1} takes the value $1$ at $(1,1)$.
  Hence, this function is the character $\lambda_{ij}$ on $(G'_i \times_{G'} G'_j)(F)$.
  These choices are consistent since $\lambda_{ij}\lambda_{jk} = \lambda_{ik}$ on the triple fiber product.
  Thus, $f_j(h_j) = \lambda_{ij}(h_i,h_j) f_i(h_i)$, and the inverse character on representations gives $\tr\pi_j(f_j) = \tr\pi_i(f_i)$ for the same quotient measure on $G'(F)$.

  For a Levi subgroup $L$ of $G'$, we put $L_1 = p^{-1}(L)$.
  Since $\lambda_1$ is unitary, the real exponent of an essentially tempered representation of $L_1(F)$ with central character $\lambda_1$ on $C_1(F)$ belongs to $\fa_L^*$ (see Section~\ref{subsection:langlands-R-groups}).
  We use the norm on this space defined in Construction~\ref{construction:norm}.
\end{construction}

We fix an $F$-pinning of each endoscopic group.
For each equivalence of data we use the isomorphism carrying one pinning to the other, as in \cite[I.2.6, p.~40, and I.3.2]{MoeglinWaldspurger2016-StabilisationFormuleTracesTordue1}.

\begin{construction}[Normalization of transfer factors]\label{construction:transfer-factor-normalization}
  Let $G$ be quasi-split and let $\widetilde G = G \rtimes \theta$.
  We fix an $F$-pinning of $G$ invariant under $\langle\theta\rangle$ and use the induced pinnings on the standard $\theta$-stable Levi subgroups.
  For a relevant endoscopic datum $\mbf{G'}$, let $T_0$ and $T'_0$ be the maximal tori in the pinnings of $G$ and $G'$, respectively.
  We fix a nontrivial additive character $\psi$ of $F$.
  For a matching pair $(\delta_1,\gamma) \in G'_1(F) \times \widetilde G(F)$, we use the Whittaker normalization of \cite[Section 5.3]{KottwitzShelstad1999-FoundationsTwistedEndoscopy} as corrected in \cite[(5.5.2)]{KottwitzShelstad2012-SplittingInvariantsSignConventionsEndoscopicTransfer}
  \begin{align*}
    \Delta_{\widetilde G,\mbf{G'},\psi}(\delta_1,\gamma)
    &= \epsilon_L(V_{\widetilde G,\mbf{G'}},\psi)
    (\Delta_{\mathrm I}^{\mathrm{new}})^{-1} \Delta_{\mathrm{II}} \Delta_{\mathrm{III}}^{-1},\\
    V_{\widetilde G,\mbf{G'}} &= (X^*(T_0) \otimes_{\Z} \C)^\theta - (X^*(T'_0) \otimes_{\Z} \C).
  \end{align*}
  Here $\epsilon_L$ is Langlands' local $\epsilon$-factor of the virtual $\Gamma_F$-representation $V_{\widetilde G,\mbf{G'}}$.
  We use $\Delta_{\mathrm I}^{\mathrm{new}}$ of \cite[Section 3.4]{KottwitzShelstad2012-SplittingInvariantsSignConventionsEndoscopicTransfer} and $\Delta_{\mathrm{II}}$ and $\Delta_{\mathrm{III}}$ of \cite[Sections 4.3 and 5.3]{KottwitzShelstad1999-FoundationsTwistedEndoscopy}.
  We omit $\Delta_{\mathrm{IV}}$ since we use the normalized orbital integrals of \cite[I.2.4]{MoeglinWaldspurger2016-StabilisationFormuleTracesTordue1}.

  In the unramified case with $\psi$ of conductor $\mathcal O_F$, we use the hyperspecial subspace of $\widetilde G$ and the hyperspecial subgroup of $G'_1$ associated to the pinnings.
  Since $V_{\widetilde G,\mbf{G'}}$ is unramified, $\epsilon_L(V_{\widetilde G,\mbf{G'}},\psi) = 1$ by \cite[(3.2.6), (3.4.6) and (3.6.1)]{Tate1979-NumberTheoreticBackground}.
  With the $a$- and $\chi$-data of \cite[I.6.2--I.6.3, p.~164]{MoeglinWaldspurger2016-StabilisationFormuleTracesTordue1}, we have $\Delta_{\mathrm I}^{\mathrm{new}} \Delta_{\mathrm{III}} = 1$ at the integral matching pair constructed there (see also \cite[I.2.2, p.~33, Remark (2)]{MoeglinWaldspurger2016-StabilisationFormuleTracesTordue1}).
  Hence, the two normalizations agree by uniqueness up to a scalar \cite[I.2.1, pp.~27--28]{MoeglinWaldspurger2016-StabilisationFormuleTracesTordue1}.
\end{construction}

We use the orbital integrals and compatible measures of \cite[I.2.4]{MoeglinWaldspurger2016-StabilisationFormuleTracesTordue1}.
We denote by $\cI(\widetilde G,\omega)$ the quotient of $\Cc(\widetilde G(F))$ by the subspace of functions whose $\omega$-twisted orbital integrals vanish at all strongly regular semisimple elements.
For a relevant datum $\mbf{G'}$, we have the transfer map of \cite[I.2.4--I.2.6]{MoeglinWaldspurger2016-StabilisationFormuleTracesTordue1}
\begin{align*}
  \Trans_{\mbf{G'}}^{\widetilde{G}}\colon \cI(\widetilde{G}, \omega) \to \mathcal{SI}(\mbf{G'})^{\Aut(\mbf{G'})}, \qquad f^{\widetilde{G}} \mapsto f^{\widetilde{G}}_{\mbf{G'}}.
\end{align*}

We shall also need the following notion of equivalence for endoscopic data attached to different Levi subspaces of $\widetilde G$.

\begin{definition}\label{definition:levi-endoscopic-data}
  A Levi endoscopic datum for $(\widetilde{G}, \bfa)$ is a pair $(\widetilde{M}, \mbf{M'})$ consisting of a Levi subspace $\widetilde{M}$ of $\widetilde{G}$ and an endoscopic datum $\mbf{M'}$ for $(\widetilde{M}, \bfa_{M})$, where $\bfa_{M}$ is the image of $\bfa$ under the natural map $H^1(W_F, Z(\widehat{G})) \to H^1(W_F, Z(\widehat{M}))$.
  The pair $(\widetilde M,\mbf{M'})$ is elliptic if $\mbf{M'}$ is elliptic, and relevant if $\mbf{M'}$ is relevant for $(\widetilde M,\bfa_M)$.
  As in \cite[I.3.2, pp.~58--59]{MoeglinWaldspurger2016-StabilisationFormuleTracesTordue1}, an equivalence of two such pairs is an element $g \in \widehat G$ carrying $\widehat{M_1}$ to $\widehat{M_2}$ and $\xi_1(\cM'_1)$ to $\xi_2(\cM'_2)$ by conjugation such that $g\widetilde s_1g^{-1} \in \widetilde s_2 Z(\widehat{M_2})$.
  Let $\cE_+(\widetilde G,\bfa)$ denote the set of equivalence classes of relevant elliptic pairs, and let $\Aut(\widetilde M,\mbf{M'})$ denote the group of equivalences from $(\widetilde M,\mbf{M'})$ to itself.
\end{definition}

\begin{construction}\label{construction:levi-map}
  Let $\mbf{G'} = (G',\cG',\widetilde s,\xi)$ be an endoscopic datum for $(\widetilde G,\bfa)$.
  Let $\cL_{\mbf{G'}} = \cL_{G'}$ be the set of $G'(F)$-conjugacy classes of Levi subgroups of $G'$ defined over $F$.
  For a representative $M'$, we choose a parabolic subgroup with Levi subgroup $M'$ to identify $\widehat{M'}$ with a Levi subgroup of $\widehat{G'}$.
  Following \cite[I.3.4]{MoeglinWaldspurger2016-StabilisationFormuleTracesTordue1}, we take the centralizers of $\xi(Z(\widehat{M'})^{\Gamma_F, 0})$ in $\widehat G$ and in ${}^LG$.
  We denote the centralizer in the dual group by $\widehat M$ and identify $\cM'$ with the intersection of the centralizer in the $L$-group with $\xi(\cG')$.

  We say that $M'$ is relevant if $\widehat M$ corresponds to a Levi subspace $\widetilde M$ over $F$ and the resulting elliptic endoscopic datum $\mbf{M'} = (M',\cM',\widetilde s,\xi_{M'})$ is relevant for $(\widetilde M,\bfa_M)$.
  Here $\xi_{M'}$ is the restriction of $\xi$.
  We write $\cL_{\mbf{G'}}^{\mathrm{rel}}$ for the subset of relevant classes in $\cL_{G'}$ and define
  \begin{align*}
    \cL_{\mbf{G'},+}\colon \cL_{\mbf{G'}}^{\mathrm{rel}}
    \longrightarrow \cE_+(\widetilde G,\bfa),
    \qquad M' \longmapsto (\widetilde M,\mbf{M'}).
  \end{align*}
  The class of $(\widetilde M,\mbf{M'})$ is independent of the representative $M'$ and of the parabolic used to embed $\widehat{M'}$.
  Two identifications with a fixed representative differ by an element of $\Aut(\widetilde M,\mbf{M'})$.
  On ordinary test functions the isomorphism of groups realizing an equivalence is itself determined only up to the action of $M'_{\mathrm{ad}}(F)$ by \cite[I.3.2]{MoeglinWaldspurger2016-StabilisationFormuleTracesTordue1}.

  For $f \in \cI(\mbf{G'})$, we denote by $f_{M'}$ the class of the normalized constant term along $M'_1 = p^{-1}(M')$ on the auxiliary group $G'_1$ as in \cite[I.3.1]{MoeglinWaldspurger2016-StabilisationFormuleTracesTordue1}.
  We use the same notation for the stable constant term.
  If $M'$ is relevant and $\phi \in \cI(\mbf{M'})$ is invariant under $\Aut(\widetilde M,\mbf{M'})$ and $M'_{\mathrm{ad}}(F)$, the equality $f_{M'} = \phi$ is independent of these choices.
  The same holds for the stable quotients.
  If $\mbf{G'}$ is relevant and $M'$ is not relevant, the condition $f_{M'} = 0$ in Definition~\ref{definition:endoscopic-function-spaces} means that the stable constant term along $M'_1$ vanishes.
  The identifications in Construction~\ref{construction:auxiliary-data} preserve this condition.
  For $x = (\widetilde L,\mbf{L'}) \in \cE_+(\widetilde G,\bfa)$, we define $\cL_{\mbf{L'},+}$ in the same way, taking the equivalence class of the resulting pair in $\cE_+(\widetilde G,\bfa)$.
\end{construction}

\subsection{Parabolic descent and transfer}\label{subsection:parabolic-descent}

We retain the local notation of Section~\ref{subsection:local-notations} and fix a minimal parabolic pair $(\widetilde P_0,\widetilde M_0)$.
Over $\R$, we take test functions on all the components of the $K$-space $K\widetilde G$ of Definition~\ref{notation:K-space}, and similarly for Levi subspaces.
Over $\C$, we use restriction of scalars to $\R$.
For a Levi subspace $\widetilde M$, we set $a_{\widetilde M}^{\widetilde G} = \dim \fa_{\widetilde M}^{\widetilde G}$.
We denote by $f_{\widetilde M,\omega} \in \cI(\widetilde M,\omega)$ the parabolic descent of $f \in \cI(\widetilde G,\omega)$ to $\widetilde M$ as in \cite[I.3.1]{MoeglinWaldspurger2016-StabilisationFormuleTracesTordue1}.

\begin{lemma}\label{lemma:transfer-descent}
  Let $G$ be quasi-split and let $\widetilde G = G \rtimes \theta$ as in Construction~\ref{construction:transfer-factor-normalization}.
  Let $\mbf{G'}$ be a relevant endoscopic datum for $(\widetilde G,\bfa)$ and $M'$ a relevant Levi subgroup of $G'$.
  We write $(\widetilde M,\mbf{M'}) = \cL_{\mbf{G'},+}(M')$ as in Construction~\ref{construction:levi-map}.
  With the Whittaker normalization for the same character $\psi$, we have
  \begin{align*}
    \bigl(\Trans_{\mbf{G'}}^{\widetilde G}(f)\bigr)_{M'}
    = \Trans_{\mbf{M'}}^{\widetilde M}(f_{\widetilde M,\omega})
    \qquad (f \in \cI(\widetilde G,\omega)).
  \end{align*}
\end{lemma}

\begin{proof}
  We adapt Mezo's argument for real groups in \cite[(6.7), (B1) and Lemma~B.1]{Mezo2016-TemperedSpectralTransferTwistedEndoscopy}.
  By \cite[I.3.1, I.3.3--I.3.4 and I.4.11, (4)]{MoeglinWaldspurger2016-StabilisationFormuleTracesTordue1}, parabolic descent preserves normalized orbital integrals at strongly $\widetilde G$-regular elements.
  Thus, it suffices to compare the transfer factors of Construction~\ref{construction:transfer-factor-normalization}.
  We take $M$ and $M'$ standard and restrict the auxiliary data to $M'$.
  The induced pinnings have the same tori $T_0$ and $T'_0$.
  Thus, $V_{\widetilde M,\mbf{M'}} = V_{\widetilde G,\mbf{G'}}$ and the $\epsilon$-factors agree.
  By \cite[I.3.3, p.~60, and I.3.4]{MoeglinWaldspurger2016-StabilisationFormuleTracesTordue1}, it suffices to compare the remaining factors at one such matching pair $(\delta_1,\gamma)$ in $M'_1(F) \times \widetilde M(F)$.

  We choose a diagram for $(p(\delta_1),\gamma)$ as in \cite[I.1.10]{MoeglinWaldspurger2016-StabilisationFormuleTracesTordue1}.
  We extend the Borel pairs in this diagram to $G$ and $G'$ using the corresponding parabolic subgroups.
  We use the same $a$- and $\chi$-data on the restricted roots of $M$.
  The Weyl elements defining the twisted splitting invariant belong to the Weyl group of $M$ and preserve the positive roots outside $M$.
  Hence, only roots of $M$ occur in the product defining the cocycle in \cite[(2.1.2)--(2.1.4) and Section~2.2]{KottwitzShelstad2012-SplittingInvariantsSignConventionsEndoscopicTransfer}.
  The map $M_{\mathrm{sc}} \to G_{\mathrm{sc}}$ therefore carries the twisted splitting invariant for $M$ to that for $G$, and the factors $\Delta_{\mathrm I}^{\mathrm{new}}$ agree by \cite[Section 3.4]{KottwitzShelstad2012-SplittingInvariantsSignConventionsEndoscopicTransfer}.
  The factors $\Delta_{\mathrm{II}}$ agree as in \cite[II.1.14, p.~243, proof of (13)]{MoeglinWaldspurger2016-StabilisationFormuleTracesTordue1}, since the restricted roots outside $M$ are asymmetric and we take trivial $\chi$-data on them.

  For $\Delta_{\mathrm{III}}$, we use the pairing $\langle \operatorname{inv}(\delta_1,\gamma),\mathbf A_0\rangle$ of \cite[Section 5.3, p.~63]{KottwitzShelstad1999-FoundationsTwistedEndoscopy}.
  The map $M_{\mathrm{sc}} \to G_{\mathrm{sc}}$ carries the class $\operatorname{inv}(\delta_1,\gamma)$ for $\widetilde M$ to that for $\widetilde G$ since we use the same conjugating element.
  The dual torus embeddings are obtained by composition with the Levi embeddings by \cite[Section 2.6]{LanglandsShelstad1987-DefinitionTransferFactors}, and the change of pinning contributes a coboundary by \cite[II.1.14, (16)]{MoeglinWaldspurger2016-StabilisationFormuleTracesTordue1}.
  Thus, the dual map carries the class $\mathbf A_0$ for $\widetilde G$ to that for $\widetilde M$, and the factors $\Delta_{\mathrm{III}}$ agree.

  For equivalent Levi endoscopic data $(\widetilde L,\mbf{L'})$ and $(\widetilde M,\mbf{M'})$ with $L$ and $M$ standard, we take the unique Weyl element $w$ in the coset of \cite[I.3.2, p.~59]{MoeglinWaldspurger2016-StabilisationFormuleTracesTordue1} carrying the simple roots of $L$ to those of $M$.
  Since $\Gamma_F$ and $\theta$ fix $w$ and preserve the pinning, the Tits lift $\dot w$ belongs to $G_{\mathrm{sc}}(F)^\theta$ and carries the induced pinning of $L$ to that of $M$ by \cite[Section 9.3.3 and Proposition 9.3.5]{Springer1998-LinearAlgebraicGroups}.
  Together with the pinned isomorphism on the endoscopic side, this identifies the virtual representations defining the $\epsilon$-factors.
  Moreover, the image of $\dot w$ in $G(F)$ lies in the kernel of $\omega$, so the scalar in \cite[I.3.2, p.~59]{MoeglinWaldspurger2016-StabilisationFormuleTracesTordue1} is $1$.

  For the remaining equivalence $x \in \widehat M$, we transport the auxiliary data and the diagram as in \cite[I.2.6 and I.3.2]{MoeglinWaldspurger2016-StabilisationFormuleTracesTordue1}.
  We replace the auxiliary embedding $\xi_1$ by $\xi_1 \circ \Int(x)^{-1}$ and the conjugating element $y$ for the dual diagram by $yx^{-1}$.
  Thus, the torus embeddings of \cite[Section 4.4]{KottwitzShelstad1999-FoundationsTwistedEndoscopy} are unchanged under this identification.
  As in \cite[I.3.2, p.~58]{MoeglinWaldspurger2016-StabilisationFormuleTracesTordue1}, we may multiply $\widetilde s$ by an element of $Z(\widehat M)$ to use the same cocycle $a$ without changing the image of $s$ in $\widehat M_{\mathrm{ad}}$ or the root values, where $\widetilde s = s\widehat\theta$.
  Thus, all three factors are unchanged, and we return to the chosen auxiliary data by Construction~\ref{construction:auxiliary-data}.

  Over $\R$, the same argument applies since the cocycles relating the components of $K\widetilde M$ may be taken in $M_{\mathrm{sc}}$ by \cite[I.2.3 and I.3.5, proof of (1)]{MoeglinWaldspurger2016-StabilisationFormuleTracesTordue1}.
\end{proof}

Let $\cF^n \cI(\widetilde G,\omega)$ consist of the classes $f$ such that $f_{\widetilde M,\omega} = 0$ whenever $a_{\widetilde M}^{\widetilde G} > n$.
Thus, $\cF^{-1} = 0$ and $\cF^0 = \cI_{\mathrm{cusp}}(\widetilde G,\omega)$.
For the associated graded spaces, we use \cite[I.4.2, Lemma]{MoeglinWaldspurger2016-StabilisationFormuleTracesTordue1} with indices shifted by $a_{\widetilde G} = \dim \fa_{\widetilde G}$.

\begin{definition}\label{definition:endoscopic-function-spaces}
  As in \cite[I.4.11, (1)--(3)]{MoeglinWaldspurger2016-StabilisationFormuleTracesTordue1}, we denote by $\cI^{\cE}_+(\widetilde G,\omega)$ the space of families
  \begin{align*}
    (f_x)_x \in \bigoplus_{x = (\widetilde M,\mbf{M'}) \in \cE_+(\widetilde G,\bfa)}
    \mathcal{SI}(\mbf{M'})^{\Aut(\widetilde M,\mbf{M'})}
  \end{align*}
  such that for each relevant elliptic datum $\mbf{G'}$ and each Levi subgroup $M'$ of $G'$,
  \begin{align}\label{eq:compatible-constant-terms}
    (f_{\mbf{G'}})_{M'} =
    \begin{cases}
      f_{\cL_{\mbf{G'},+}(M')} & \text{if $M'$ is relevant},\\
      0 & \text{otherwise},
    \end{cases}
  \end{align}
  in the sense of Construction~\ref{construction:levi-map}.
  We define $\cF^n\cI^{\cE}_+(\widetilde G,\omega)$ by requiring $f_x = 0$ whenever $a_{\widetilde M}^{\widetilde G} > n$.
  Over $\R$, we use the Levi subspaces of $K\widetilde G$ of \cite[I.3.5]{MoeglinWaldspurger2016-StabilisationFormuleTracesTordue1}.
\end{definition}

For each datum $\mbf{M'}$ occurring in this definition, we write $q_{\mbf{M'}}\colon \cI(\mbf{M'}) \to \mathcal{SI}(\mbf{M'})$ for the natural projection.
We denote by $\cI_{\mathrm{cusp}}(\mbf{M'})$ and $\mathcal{SI}_{\mathrm{cusp}}(\mbf{M'})$ the common kernels of the ordinary and stable constant terms, respectively, along all proper Levi subgroups of the auxiliary group as in \cite[I.3.1]{MoeglinWaldspurger2016-StabilisationFormuleTracesTordue1}.
With the above shift of indices, \cite[I.4.2 and I.4.11]{MoeglinWaldspurger2016-StabilisationFormuleTracesTordue1} gives
\begin{align*}
  \mrm{Gr}^n\cI^{\cE}_+(\widetilde G,\omega)
  \simeq
  \bigoplus_{\substack{(\widetilde M,\mbf{M'}) \in \cE_+(\widetilde G,\bfa)\\
  a_{\widetilde M}^{\widetilde G} = n}}
  \mathcal{SI}_{\mathrm{cusp}}(\mbf{M'})^{\Aut(\widetilde M,\mbf{M'})}.
\end{align*}

\subsection{\texorpdfstring{The Langlands classification and $R$-groups}{The Langlands classification and R-groups}}\label{subsection:langlands-R-groups}

Let $F$ be a local field of characteristic $0$ and let $G$ be a connected reductive group over $F$.
We fix a minimal parabolic pair $(P_0, M_0)$.
For a parabolic subgroup $P = LU$ of $G$ with Levi subgroup $L$ and unipotent radical $U$, we denote by $I_P^G$ the normalized parabolic induction from $L(F)$ to $G(F)$.
By a discrete series representation we mean an irreducible unitary representation that is square integrable modulo the center.
For a relevant endoscopic datum $\mbf{G'}$ as in Construction~\ref{construction:auxiliary-data}, we apply the untwisted case of \cite[Chapter 1, Sections 1.11 and 2.8--2.12]{MoeglinWaldspurger2018-FormuleTracesLocaleTordue} to the auxiliary group $G'_1$ with the prescribed character $\lambda_1$ on $C_1(F)$.

For a Levi subgroup $L$, we write $A_L$ for the maximal $F$-split torus in $Z(L)$ and $\fa_L = X_*(A_L) \otimes_{\Z} \R$ for the real vector space spanned by the cocharacters of $A_L$.
Restriction to $A_L$ identifies $\fa_L^* = X_F^*(L) \otimes_{\Z} \R$ with the real dual of $\fa_L$.
For a standard parabolic subgroup $P = LU$, let $\Delta_P$ be the set of simple roots of $A_L$ in $U$.
For $\alpha \in \Delta_P$, we put $\alpha^\vee = \operatorname{pr}_{\fa_L}(\beta^\vee)$, where $\beta \in \Delta_{P_0}$ restricts to $\alpha$ and $\operatorname{pr}_{\fa_L}\colon \fa_{M_0} \to \fa_L$ is the natural projection \cite[Chapter 1, Section 1.3, p.~7]{MoeglinWaldspurger2018-FormuleTracesLocaleTordue}.
We denote by $\fa_P^{*,+}$ the chamber defined by $\langle\lambda,\alpha^\vee\rangle > 0$ for all $\alpha \in \Delta_P$ and by $\overline{\fa_P^{*,+}}$ its closure.

The map $H_L\colon L(F) \to \fa_L$ is characterized by $\langle\chi, H_L(l)\rangle = \log|\chi(l)|_F$ for every $F$-rational character $\chi$ of $L$.
For $\lambda \in \fa_L^*$, we define the real unramified character $e^\lambda$ of $L(F)$ by $e^\lambda(l) = \exp\langle\lambda,H_L(l)\rangle$.
For a unitary tempered representation $\sigma_t$ of $L(F)$, we call $\sigma_t \otimes e^\lambda$ an essentially tempered representation with real exponent $\lambda$.
If $\sigma_t$ is a discrete series representation, we call $\sigma_t \otimes e^\lambda$ an essentially discrete series representation.

\begin{definition}\label{definition:local-Hecke-type}
  A local Hecke type for $G(F)$ consists of a compact open subgroup $K$ when $F$ is non-archimedean, or a maximal compact subgroup $K$ and a finite set of irreducible $K$-types when $F$ is archimedean.
  We say that a formal sum $\sum_\pi c(\pi) \tr\pi$ of irreducible characters is finite on each local Hecke type if it has the following property.
  \begin{itemize}
    \item If $F$ is non-archimedean, then for every compact open subgroup $K \subset G(F)$ the set $\{\pi:c(\pi) \ne 0,\ \pi^K \ne 0\}$ is finite.
    \item If $F$ is archimedean, then for every maximal compact subgroup $K \subset G(F)$ and every finite set $\Omega$ of irreducible $K$-types, the following set is finite.
    \begin{align*}
      \{\pi:c(\pi) \ne 0,\ \Hom_K(\tau,\pi) \ne 0
      \text{ for some }\tau \in \Omega\}.
    \end{align*}
  \end{itemize}
  Over a non-archimedean field, we take $K$-bi-invariant test functions.
  Over an archimedean field, we take $e_\Omega * f * e_\Omega$, where $e_\Omega$ is the sum of the projectors onto the $K$-types in $\Omega$ for the Haar measure giving $K$ volume $1$.
  For a finite family of auxiliary groups $G'_1$ as above, we choose such data on each group.
\end{definition}

\subsubsection{The Langlands classification}

Let $P = LU$ be a standard parabolic subgroup of $G$ and let $\sigma_L = (\sigma_L)_t \otimes e^\lambda$ be an irreducible essentially tempered representation of $L(F)$ with $(\sigma_L)_t$ unitary tempered.
If $\lambda \in \fa_P^{*,+}$, we call the pair $\delta = (P,\sigma_L)$ a Langlands datum.
We denote by $I^G(\delta) = I_P^G(\sigma_L)$ the standard representation attached to $\delta$ and by $J^G(\delta)$ its unique irreducible quotient (the Langlands quotient).
We denote by $\mathrm{LD}(G)$, $P(G)$ and $\Pi(G)$ the sets of isomorphism classes of Langlands data, standard representations and irreducible admissible representations, respectively.

\begin{proposition}\label{definition:langlands-datum}
  The maps
  \begin{align*}
    \mathrm{LD}(G) \longrightarrow P(G) \longrightarrow \Pi(G),
    \qquad \delta \longmapsto I^G(\delta) \longmapsto J^G(\delta)
  \end{align*}
  are bijections.
\end{proposition}

\begin{proof}
  The first map is surjective by definition, and the second takes a standard representation to its unique irreducible quotient.
  Their composite is bijective by the Langlands classification theorem, for which we refer to \cite[VII.4]{Renard2010-RepresentationsReductifsPadiques} in the non-archimedean case and \cite[Theorems 5.4.1 and 5.4.4]{Wallach1988-RealReductiveGroupsI} in the archimedean case.
\end{proof}

For $\pi = J^G(\delta_\pi)$, we put $\rho_\pi = I^G(\delta_\pi)$.
We write $\Lambda_\pi = \Lambda_{\rho_\pi}$ for the real exponent of $\delta_\pi$, viewed in the closed positive chamber $\overline{\fa_{P_0}^{*,+}} \subset \fa_{M_0}^*$.
We use a Weyl-invariant Euclidean norm $\|\cdot\|$ on $\fa_{M_0}^*$, taking the norm of Construction~\ref{construction:norm} for endoscopic groups.
We define a partial order on $\fa_{M_0}^*$ by writing $\lambda \leq \mu$ if $\mu - \lambda$ is a nonnegative real linear combination of the simple roots of $(P_0,A_{M_0})$.
In particular, if $\lambda \leq \mu$, then $\lambda$ and $\mu$ have the same restriction to $\fa_G$.

\subsubsection{\texorpdfstring{Intertwining operators and $R$-groups}{Intertwining operators and R-groups}}\label{subsection:intertwining-operators}

Let $M \subset L$ be Levi subgroups of $G$ and let $\sigma_t$ be an irreducible unitary discrete series representation of $M(F)$.
We denote by $W^L(\sigma_t)$ the stabilizer of the isomorphism class of $\sigma_t$ in $N_{L(F)}(M)/M(F)$ and by $W^L_0(\sigma_t)$ the subgroup defined in \cite[Chapter 1, Section 1.11]{MoeglinWaldspurger2018-FormuleTracesLocaleTordue}.
The $R$-group of $\sigma_t$ in $L$ is $R^L(\sigma_t) = W^L(\sigma_t)/W^L_0(\sigma_t)$.
The normalized intertwining operators define the central extension
\begin{align*}
  1 \longrightarrow \bS^1 \longrightarrow \cR^L(\sigma_t)
  \longrightarrow R^L(\sigma_t) \longrightarrow 1.
\end{align*}
Here $\bS^1 = \{z \in \C:|z| = 1\}$, and $\Pi(\cR^L(\sigma_t),\mathrm{id})$ denotes the set of isomorphism classes of irreducible finite-dimensional unitary representations of $\cR^L(\sigma_t)$ on which its central subgroup $\bS^1$ acts by $z \mapsto z\,\mathrm{id}$.

For a parabolic subgroup $Q$ of $L$ with Levi subgroup $M$, let $R_Q(\sigma_t,\widetilde r)$ denote the normalized self-intertwining operator on $I_Q^L(\sigma_t)$ representing $\widetilde r \in \cR^L(\sigma_t)$.
Thus, $R_Q(\sigma_t,z) = z\,\mathrm{id}$ for $z \in \bS^1$.
By \cite[Chapter 1, Section 1.11, (2)]{MoeglinWaldspurger2018-FormuleTracesLocaleTordue}, the commuting actions of $L(F)$ and $\cR^L(\sigma_t)$ give
\begin{align*}
  I_Q^L(\sigma_t) =
  \bigoplus_{\xi \in \Pi(\cR^L(\sigma_t),\mathrm{id})}
  \xi \otimes I_Q^L(\sigma_t)_\xi.
\end{align*}
Here $I_Q^L(\sigma_t)_\xi$ is the multiplicity space of $\xi$ in $I_Q^L(\sigma_t)$, on which $L(F)$ acts by an irreducible tempered representation.

An essentially discrete series representation $\sigma = \sigma_t \otimes e^\lambda$ of $M(F)$ determines the Levi subgroup $L$ centralizing $\lambda$.
After conjugation, we may assume that $\lambda$ is strictly positive for a standard parabolic subgroup $P = LU$ of $G$.
We set $R(\sigma) = R^L(\sigma_t)$ and $\cR(\sigma) = \cR^L(\sigma_t)$.
Up to conjugacy, the triples $(M,\sigma,\xi)$ parametrize standard representations by
\begin{align*}
  \rho_\xi = I_P^G\bigl(I_Q^L(\sigma_t)_\xi \otimes e^\lambda\bigr).
\end{align*}

\begin{definition}\label{definition:essential-triples}
  For $\widetilde r \in \cR(\sigma)$, we put $\tau = (M,\sigma,\widetilde r)$.
  We denote by $I_\tau^G$ the virtual character of $G(F)$ obtained by parabolic induction from the following distribution on $L(F)$.
  \begin{align*}
    h \longmapsto
    \operatorname{tr}\bigl(R_Q(\sigma_t,\widetilde r)
    I_Q^L(\sigma_t, e^\lambda h)\bigr).
  \end{align*}
  For $z \in \bS^1$, we write $z\tau = (M,\sigma,z\widetilde r)$.
  Then, $I_{z\tau}^G = zI_\tau^G$.

  The triple $\tau$ is essential if $\widetilde r$ is not conjugate in $\cR(\sigma)$ to $z\widetilde r$ for any $z \ne 1$.
  Nonessential triples have zero trace, so we omit them as in \cite[Chapter 1, Section 2.9]{MoeglinWaldspurger2018-FormuleTracesLocaleTordue}.
  Let $\cT(G)$ be the set of $G(F)$-conjugacy classes of essential triples.
  We choose a set $T(G)$ of representatives for the $\bS^1$-orbits in $\cT(G)$.
  The subsets for unitary $\sigma$ are denoted by $\cT_{\temp}(G)$ and $T_{\temp}(G)$.
\end{definition}

\subsubsection{Elliptic triples and elliptic characters}\label{subsubsection:elliptic-characters}

We fix a system of positive roots for $W_0^L(\sigma_t)$ and identify $R(\sigma)$ with the subgroup of $W^L(\sigma_t)$ preserving this system.

\begin{definition}\label{definition:elliptic-character-lines}
  For $\tau = (M,\sigma,\widetilde r)$, let $r$ be the image of $\widetilde r$ in $R(\sigma)$.
  We denote by $M_\tau$ the Levi subgroup containing $M$ such that $\fa_{M_\tau} = \fa_M^r$, the subspace of $\fa_M$ fixed by $r$.
  We say that $\tau$ is elliptic if $M_\tau = G$.
  We write $T_{\mathrm{ell}}(G)$ for the set of elliptic triples in $T(G)$ and $T_{\temp,\mathrm{ell}}(G) = T_{\temp}(G) \cap T_{\mathrm{ell}}(G)$.
  We denote by $\Lambda_\tau$ the element of the closed positive chamber conjugate to the real exponent $\lambda$ of $\sigma$.
  For $\pi \in \Pi(G)$, we represent $\rho_\pi$ by the triple $(M_\pi,\sigma_\pi,\xi_\pi)$ and set $\tau_\pi = (M_\pi,\sigma_\pi, 1)$.

  For $\tau \in T_{\mathrm{ell}}(G)$, we call the virtual character $I_\tau^G$ an elliptic character.
  It is tempered if $\tau \in T_{\temp,\mathrm{ell}}(G)$.
  For tempered elliptic characters we follow \cite[Chapter 1, Sections 2.9 and 2.11--2.12]{MoeglinWaldspurger2018-FormuleTracesLocaleTordue}.
\end{definition}

As in Sections~\ref{subsection:endoscopic-data} and~\ref{subsection:parabolic-descent}, $\cI(G)$ is the quotient of $\Cc(G(F))$ by the functions with vanishing strongly regular semisimple orbital integrals, and $\cI_{\mathrm{cusp}}(G)$ is the common kernel of its proper constant terms.
Let $A$ be a finite group of $F$-automorphisms of $G$.
For an invariant distribution $I$ on $G(F)$, we put
\begin{align*}
  I^A(f) = \frac{1}{|A|}\sum_{a \in A} I(f \circ a).
\end{align*}

\subsection{Induction of elliptic triples and Weyl group orbits}\label{subsection:elliptic-induction-orbits}\label{subsubsection:elliptic-triples}

We return to the notation of Section~\ref{subsection:local-notations}.
Let $G$ be quasi-split and let $\theta$ be an $F$-automorphism of finite order preserving an $F$-pinning as in \cite[I.1.5]{MoeglinWaldspurger2016-StabilisationFormuleTracesTordue1}.
We take the twisted space $\widetilde G = G \rtimes \theta$, which we identify with the coset $G\theta$ in $G \rtimes \langle\theta\rangle$.

\begin{definition}\label{notation:datum-action}
  Let $x = (\widetilde L,\mbf{L'}) \in \cE_+(\widetilde G,\bfa)$.
  We put $a_x = a_{\widetilde L}^{\widetilde G}$.
  Let $A_x$ be the group acting on $\cI(\mbf{L'})$ generated by the equivalences of $x$ and by $L'_{\mathrm{ad}}(F)$.
\end{definition}

The action of $L'_{\mathrm{ad}}(F)$ factors through
\begin{align*}
  L'_{\mathrm{ad}}(F)/\operatorname{im}\bigl(L'_1(F) \longrightarrow L'_{\mathrm{ad}}(F)\bigr),
\end{align*}
which embeds in the finite group $H^1(F,Z(L'_1))$.
The pinned isomorphisms normalize this action, and the characters $\lambda_{ij}$ of Construction~\ref{construction:auxiliary-data} are invariant under adjoint conjugation.
Modulo this action, the equivalences act through the finite group
\begin{align*}
  \Aut(\widetilde L,\mbf{L'})/\bigl(Z(\widehat L)^{\Gamma_F}\widehat{L'}\bigr)
\end{align*}
by \cite[I.2.6 and I.3.2]{MoeglinWaldspurger2016-StabilisationFormuleTracesTordue1}.
Thus, $A_x$ is finite.
The adjoint action is trivial on $\mathcal{SI}(\mbf{L'})$.

The identifications in Construction~\ref{construction:auxiliary-data} preserve traces, commute with normalized induction and carry irreducible characters to irreducible characters.
We transport the intertwining operators under these identifications, so $A_x$ permutes the spaces spanned by the elliptic characters.
For the average over $A_x$, we use the notation of Section~\ref{subsubsection:elliptic-characters}.

\begin{definition}\label{notation:induced-triple}
  Let $\ell \in \cL_{\mbf{L'}}^{\mathrm{rel}}$ and let $y = (\widetilde M,\mbf{M'})$ represent $\cL_{\mbf{L'},+}(\ell)$.
  We choose a Levi subgroup $M'_\ell$ of $L'$ in the class $\ell$ and identify the datum attached to $M'_\ell$ with $y$ as in Construction~\ref{construction:levi-map}.
  For $\mbf{M'}$, we define $T_{\mathrm{ell}}(\mbf{M'})$ and $I_\tau^{M'}$ on the auxiliary group with the prescribed central character, and similarly for $M'_\ell$ and $L'$.
  Under this identification, we regard $\tau \in T_{\mathrm{ell}}(\mbf{M'})$ as an elliptic triple on $M'_\ell$.
  We denote by $I_\tau^{M'_\ell}$ its character and by $\ell_*\tau$ the triple induced from $M'_\ell$ to $L'$.
\end{definition}

By the definition of parabolic induction of characters, we have
\begin{align*}
  I_{\ell_*\tau}^{L'}(f) = I_\tau^{M'_\ell}(f_{M'_\ell}),
\end{align*}
where $f_{M'_\ell}$ is the constant term of $f \in \cI(\mbf{L'})$ along $M'_\ell$.
We use the lift of $\ell_*\tau$ induced by the chosen lift of $\tau$.

\begin{definition}\label{notation:orbit-weight}
  The relative Weyl group $W^{L'}(M'_\ell) = N_{L'(F)}(M'_\ell)/M'_\ell(F)$ acts by conjugation on the spaces $\C I_\tau^{M'_\ell}$.
  We define the weight of $\tau$ by
  \begin{align*}
    \gamma^{L'}_{M'_\ell}(\tau)
    = \frac{\bigl|\operatorname{Stab}_{W^{L'}(M'_\ell)}(\C I_\tau^{M'_\ell})\bigr|}
           {|W^{L'}(M'_\ell)|}.
  \end{align*}
\end{definition}

If the average of $I_\tau^{M'_\ell}$ over $W^{L'}(M'_\ell)$ is nonzero, the stabilizer of $\C I_\tau^{M'_\ell}$ fixes $I_\tau^{M'_\ell}$.
Thus, we may choose a nonzero element of $\C I_\tau^{M'_\ell}$ and use its translates in the other spaces in the orbit.
If the average is zero, then $I_\tau^{M'_\ell}(f_{M'_\ell}) = 0$ since $f_{M'_\ell}$ is invariant under $W^{L'}(M'_\ell)$.

\begin{definition}\label{notation:character-orbits}
  We denote by $[\tau]$ the $A_y$-orbit of $\C I_\tau^{M'}$.
  If $(I_\tau^{M'})^{A_y} \ne 0$, we choose a nonzero element of $\C I_\tau^{M'}$ and take its $A_y$-translates.
  We denote their common restriction to $\cI(\mbf{M'})^{A_y}$ by $I_{[\tau]}^{M'}$.
  If $I_\tau^{M'}$ is the character of an irreducible representation, we take $I_\tau^{M'}$ itself.
  Whenever we multiply a character by a scalar $b \ne 0$, we multiply its coefficient by $b^{-1}$.
\end{definition}

\begin{example}
  Let $F$ be a local field of characteristic $0$ admitting a quadratic field extension $E/F$.
  We take $\widetilde G = \GL_2 \rtimes \theta$ with $\theta(g) = (\det g)^{-1}g$ and $\bfa = 1$.
  Let $L' = \SO(E,N_{E/F})$ be the elliptic endoscopic torus with $L'(F) = \{z \in E^\times : N_{E/F}(z) = 1\}$, as in \cite[Section 1.2, pp.~10--12]{Arthur2013-EndoscopicClassificationRepresentations}.
  Let $\mbf{L'}$ be the corresponding datum, let $x = (\widetilde G,\mbf{L'})$, and let $\ell$ be the class of $L'$ itself.
  Then, $y = x$ and $W^{L'}(L') = 1$.
  Thus, $\ell_*\tau = \tau$ and $\gamma^{L'}_{L'}(\tau) = 1$ for every elliptic triple on $L'$.

  The nonidentity element of the automorphism group $A_y$ acts on $L'$ by inversion, as in \cite[Section 1.2, p.~12]{Arthur2013-EndoscopicClassificationRepresentations}.
  For a unitary character $\eta$ of $L'(F)$ with $\eta^2 \ne 1$, let $\tau = (L',\eta,1)$.
  Then, $[\tau] = \{\C\tr\eta,\C\tr\eta^{-1}\}$.
  For $f \in \cI(\mbf{L'})^{A_y}$, we have
  \begin{align*}
    I_{[\tau]}^{L'}(f) = \tr\eta(f) = \tr\eta^{-1}(f)
    = \tfrac12\bigl(\tr\eta(f) + \tr\eta^{-1}(f)\bigr).
  \end{align*}
  In particular, for $E/F = \C/\R$, we may take $\eta(z) = z$ on $L'(\R) = \bS^1$.
\end{example}

\section{A generalization of Arthur's vanishing theorem}\label{section:vanishing}

\subsection{The image of the transfer map}

We use the notation of Sections~\ref{subsection:local-notations}--\ref{subsection:parabolic-descent}.
Suppose first that $F$ is non-archimedean.
For $x = (\widetilde M,\mbf{M'}) \in \cE_+(\widetilde G,\bfa)$ and $f \in \cI(\widetilde G,\omega)$, we put
\begin{align*}
  f_x = \Trans_{\mbf{M'}}^{\widetilde M}(f_{\widetilde M,\omega}),\qquad
  T_+(f) = (f_x)_x.
\end{align*}
By \cite[I.4.11, (4)]{MoeglinWaldspurger2016-StabilisationFormuleTracesTordue1}, $T_+(f)$ belongs to $\cI^{\cE}_+(\widetilde G,\omega)$.
Over $\R$, we define $T_+$ in the same way with $K\widetilde G$ in place of $\widetilde G$.
Over $\C$, we apply the real case by restriction of scalars as in Section~\ref{subsection:parabolic-descent}.

\Needspace{4\baselineskip}
\begin{proposition}\label{proposition:transfer-isomorphisms}
  If $F$ is non-archimedean, $T_+$ induces an isomorphism of filtered vector spaces
  \begin{align*}
    \cI(\widetilde G,\omega) \simeq
    \cI^{\cE}_+(\widetilde G,\omega).
  \end{align*}
  The relation \eqref{eq:compatible-constant-terms} also holds for each $x = (\widetilde M,\mbf{M'}) \in \cE_+(\widetilde G,\bfa)$, with $\cL_{\mbf{M'},+}$ in place of $\cL_{\mbf{G'},+}$.
  For $F = \R$ or $\C$, the same assertions hold with $K\widetilde G$ in place of $\widetilde G$.
\end{proposition}

\begin{proof}
  The isomorphism follows from \cite[I.4.11, Proposition and (4), and I.4.12--I.4.13]{MoeglinWaldspurger2016-StabilisationFormuleTracesTordue1}.
  By transitivity of parabolic descent, \eqref{eq:compatible-constant-terms} for $x$ follows by applying the same result to $\widetilde M$.
\end{proof}

\subsection{Change of bases}\label{subsection:character-expansions}

Let $F$ be a local field of characteristic $0$ and let $G$ be a connected reductive group over $F$.
As in Section~\ref{subsection:langlands-R-groups}, we denote by $\rho_\pi$ the standard representation with Langlands quotient $\pi \in \Pi(G)$ and by $\Lambda_\pi$ its real exponent.
When $F$ is non-archimedean, the infinitesimal character of an irreducible representation is its supercuspidal support up to conjugacy.

\begin{proposition}\label{proposition:langlands-triangularity}
  For every $\pi \in \Pi(G)$, we have the following finite expansion in the complexified Grothendieck group and hence an equality of characters.
  \begin{align}\label{eq:standard-expansion}
    [\pi] = \sum_{\rho \in P(G)}n(\pi,\rho)[\rho],\qquad
    n(\pi,\rho_\pi) = 1.
  \end{align}
  The coefficients $n(\pi,\rho)$ are integers and satisfy
  \begin{align}\label{eq:exponent-triangularity}
    n(\pi,\rho) \ne 0\ \Longrightarrow\
    \|\Lambda_\rho\| \leq \|\Lambda_\pi\|,
    \quad\text{with equality only if }\rho = \rho_\pi.
  \end{align}
\end{proposition}

\begin{proof}
  At a fixed infinitesimal character, the matrix of multiplicities of irreducible representations in standard representations is finite and unitriangular.
  Indeed, each Langlands quotient occurs with multiplicity $1$, and the other constituents have strictly smaller exponents in the above order.
  By inverting this matrix, we obtain \eqref{eq:standard-expansion} with integral coefficients as in \cite[Section 3.5, pp.~155--157]{Arthur2013-EndoscopicClassificationRepresentations}.

  If $n(\pi,\rho) \ne 0$ and $\rho \ne \rho_\pi$, then $\Lambda_\pi - \Lambda_\rho$ is a nonzero linear combination of simple roots with nonnegative real coefficients.
  Its inner product with the dominant exponent $\Lambda_\rho$ is nonnegative.
  Expanding $\|\Lambda_\pi\|^2$ about $\Lambda_\rho$ gives the strict inequality in \eqref{eq:exponent-triangularity}.
\end{proof}

Let $M$ be a Levi subgroup of $G$ and let $\sigma = \sigma_t \otimes e^\lambda$ be an essentially discrete series representation of $M(F)$.
We use the notation of Section~\ref{subsection:intertwining-operators} for the standard representations $\rho_\xi$ and the virtual characters $I_\tau^G$ attached to $(M,\sigma)$.
For each conjugacy class $[r]$ in $R(\sigma)$ that determines an essential triple, we choose a representative $r$ and a lift $\widetilde r \in \cR(\sigma)$.
For the identity class, we choose $\widetilde r = 1$.

\begin{proposition}
  For every $\xi \in \Pi(\cR(\sigma),\mathrm{id})$\label{proposition:R-Fourier} and every test function $f \in \Cc(G(F))$, we have
  \begin{align}\label{eq:R-Fourier}
    \operatorname{tr}\rho_\xi(f)
    = \sum_{[r]}
    \frac{\overline{\operatorname{tr}\xi(\widetilde r)}}
    {|Z_{R(\sigma)}(r)|}\, I_{(M,\sigma,\widetilde r)}^G(f).
  \end{align}
\end{proposition}

\begin{proof}
  We apply the orthogonality relations for the characters of the compact group $\cR(\sigma)$ to the decomposition of $I_Q^L(\sigma_t)$ as in \cite[Chapter 1, Section 2.9]{MoeglinWaldspurger2018-FormuleTracesLocaleTordue}.
  For $z \in \bS^1$, replacing $\widetilde r$ by $z\widetilde r$ multiplies $I_{(M,\sigma,\widetilde r)}^G$ by $z$ and $\overline{\tr\xi(\widetilde r)}$ by $z^{-1}$.
  Hence, integration with respect to the Haar measure of volume $1$ on $\cR(\sigma)$ reduces to a finite average over $R(\sigma)$.
  Thus, we have
  \begin{align*}
    \operatorname{tr}\rho_\xi(f)
    =
    \frac{1}{|R(\sigma)|}
    \sum_{r \in R(\sigma)}
    \overline{\operatorname{tr}\xi(\widetilde r)}
    I^G_{(M,\sigma,\widetilde r)}(f).
  \end{align*}
  We group the terms by conjugacy classes and use $|[r]|/|R(\sigma)| = |Z_{R(\sigma)}(r)|^{-1}$ to obtain \eqref{eq:R-Fourier}.
\end{proof}

\begin{definition}\label{notation:character-coefficients}
  Let $\rho$ and $\tau$ be represented by $(M,\sigma,\xi)$ and $(M',\sigma',\widetilde r)$, respectively.
  If $(M,\sigma)$ and $(M',\sigma')$ are $G(F)$-conjugate, we identify the two pairs and write $\langle\rho,\tau\rangle$ for the coefficient of $I_\tau^G$ in \eqref{eq:R-Fourier}.
  Otherwise, we set $\langle\rho,\tau\rangle = 0$.
  For $\pi \in \Pi(G)$, we put
  \begin{align*}
    n(\pi,\tau) = \sum_{\rho \in P(G)}n(\pi,\rho)\langle\rho,\tau\rangle.
  \end{align*}
\end{definition}

\begin{corollary}\label{corollary:elliptic-character-expansion}
  For every $\pi \in \Pi(G)$, we have the finite character expansion
  \begin{align}\label{eq:elliptic-character-expansion}
    \operatorname{tr}\pi(f) = \sum_{\tau \in T(G)}n(\pi,\tau)I_\tau^G(f).
  \end{align}
\end{corollary}

\begin{proof}
  We substitute \eqref{eq:R-Fourier} into \eqref{eq:standard-expansion} and use Definition~\ref{notation:character-coefficients}.
  Both sums are finite for fixed $\pi$.
\end{proof}

\subsection{Elliptic characters}\label{subsection:elliptic-characters}

We retain the notation of Section~\ref{subsection:character-expansions}.
For the Levi subgroup $M_\tau$, the exponent $\Lambda_\tau$, and the triple $\tau_\pi$, we refer to Definition~\ref{definition:elliptic-character-lines}.

\Needspace{6\baselineskip}
\begin{proposition}\label{proposition:elliptic-support}
  Let $\pi \in \Pi(G)$ and $\tau = (M,\sigma,\widetilde r) \in  T(G)$.
  \begin{enumerate}
    \item For $\sigma = \sigma_t \otimes e^\lambda$ and $L$ the Levi subgroup centralizing $\lambda$, we may choose a lift $\widetilde r_0$ of $r$ in $\cR^{M_\tau}(\sigma_t)$ mapping to $\widetilde r$ in $\cR^L(\sigma_t)$.
    Then, $\tau_0 = (M,\sigma,\widetilde r_0)$ is elliptic in $M_\tau$ and $I_\tau^G$ is induced from $I_{\tau_0}^{M_\tau}$.
    The character $I_{\tau_0}^{M_\tau}$ is a real unramified twist of a tempered elliptic character.
    \item We have $n(\pi,\tau) = 0$ unless $\Lambda_\tau \leq \Lambda_\pi$.
    If $\Lambda_\tau = \Lambda_\pi$, then
    \begin{align}\label{eq:equal-exponents}
      n(\pi,\tau) = \langle\rho_\pi,\tau\rangle.
    \end{align}
    If $\langle\rho_\pi,\tau\rangle \ne 0$, then $M_\pi \subset M_\tau$ after choosing compatible representatives.
    If also $\dim M_\pi = \dim M_\tau$, then $\tau = \tau_\pi$ in $T(G)$.
  \end{enumerate}
  Replacing $\widetilde r$ by $z\widetilde r$ multiplies $I_\tau^G$ by $z$ and $n(\pi,\tau)$ by $z^{-1}$.
\end{proposition}

\begin{proof}
  Since $r$ fixes $\fa_L$ pointwise, we have $M \subset M_\tau \subset L$.
  The representative of $r$ in $W^L(\sigma_t)$ preserves the positive chamber for $W_0^L(\sigma_t)$.
  By averaging a point in its interior over $\langle r\rangle$, we obtain a point of $\fa_M^r$ in the same interior.
  Hence, no root of this reflection group vanishes on $\fa_M^r$, so $W_0^{M_\tau}(\sigma_t) = 1$.

  By \cite[Chapter 1, Sections 2.10--2.12]{MoeglinWaldspurger2018-FormuleTracesLocaleTordue}, $r$ belongs to $R^{M_\tau}(\sigma_t)$ and we may choose a lift $\widetilde r_0$ mapping to $\widetilde r$ in $\cR^L(\sigma_t)$.
  The triple $\tau_0 = (M,\sigma,\widetilde r_0)$ on $M_\tau$ is essential since $\widetilde r$ is not conjugate to $z\widetilde r$ in $\cR^L(\sigma_t)$ for any $z \ne 1$.
  It is elliptic since $\fa_M^r = \fa_{M_\tau}$.
  The character $e^\lambda$ extends to $L(F)$.
  We twist the tempered induction formula by $e^\lambda$ and induce from $L$ to $G$ to obtain (1) by transitivity.

  To prove (2), we consider the sum defining $n(\pi,\tau)$ in Definition~\ref{notation:character-coefficients}.
  For each nonzero summand $n(\pi,\rho)\langle\rho,\tau\rangle$, the pairs $(M,\sigma)$ attached to $\rho$ and $\tau$ are conjugate.
  Hence, $\Lambda_\tau = \Lambda_\rho \leq \Lambda_\pi$ by the proof of Proposition~\ref{proposition:langlands-triangularity}.
  If $\Lambda_\tau = \Lambda_\pi$, only $\rho_\pi$ can contribute by \eqref{eq:exponent-triangularity}.
  Since $n(\pi,\rho_\pi) = 1$ by \eqref{eq:standard-expansion}, we obtain \eqref{eq:equal-exponents}.

  If $\langle\rho_\pi,\tau\rangle \ne 0$, we may take $(M,\sigma) = (M_\pi,\sigma_\pi)$.
  Since $\fa_{M_\tau} = \fa_{M_\pi}^r$, we have $M_\pi \subset M_\tau$.
  If $\dim M_\pi = \dim M_\tau$, then $r$ fixes $\fa_{M_\pi}$ pointwise and hence is the identity in the relative Weyl group.
  Since we have chosen $\widetilde r = 1$ for the identity class, we obtain $\tau = \tau_\pi$ in $T(G)$.
\end{proof}

Let $A$ be a finite group of $F$-automorphisms of $G$.
For the average $I^A$ of an invariant distribution $I$, we use the notation of Section~\ref{subsubsection:elliptic-characters}.

\begin{proposition}\label{proposition:elliptic-separation}
  \begin{enumerate}
    \item For $1 \leq i \leq m$, let $\tau_i \in T_{\mathrm{ell}}(G)$ and let $I_i$ be a nonzero element of $\C I_{\tau_i}^G$.
    Suppose that the spaces $\C I_{\tau_i}^G$ are distinct.
    Then, the restrictions of $I_1,\ldots,I_m$ to $\cI_{\mathrm{cusp}}(G)$ are linearly independent, and there exist test functions separating them in a common local Hecke type (Definition~\ref{definition:local-Hecke-type}).
    \item In (1), suppose further that the spaces $\C I_{\tau_i}^G$ lie in distinct $A$-orbits for a finite group $A$ of $F$-automorphisms of $G$.
    Then, the nonzero distributions among the $I_i^A$ are linearly independent on $\cI_{\mathrm{cusp}}(G)^A$.
    \item For $\pi \in \Pi(G)$ and any finite group $A$ of $F$-automorphisms of $M_\pi$, we have $(I_{\tau_\pi}^{M_\pi})^A \ne 0$.
  \end{enumerate}
\end{proposition}

\begin{proof}
  (1) We consider a linear relation among the restrictions of the $I_i$ to $\cI_{\mathrm{cusp}}(G)$.
  By translating the test function by elements of $Z(G)(F)$ and using the linear independence of distinct characters of $Z(G)(F)$, we may assume that the $I_i$ have the same central character.
  By Proposition~\ref{proposition:elliptic-support}(1), for each $i$ there exists $\lambda_i \in \fa_G^*$ such that $I_i \otimes e^{-\lambda_i}$ is tempered.
  The restriction of $e^{\lambda_i}$ to $Z(G)(F)$ is the absolute value of the common central character.
  Since $H_G(A_G(F))$ spans $\fa_G$, all the $\lambda_i$ are equal, say to $\lambda$.

  Since twisting by $e^{-\lambda}$ preserves $\cI_{\mathrm{cusp}}(G)$, it suffices to prove the assertion for tempered elliptic characters.
  In this case, the linear independence follows from \cite[Chapter 1, Sections 6.2 and 7.1--7.2]{MoeglinWaldspurger2018-FormuleTracesLocaleTordue}.

  By the Paley--Wiener Theorem in \cite[Chapter 1, Sections 6.1--6.2]{MoeglinWaldspurger2018-FormuleTracesLocaleTordue}, we may choose finitely many test functions in the Hecke algebra separating the $I_i$.
  We take a common compact open subgroup or the union of the finite sets of $K$-types to obtain a common local Hecke type.

  (2) We choose a nonzero element of each distinct space among the $A$-translates of the $\C I_{\tau_i}^G$.
  Since automorphisms carry elliptic triples to elliptic triples, these elements are linearly independent by the first assertion.
  If the spaces $\C I_{\tau_i}^G$ lie in distinct $A$-orbits, the expansions of $I_i^A$ and $I_j^A$ for $i \ne j$ have no term in common.
  Thus, the nonzero $I_i^A$ are linearly independent on $\cI_{\mathrm{cusp}}(G)$.
  For $f \in \cI_{\mathrm{cusp}}(G)$, we have $I_i^A(f) = I_i^A(|A|^{-1}\sum_{a \in A} f \circ a)$, which gives the assertion on $\cI_{\mathrm{cusp}}(G)^A$.

  (3) Since we have chosen $\widetilde r = 1$ for $\tau_\pi$, we have $I_{\tau_\pi}^{M_\pi} = \tr\sigma_\pi$.
  Hence, $(I_{\tau_\pi}^{M_\pi})^A$ is a positive linear combination of irreducible characters of $M_\pi(F)$.
\end{proof}

\Needspace{8\baselineskip}
Recall from Section~\ref{subsection:intertwining-operators} that every standard representation $\rho \in P(G)$ is of the form $\rho_\xi$.

\begin{lemma}\label{lemma:finite-fixed-support}
  \begin{enumerate}
    \item There are only finitely many isomorphism classes of irreducible admissible representations of $G(F)$ with a given infinitesimal character.
    \item Let $\pi \in \Pi(G)$ and let $\rho = \rho_\xi \in P(G)$ satisfy $n(\pi,\rho) \ne 0$ in \eqref{eq:standard-expansion}.
    Then, $\tr\rho$ and the virtual characters $I_\tau^G$ occurring in \eqref{eq:R-Fourier} for $\rho_\xi$ are linear combinations of characters of irreducible representations with the same infinitesimal character as $\pi$.
  \end{enumerate}
\end{lemma}

\begin{proof}
  (1) In the non-archimedean case, every irreducible representation with the given supercuspidal support is a subquotient of one of finitely many parabolically induced representations of finite length by \cite[VI.6.2]{Renard2010-RepresentationsReductifsPadiques}.
  In the archimedean case, the finiteness follows from \cite[Theorem 5.5.6]{Wallach1988-RealReductiveGroupsI}.

  (2) All the irreducible subquotients of a standard representation have the infinitesimal character of its Langlands quotient.
  Hence, inversion of the multiplicity matrix in \eqref{eq:standard-expansion} preserves the infinitesimal character.
  Taking traces in the decomposition of $I_Q^L(\sigma_t)$ in Section~\ref{subsection:intertwining-operators} and applying Definition~\ref{definition:essential-triples}, we obtain
  \begin{align*}
    I_{(M,\sigma,\widetilde r)}^G
    = \sum_{\xi' \in \Pi(\cR(\sigma),\mathrm{id})}
    \tr\xi'(\widetilde r)\,\tr\rho_{\xi'}.
  \end{align*}
  Since the pair $(M,\sigma)$ is the same for all the $\rho_{\xi'}$, the assertion follows.
\end{proof}

\subsection{Relevance of Levi subgroups}\label{subsubsection:compatibility-transfer}

We return to the notation and assumptions of Section~\ref{subsection:elliptic-induction-orbits}.
In particular, $G$ is quasi-split and $\theta$ preserves an $F$-pinning of $G$.

\begin{lemma}\label{lemma:quasisplit-relevance}
  Let $\mbf{G'}$ be an endoscopic datum for $(\widetilde G,\bfa)$.
  Then, every Levi subgroup of $G'$ is relevant in the sense of Construction~\ref{construction:levi-map}.
\end{lemma}

\begin{proof}
  The Levi subgroup of $\widehat G$ constructed in \cite[I.3.4]{MoeglinWaldspurger2016-StabilisationFormuleTracesTordue1} corresponds to a Levi subgroup of $G$ since $G$ is quasi-split.
  We may take this Levi subgroup to be standard and use the induced pinning.
  For any endoscopic datum of the corresponding Levi subspace, the construction in the proof of \cite[I.1.14, pp.~25--26]{MoeglinWaldspurger2016-StabilisationFormuleTracesTordue1} gives an admissible $F$-homomorphism $\xi_{T, T'}\colon T \to T'$ which is surjective as a morphism of tori.
  The image of $T(F)$ in $T'(F)$ is open.
  We choose $t \in T(F)$ such that $\xi_{T, T'}(t)$ is strongly regular relative to $\widetilde G$.
  Since the conjugating element in that construction commutes with $\theta$, the elements $t\theta$ and $\xi_{T, T'}(t)$ satisfy the diagram conditions of \cite[I.1.10]{MoeglinWaldspurger2016-StabilisationFormuleTracesTordue1}.
  This proves relevance.
\end{proof}

\subsection{A local vanishing theorem} \label{subsection:local}

The following is our main local theorem.

\begin{theorem}\label{theorem:Arthur-3.5.2}
  Let $F$ be a local field of characteristic $0$ and let $G$ be a quasi-split connected reductive group over $F$.
  Let $\theta$ be an $F$-automorphism of finite order preserving an $F$-pinning of $G$.
  We put $\widetilde G = G \rtimes \theta$.
  Let $\bfa \in H^1(W_F,Z(\widehat G))$ correspond to a unitary character $\omega$ of $G(F)$ trivial on $Z(G)(F)^\theta$.
  For $F = \R$, let $K\widetilde G$ be the $K$-space of Definition~\ref{notation:K-space}.
  Otherwise, we put $K\widetilde G = \widetilde G$.

  Let $x = (\widetilde L,\mbf{L'})$ range over the equivalence classes of relevant elliptic pairs in $\cE_+(\widetilde G,\bfa)$ (Definition~\ref{definition:levi-endoscopic-data}).
  We use the auxiliary data of Construction~\ref{construction:auxiliary-data} and the normalization of transfer factors in Construction~\ref{construction:transfer-factor-normalization}.
  For each $x$, let $q_x\colon \cI(\mbf{L'}) \to \mathcal{SI}(\mbf{L'})$ be the natural projection and let $S_x$ be a linear functional on the stable quotient $\mathcal{SI}(\mbf{L'})$.
  Suppose that for every class $h_x \in \cI(\mbf{L'})$ of finite Hecke type we have
  \begin{align*}
    S_x(q_x h_x) = \sum_{\pi \in \Pi(\mbf{L'})}c_x(\pi)\tr\pi(h_x),
    \qquad c_x(\pi) \geq 0.
  \end{align*}
  We assume that these sums are finite on each local Hecke type in the sense of Definition~\ref{definition:local-Hecke-type}.

  For $f \in \Cc(K\widetilde G(F))$, let $f_x = \Trans_{\mbf{L'}}^{\widetilde L}(f_{\widetilde L,\omega})$ be the transfer of the parabolic descent of $f$ to $\widetilde L$ as in Proposition~\ref{proposition:transfer-isomorphisms}.
  Suppose that
  \begin{align*}
    \sum_x S_x(f_x) = 0
    \qquad\text{for all } f \in \Cc(K\widetilde G(F)).
  \end{align*}
  Then, $c_x(\pi) = 0$ for every $x$ and every $\pi \in \Pi(\mbf{L'})$.
\end{theorem}

\subsubsection{Outline of the proof of Theorem~\ref{theorem:Arthur-3.5.2}}\label{subsubsection:outline-local-vanishing}

We follow Arthur's argument in the proof of \cite[Lemma 3.5.2]{Arthur2013-EndoscopicClassificationRepresentations}.
The character sums in Theorem~\ref{theorem:Arthur-3.5.2} are finite on each local Hecke type in the sense of Definition~\ref{definition:local-Hecke-type}, but need not be finite.
\begin{itemize}
  \item In Section~\ref{subsubsection:constant-terms-finite-sums}, we introduce compatible families of test functions and show that we may prescribe the cuspidal classes independently at each step of the filtration.
  \item In Section~\ref{subsubsection:inertial-support-finite-sums}, we use multipliers commuting with constant terms to reduce to finite sums independent of the test functions.
  \item In Section~\ref{subsubsection:proof-local-vanishing}, we choose a pair $(x,\pi)$ with positive coefficient in a nonzero finite sum such that $\|\Lambda_\pi\|$ is maximal and, subject to this, the dimension of the image of $M_\pi$ in $L'$ is minimal.
  By unitriangularity (Proposition~\ref{proposition:langlands-triangularity}), no other term for $x$ contributes to the corresponding standard representation.
  We use \eqref{eq:R-Fourier} to show that the coefficient of the corresponding elliptic character is strictly positive, contradicting its vanishing.
\end{itemize}

\subsubsection{Compatible families of test functions}\label{subsubsection:constant-terms-finite-sums}

We retain the notation and assumptions of Theorem~\ref{theorem:Arthur-3.5.2}.
For $x = (\widetilde L,\mbf{L'}) \in \cE_+(\widetilde G,\bfa)$, we use Definitions~\ref{notation:datum-action}--\ref{notation:character-orbits} for the action of $A_x$, the induced triples $\ell_*\tau$, the weights $\gamma^{L'}_{M'_\ell}(\tau)$, and the orbits $[\tau]$.

The proof of Proposition~\ref{proposition:elliptic-separation} applies to $A_x$ since the identifications in Construction~\ref{construction:auxiliary-data} preserve traces and commute with normalized induction.
For the prescribed character $\lambda_1$ in Construction~\ref{construction:auxiliary-data}, we replace each separating function $f$ on $L'_1(F)$ by
\begin{align*}
  g \longmapsto \int_{C_1(F)} \lambda_1(c) f(cg)\,dc.
\end{align*}
This operation commutes with constant terms and preserves the traces of representations on which $C_1(F)$ acts by $\lambda_1$, for compatible quotient measures.
Let $\ell$, $y$, and $\tau$ be as in Definition~\ref{notation:induced-triple}.
For $\pi \in \Pi(\mbf{L'})$, we use the coefficient $n(\pi,\ell_*\tau)$ of \eqref{eq:elliptic-character-expansion} when $\ell_*\tau$ is essential and set it equal to $0$ otherwise.

We use local Hecke types in the sense of Definition~\ref{definition:local-Hecke-type} on the auxiliary groups.
In Definition~\ref{definition:ordinary-compatible-families} and Lemmas~\ref{lemma:ordinary-compatible-graded} and~\ref{lemma:finite-sums}, we take classes in $\cI(\mbf{L'})$ and $\cI_{\mathrm{cusp}}(\mbf{L'})$ represented by functions of finite Hecke type.
At an archimedean place, we fix a maximal compact subgroup $K$ of each auxiliary group and take bi-$K$-finite functions.
We may conjugate the maximal compact subgroups when transporting the classes, since conjugation by elements of $L'_1(F)$ acts trivially on the invariant quotient $\cI(\mbf{L'})$.

\begin{definition}
  Let $\cJ^{\cE}(\widetilde G,\bfa)$ be the space of finitely supported families\label{definition:ordinary-compatible-families}
  \begin{align*}
    h = (h_x)_x \in \bigoplus_{x = (\widetilde L,\mbf{L'}) \in \cE_+(\widetilde G,\bfa)} \cI(\mbf{L'})^{A_x}
  \end{align*}
  such that, for every relevant Levi subgroup $M' \subset L'$ and $y = (\widetilde M,\mbf{M'}) = \cL_{\mbf{L'},+}(M')$, we have $(h_x)_{M'} = h_y$ in $\cI(\mbf{M'})$.
  Here $A_x$ is as in Definition~\ref{notation:datum-action}, and we use the identifications of Construction~\ref{construction:levi-map}.
  The $A_y$-invariance makes this equality independent of their choices.
  For $a_x = a_{\widetilde L}^{\widetilde G}$ as in Definition~\ref{notation:datum-action}, we set
  \begin{align*}
    \cF^n\cJ^{\cE} = \{h \in \cJ^{\cE}:h_x = 0\text{ whenever }a_x > n\}.
  \end{align*}
\end{definition}

\begin{lemma}[Extension of cuspidal classes]\label{lemma:ordinary-compatible-graded}
  Let $\cJ^{\cE}(\widetilde G,\bfa)$ and its filtration be as in Definition~\ref{definition:ordinary-compatible-families}.
  For each $x = (\widetilde L,\mbf{L'}) \in \cE_+(\widetilde G,\bfa)$, let $q_x\colon \cI(\mbf{L'}) \to \mathcal{SI}(\mbf{L'})$ be the natural projection.
  If $h \in \cJ^{\cE}$, then $(q_x h_x)_x \in \cI_+^{\cE}(\widetilde G,\omega)$.
  For each integer $n \geq 0$, the map $h \mapsto (h_y)_{a_y = n}$ induces an isomorphism
  \begin{align*}
    \cF^n\cJ^{\cE}/\cF^{n-1}\cJ^{\cE}
    \xrightarrow{\ \sim\ }
    \bigoplus_{\substack{y = (\widetilde M,\mbf{M'}) \in \cE_+(\widetilde G,\bfa)\\a_y = n}}
    \cI_{\mathrm{cusp}}(\mbf{M'})^{A_y}.
  \end{align*}
\end{lemma}
\begin{proof}
  For $y = \cL_{\mbf{L'},+}(M')$, we have $(q_x h_x)_{M'} = q_y((h_x)_{M'})$ by definition.
  Thus, the first assertion follows from Lemma~\ref{lemma:quasisplit-relevance}.
  As in \cite[I.4.12, (2), and I.4.13]{MoeglinWaldspurger2016-StabilisationFormuleTracesTordue1}, with $\cI$ in place of $\mathcal{SI}$, injectivity follows since $a_y > a_x$ for $M' \subsetneq L'$.

  Conversely, we extend the given cuspidal classes by zero for $a_y > n$ and by descending induction for $a_x < n$.
  We prescribe $(h_x)_{M'} = h_y$ for every $M' \subsetneq L'$.
  By Construction~\ref{construction:levi-map} and the proof of Lemma~\ref{lemma:transfer-descent}, further constant terms along $L'(F)$-conjugate Levi subgroups agree up to $A_z$ for the corresponding datum $z$.
  Thus, $A_z$-invariance gives the compatibility in \cite[I.4.3, Lemma (ii)]{MoeglinWaldspurger2016-StabilisationFormuleTracesTordue1}.

  To apply the lemma on $L'_1$, we multiply the prescribed functions by a common factor $\chi \circ d$.
  Here $d = \operatorname{pr} \circ H_{L'_1}$, where $\operatorname{pr}$ projects $\fa_{L'_1}$ onto the span of $H_{L'_1}(C_1(F))$ and preserves $H_{L'_1}(L'_1(F))$.
  Since $d$ has compact kernel on $C_1(F)$ and $d(C_1(F))$ has finite index in $d(L'_1(F))$, we may choose $\chi \in \Cc(d(L'_1(F)))$ with $\int_{C_1(F)} \chi(d(cg))\,dc = 1$ for all $g \in L'_1(F)$.
  For any Levi subgroup $M' \subseteq L'$ and $f \in \Cc(\mbf{M'})$, we have $(\chi \circ d)f \in \Cc(M'_1(F))$, where $M'_1 = p^{-1}(M')$, and
  \begin{align*}
    \int_{C_1(F)} \lambda_1(c)\chi(d(cg))f(cg)\,dc = f(g) \qquad (g \in M'_1(F)).
  \end{align*}
  The resulting functions remain compatible since $H_{L'_1}$ is invariant under conjugation and trivial on unipotent radicals.

  In the Paley--Wiener Theorem \cite[Chapter 1, Sections 6.1--6.2]{MoeglinWaldspurger2018-FormuleTracesLocaleTordue}, we use the values of the tempered elliptic characters on these functions for the proper Levi subgroups and prescribe zero for $L'_1$.
  By the supplement to the theorem \cite[Chapter 1, pp.~128--129]{MoeglinWaldspurger2018-FormuleTracesLocaleTordue}, we may take a representative of finite Hecke type, enlarging the finite set of $K$-types at an archimedean place if necessary.

  Integration against $\lambda_1$ over $C_1(F)$ recovers the prescribed constant terms.
  Averaging over $A_x$ preserves them by $A_y$-invariance, since representatives in the adjoint torus act on each standard Levi subgroup through its adjoint group.
  We take $h_x = 0$ if all its prescribed constant terms vanish.
  Thus, $h$ has finite support by \cite[I.3.3, (3)]{MoeglinWaldspurger2016-StabilisationFormuleTracesTordue1}.
\end{proof}

\subsubsection{Inertial support and reduction to finite sums}\label{subsubsection:inertial-support-finite-sums}

For fixed $x$, we define $s(x,\pi)$ in terms of the inertial support of $\pi$ if $F$ is non-archimedean and its infinitesimal character if $F$ is archimedean.

\begin{definition}\label{definition:local-invariant}
  Let $x = (\widetilde L,\mbf{L'}) \in \cE_+(\widetilde G,\bfa)$ and $\pi \in \Pi(\mbf{L'})$.
  We define $s(x,\pi)$ as follows.
  \begin{enumerate}
    \item Suppose that $F$ is non-archimedean.
    Let $(J_1,\eta_1)$ represent the supercuspidal support of $\pi$ on $L'_1(F)$.
    The inertial support of $\pi$ is the class of $(J_1,\eta_1)$ up to $L'_1(F)$-conjugacy and unramified twist of $\eta_1$.
    We put $J = J_1/C_1$ and $z = \cL_{\mbf{L'},+}(J)$.
    By Construction~\ref{construction:auxiliary-data}, we may regard $\eta_1$ as a representation of the chosen auxiliary group for $z$.

    For fixed $z$, we let $x$ and the Levi class giving rise to $z$ vary.
    For each resulting auxiliary extension $J_i \to J$, let $U_i$ be the group of characters of $J(F)$ whose pullback to $J_i(F)$ is unramified.
    We denote by $X_{\mathrm{nr}}(J)$ the group of unramified characters of $J(F)$, i.e., those trivial on $\ker H_J$.
    We take $s(x,\pi)$ to be the pair consisting of $z$ and the orbit of $\eta_1$ under $A_z$ and twists by characters in the groups $U_i$.
    If all the maps $J_i \to J$ are isomorphisms, this orbit is the $A_z$-orbit of the inertial class of $(J,\eta_1)$.

    \item Suppose that $F$ is archimedean.
    We take $s(x,\pi)$ to be the image of the infinitesimal character of $\pi$ in the dual of a Cartan subalgebra of the complexified Lie algebra of $G$ modulo the Weyl group.
    We use the homomorphisms of centers in \cite[I.2.8, (5), and IV.2.1]{MoeglinWaldspurger2016-StabilisationFormuleTracesTordue1}, with the translations determined by the auxiliary embeddings, followed by the map for the Levi subgroup $L$ of $G$.
    For $F = \C$, we use restriction of scalars.
  \end{enumerate}
  In both cases, $s(x,\pi)$ is constant on the $A_x$-orbit of $\pi$.
  Indeed, in the non-archimedean case, $A_x$ preserves $z$ and the above orbit of $\eta_1$ by Constructions~\ref{construction:auxiliary-data} and~\ref{construction:levi-map}.
  In the archimedean case, adjoint conjugation fixes the infinitesimal character, and equivalent endoscopic data give the same image modulo the Weyl group of $G$.

  For $y = (\widetilde M,\mbf{M'}) \in \cE_+(\widetilde G,\bfa)$ and $\tau \in T_{\mathrm{ell}}(\mbf{M'})$, let $[\tau]$ be as in Definition~\ref{notation:character-orbits}.
  We put $s(y,[\tau]) = s(y,\sigma)$ for any irreducible character $\tr\sigma$ occurring in $I_\tau^{M'}$.
  This is independent of $\sigma$ by Lemma~\ref{lemma:finite-fixed-support} and of the representative of $[\tau]$ by $A_y$-invariance.
\end{definition}

\begin{lemma}\label{lemma:finite-sums}
  For each $x = (\widetilde L,\mbf{L'}) \in \cE_+(\widetilde G,\bfa)$, let $b_x(\pi) \in \C$ for $\pi \in \Pi(\mbf{L'})$.
  Suppose that each sum $\sum_\pi b_x(\pi)\tr\pi$ is finite on each local Hecke type in the sense of Definition~\ref{definition:local-Hecke-type}.
  Let $s$ be a value of the invariant $(x,\pi) \mapsto s(x,\pi)$ of Definition~\ref{definition:local-invariant}.
  \begin{enumerate}
    \item Only finitely many pairs $(x,\pi)$ satisfy $s(x,\pi) = s$ and $b_x(\pi) \ne 0$.
    \item Let $\ell \in \cL_{\mbf{L'}}^{\mathrm{rel}}$ and let $y = (\widetilde M,\mbf{M'})$ represent $\cL_{\mbf{L'},+}(\ell)$.
    For $\pi \in \Pi(\mbf{L'})$ and $\tau,\tau' \in T_{\mathrm{ell}}(\mbf{M'})$, if $\C I_{\tau'}^{M'} \in [\tau]$ and $n(\pi,\ell_*\tau') \ne 0$, then $s(x,\pi) = s(y,[\tau])$.
    \item For $h \in \cJ^{\cE}(\widetilde G,\bfa)$ as in Definition~\ref{definition:ordinary-compatible-families}, there exists $h^{(s)} \in \cJ^{\cE}$ of the same local Hecke types, with $h_x^{(s)} = 0$ if $h_x = 0$, such that
    \begin{align*}
      \tr\pi(h_x^{(s)}) = \mathbf1_{\{s(x,\pi)=s\}}\tr\pi(h_x)
      \qquad\text{if } b_x(\pi) \ne 0.
    \end{align*}
  \end{enumerate}
\end{lemma}

\begin{proof}
  By Lemma~\ref{lemma:finite-fixed-support} and Definition~\ref{definition:local-invariant}, it suffices for (2) to show that normalized parabolic induction preserves $s$.
  In the non-archimedean case, we obtain the same datum $z$ and the same orbit of the supercuspidal support by \cite[I.3.4]{MoeglinWaldspurger2016-StabilisationFormuleTracesTordue1} and Construction~\ref{construction:auxiliary-data}.
  In the archimedean case, the maps on infinitesimal characters compose by restriction of the auxiliary embeddings.

  For (1), suppose first that $F$ is non-archimedean.
  For fixed $z = \cL_{\mbf{L'},+}(J)$ as in Definition~\ref{definition:local-invariant}, only finitely many $x$ occur by \cite[I.3.3, (3)]{MoeglinWaldspurger2016-StabilisationFormuleTracesTordue1}, hence only finitely many $J_i \to J$ up to conjugacy.
  Let $C_i$ be the kernel of the auxiliary extension $J_i \to J$.
  Since $H^1(F,C_i) = 1$, pullback identifies $U_i$ with the kernel of $X_{\mathrm{nr}}(J_i) \to X_{\mathrm{nr}}(C_i)$.
  Its identity component is $X_{\mathrm{nr}}(J)$ by exactness on rational character spaces after tensoring with $\C$.
  Hence, the $U_i$ and their $A_z$-translates generate a finite group modulo $X_{\mathrm{nr}}(J)$.
  Thus, for fixed $s$ and the prescribed central character, only finitely many inertial classes occur.

  As in \cite[X.5.4, p.~1210]{MoeglinWaldspurger2016-StabilisationFormuleTracesTordue2}, we apply Definition~\ref{definition:local-Hecke-type} to each class.
  For each class, the category of smooth representations whose irreducible subquotients have supercuspidal support in this class has a finitely generated projective generator $P$ by \cite[VI.10.1, Theorem]{Renard2010-RepresentationsReductifsPadiques}.
  We take a compact open subgroup fixing a finite set of generators of $P$.
  Every irreducible object of this category is a quotient of $P$ and hence has a nonzero vector fixed by this subgroup.

  For $F$ archimedean, only finitely many $x$ occur, as in \cite[IX.8.6, p.~1129]{MoeglinWaldspurger2016-StabilisationFormuleTracesTordue2}.
  With the prescribed central character, the map on infinitesimal characters is an affine injection before passage to Weyl orbits.
  Hence, (1) follows from Lemma~\ref{lemma:finite-fixed-support}.

  For (3), let $f_x$ represent $h_x$ in the given Hecke type for each $x$.
  We use $d = \operatorname{pr} \circ H_{L'_1}$ and $\chi$ as in the proof of Lemma~\ref{lemma:ordinary-compatible-graded}.
  We construct operators $P_x$ acting on the traces by a common function $m$ of $s(x,\pi)$.
  For $F$ non-archimedean, we take $m = \mathbf1_{\{s\}}$.
  To obtain $P_x f_x$, we apply the Bernstein projector for the inertial classes corresponding to $s$ \cite[VI.7.2--VI.7.3]{Renard2010-RepresentationsReductifsPadiques} to $(\chi \circ d)f_x$ and integrate against $\lambda_1$.

  For $F$ archimedean, let $\fh_G$ and $\fh_{L'_1}$ be Cartan subalgebras of the complexified Lie algebras of $G$ and $L'_1$, respectively.
  Only finitely many pairs $(x,\pi)$ satisfy $b_x(\pi)\tr\pi(h_x) \ne 0$.
  We choose a Weyl-invariant polynomial $m$ on $\fh_G^*$ such that $m(s) = 1$ and $m(s(x,\pi)) = 0$ for all such pairs with $s(x,\pi) \ne s$.

  Let $\fh_{L'_1,\lambda_1}^*$ consist of the linear forms in $\fh_{L'_1}^*$ restricting to the differential $d\lambda_1$ on the complexified Lie algebra of $C_1$.
  Before passage to Weyl orbits, the map defining $s(x,\pi)$ identifies $\fh_{L'_1,\lambda_1}^*$ with an affine subspace of $\fh_G^*$ \cite[I.2.8, (5), and IV.2.1, pp.~442--443]{MoeglinWaldspurger2016-StabilisationFormuleTracesTordue1}.
  We restrict the polynomial $m$ to this affine subspace.
  We extend the resulting polynomial on $\fh_{L'_1,\lambda_1}^*$ to $\fh_{L'_1}^*$ and average the extension over the Weyl group of $L'_1$, which preserves the restriction.
  The Harish-Chandra isomorphism gives the operator $P_x$.

  In both cases, $P_x$ preserves the local Hecke type and acts on the trace of every $\pi \in \Pi(\mbf{L'})$ by $m(s(x,\pi))$.
  Let $M'$ be a relevant Levi subgroup of $L'$ and let $y = \cL_{\mbf{L'},+}(M')$.
  For $\sigma \in \Pi(\mbf{M'})$, we write $I_{M'}^{L'}(\sigma)$ for its normalized induction with respect to a parabolic subgroup of $L'$ with Levi subgroup $M'$.
  Since normalized parabolic induction preserves $s$ and $(h_x)_{M'} = h_y$, we have
  \begin{align*}
    \tr\sigma\bigl((P_x f_x)_{M'}\bigr)
    &= \tr I_{M'}^{L'}(\sigma)(P_x f_x)
     = m(s(y,\sigma))\tr I_{M'}^{L'}(\sigma)(f_x) \\
    &= m(s(y,\sigma))\tr\sigma(f_y) = \tr\sigma(P_y f_y).
  \end{align*}

  To deduce the equality of the two classes in $\cI(\mbf{M'})$, it remains to show that the traces of the representations in $\Pi(\mbf{L'})$ separate the classes of finite Hecke type in $\cI(\mbf{L'})$ for every $x = (\widetilde L,\mbf{L'})$.
  Let $f \in \Cc(\mbf{L'})$ be of finite Hecke type and suppose that $\tr\pi(f) = 0$ for every $\pi \in \Pi(\mbf{L'})$.
  Then, $(\chi \circ d)f \in \Cc(L'_1(F))$.
  Let $\rho$ be an irreducible admissible representation of $L'_1(F)$ with character $\omega_\rho$ on $C_1(F)$.
  Averaging over $C_1(F) \cap \ker d$ gives $\tr\rho\bigl((\chi \circ d)f\bigr) = 0$ unless $\omega_\rho = \lambda_1$ on this subgroup.

  Suppose now that $\omega_\rho = \lambda_1$ on this subgroup.
  We put $\Lambda = d(L'_1(F))$ and $\Lambda_0 = d(C_1(F))$.
  Then, $\omega_\rho/\lambda_1$ gives a character of $\Lambda_0$, which we extend to a character $\beta$ of $\Lambda$.
  We put $\rho_0 = \rho \otimes (\beta \circ d)^{-1}$.
  Since $\Lambda/\Lambda_0$ is finite and the integral below is $\Lambda_0$-periodic, we have the Fourier expansion
  \begin{align*}
    \int_{C_1(F)} \chi(u + d(c))\beta(u + d(c))\,dc
    = \sum_{\nu \in (\Lambda/\Lambda_0)^\vee} b_\nu \nu(u)
    \qquad (u \in \Lambda).
  \end{align*}
  Since $f(cg) = \lambda_1(c)^{-1}f(g)$, integration first over $C_1(F)$ gives
  \begin{align*}
    \tr\rho\bigl((\chi \circ d)f\bigr) = \sum_{\nu \in (\Lambda/\Lambda_0)^\vee}
    b_\nu \tr\bigl(\rho_0 \otimes (\nu \circ d)\bigr)(f) = 0,
  \end{align*}
  as each twist has character $\lambda_1$ on $C_1(F)$.
  Thus, the image of $(\chi \circ d)f$ in $\cI(L'_1)$ is zero by \cite[Chapter 1, Section 6.1]{MoeglinWaldspurger2018-FormuleTracesLocaleTordue}.
  Integration against $\lambda_1$ recovers $f$ as in the proof of Lemma~\ref{lemma:ordinary-compatible-graded}, so its image in $\cI(\mbf{L'})$ is also zero.

  Thus, the class $P_x h_x$ of $P_x f_x$ is independent of the choice of $f_x$, and the trace identity above gives $(P_x h_x)_{M'} = P_y h_y$.
  Similarly, $P_x$ commutes with $A_x$ since $s(x,\pi)$ is constant on each $A_x$-orbit.
  Hence, $h^{(s)} = (P_x h_x)_x$ has the required properties.
\end{proof}

\subsubsection{Proof of Theorem~\ref{theorem:Arthur-3.5.2}}\label{subsubsection:proof-local-vanishing}

We denote by $c'_x(\pi)$ the coefficient of $\tr\pi$ in the average $S_x^{A_x}$ of $S_x$ over $A_x$.
Since $0 \leq c_x(\pi) \leq |A_x|c'_x(\pi)$, it suffices to show that $c'_x(\pi) = 0$ for all $x$ and $\pi$.
The averaged coefficients are still finite on each local Hecke type, since we need only consider the finitely many translates of that type under $A_x$.

For $h \in \cJ^{\cE}$, Lemma~\ref{lemma:ordinary-compatible-graded} and Proposition~\ref{proposition:transfer-isomorphisms} give a test function $f$ such that $f_x = q_x h_x$ for every $x = (\widetilde L,\mbf{L'})$.
Since $h_x$ is of finite Hecke type and $A_x$-invariant, the vanishing hypothesis gives
\begin{align}\label{equation:ordinary-compatible-vanishing}
  \sum_x\sum_{\pi \in \Pi(\mbf{L'})}c'_x(\pi)\tr\pi(h_x) = 0
  \qquad(h \in \cJ^{\cE}).
\end{align}

We fix a value $s$ of $s(x,\pi)$ (Definition~\ref{definition:local-invariant}) and apply \eqref{equation:ordinary-compatible-vanishing} to $h^{(s)}$ of Lemma~\ref{lemma:finite-sums}(3) with $b_x(\pi) = c'_x(\pi)$.
For every $h \in \cJ^{\cE}$ we obtain
\begin{align*}
  \sum_{\substack{x,\pi\\s(x,\pi)=s}} c'_x(\pi)\tr\pi(h_x) = 0.
\end{align*}
By Lemma~\ref{lemma:finite-sums}(1), this sum is finite independently of $h$.

We now apply Corollary~\ref{corollary:elliptic-character-expansion} and Proposition~\ref{proposition:elliptic-support}(1) to each $\tr\pi(h_x)$.
For each triple $\tau = (M,\sigma,\widetilde r)$ in \eqref{eq:elliptic-character-expansion}, let $\lambda$ be the real exponent of $\sigma$.
In the Levi subgroup centralizing $\lambda$, we apply the inverse of the bijection in \cite[Chapter 1, proof of Proposition 2.12, (2), pp.~49--50]{MoeglinWaldspurger2018-FormuleTracesLocaleTordue} to the tempered triple $(M,\sigma \otimes e^{-\lambda},\widetilde r)$.

For $\ell \in \cL_{\mbf{L'}}^{\mathrm{rel}}$, let $M'_\ell$ represent $\ell$ and let $y = (\widetilde M,\mbf{M'})$ represent $\cL_{\mbf{L'},+}(\ell)$.
As in Definition~\ref{notation:induced-triple}, we regard $\tau \in T_{\mathrm{ell}}(\mbf{M'})$ as an elliptic triple on $M'_\ell$.
By Definition~\ref{definition:ordinary-compatible-families}, $(h_x)_{M'_\ell} = h_y$.
Each $W^{L'}(M'_\ell)$-orbit of lines $\C I_\tau^{M'_\ell}$ has total weight $1$ since, by Definition~\ref{notation:orbit-weight},
\begin{align}\label{eq:Weyl-orbit-weight}
  \gamma^{L'}_{M'_\ell}(\tau)
  = \frac{1}{\bigl|W^{L'}(M'_\ell) \cdot (\C I_\tau^{M'_\ell})\bigr|}.
\end{align}
Restoring the twist by $e^\lambda$ in each term, we rewrite \eqref{eq:elliptic-character-expansion} as
\begin{align}\label{eq:Levi-character-expansion}
  \tr\pi(h_x) =
  \sum_{\ell \in \cL_{\mbf{L'}}^{\mathrm{rel}}}
  \sum_{\tau \in T_{\mathrm{ell}}(\mbf{M'})}
  \gamma^{L'}_{M'_\ell}(\tau)\, n(\pi,\ell_*\tau)
  I_\tau^{M'}(h_y).
\end{align}

We substitute \eqref{eq:Levi-character-expansion} in the finite sum for $s$ and group the terms first by $y$ and then by the $A_y$-orbit $[\tau]$.
By Lemma~\ref{lemma:finite-sums}(2), only $s(y,[\tau]) = s$ occurs, and every term contributing to such an orbit has $s(x,\pi) = s$.
Since $h_y$ is $A_y$-invariant, only the orbits $[\tau]$ with $(I_\tau^{M'})^{A_y} \ne 0$ contribute.
The coefficient of $I_{[\tau]}^{M'}$ is
\begin{align}\label{eq:fibre-grouped-coefficient}
  C_{y, [\tau]} = {}&
  \sum_{x = (\widetilde L,\mbf{L'})}
  \sum_{\ell \in \cL_{\mbf{L'},+}^{-1}(y)}
  \sum_{\pi \in \Pi(\mbf{L'})}
  \sum_{\substack{\tau' \in T_{\mathrm{ell}}(\mbf{M'})\\ \C I_{\tau'}^{M'} \in [\tau]}}
  c'_x(\pi)\,
  \gamma^{L'}_{M'_\ell}(\tau')\,
  n(\pi,\ell_*\tau').
\end{align}
Thus, for the fixed $s$ we have
\begin{align}\label{equation:grouped-ordinary-vanishing}
  \sum_{\substack{y,[\tau]\\s(y,[\tau])=s}} C_{y,[\tau]}I_{[\tau]}^{M'}(h_y) = 0
  \qquad(h \in \cJ^{\cE}).
\end{align}

We prove $C_{y,[\tau]} = 0$ by induction on $a_y = a_{\widetilde M}^{\widetilde G}$ for $y = (\widetilde M,\mbf{M'})$.
Suppose that the assertion holds for $a_y < n$, a vacuous hypothesis for $n = 0$.
We take $h \in \cF^n\cJ^{\cE}$.
Since $h_y = 0$ for $a_y > n$, only the terms with $a_y = n$ remain in \eqref{equation:grouped-ordinary-vanishing}.
By Lemma~\ref{lemma:ordinary-compatible-graded}, we may vary these $h_y$ independently among the classes of finite Hecke type in $\cI_{\mathrm{cusp}}(\mbf{M'})^{A_y}$.
Since only finitely many orbits occur, Proposition~\ref{proposition:elliptic-separation}(2) gives $C_{y,[\tau]} = 0$ for $a_y = n$.

Suppose, to the contrary, that $c'_x(\pi) > 0$ for some $(x,\pi)$.
We fix $s = s(x,\pi)$ and use the norm of Construction~\ref{construction:norm}.
For a Levi subgroup $L_1$ of an auxiliary group as in Construction~\ref{construction:auxiliary-data}, we put $\dim^\natural L_1 = \dim(L_1/C_1)$.
Among the pairs with this $s$ and positive coefficient, we choose $(x_0,\pi_0)$ with $\|\Lambda_{\pi_0}\|$ maximal and, subject to this, with $\dim^\natural M_{\pi_0}$ minimal.
By Lemma~\ref{lemma:quasisplit-relevance}, the image of $M_{\pi_0}$ in the endoscopic group for $x_0$ defines a datum $y_0 \in \cE_+(\widetilde G,\bfa)$.

For $\pi \in \Pi(\mbf{L'})$, we have $\tau_\pi = (M_\pi,\sigma_\pi,1)$ and $\Lambda_{\tau_\pi} = \Lambda_\pi$ by Definition~\ref{definition:elliptic-character-lines}.
For $\sigma_\pi = \sigma_t \otimes e^\lambda$, our choice $\widetilde r = 1$ gives $R_Q(\sigma_t,1) = \mathrm{id}$.
By \eqref{eq:equal-exponents} and \eqref{eq:R-Fourier}, we obtain
\begin{align}\label{eq:positive-leading-coefficient}
  n(\pi,\tau_\pi) = \langle\rho_\pi,\tau_\pi\rangle
  = \frac{\dim\xi_\pi}{|R(\sigma_\pi)|} > 0.
\end{align}
In particular, $n(\pi_0,\tau_{\pi_0}) \ne 0$, so $s(y_0,[\tau_{\pi_0}]) = s$ by Lemma~\ref{lemma:finite-sums}(2).
By Proposition~\ref{proposition:elliptic-separation}(3), the $A_{y_0}$-average of $I_{\tau_{\pi_0}}^{M_{\pi_0}} = \tr\sigma_{\pi_0}$ is nonzero.
Thus, $C_{y_0,[\tau_{\pi_0}]} = 0$.
For a contradiction, we show that $C_{y_0,[\tau_{\pi_0}]} > 0$ using \eqref{eq:fibre-grouped-coefficient}.
\begin{enumerate}
  \item[(i)] \emph{Every summand is nonnegative.}
  By Lemma~\ref{lemma:finite-sums}(2), every nonzero summand of $C_{y_0,[\tau_{\pi_0}]}$ comes from a pair $(x,\pi)$ with $s(x,\pi) = s$.
  For such a summand, we choose a standard representation $\rho$ such that $n(\pi,\rho)\langle\rho,\ell_*\tau'\rangle \ne 0$.
  As in the proof of Proposition~\ref{proposition:elliptic-support}(2), we have $\Lambda_\rho = \Lambda_{\ell_*\tau'}$.
  By Construction~\ref{construction:norm} and our choice of $\pi_0$, we have
  \begin{align*}
    \|\Lambda_\rho\| = \|\Lambda_{\ell_*\tau'}\| = \|\Lambda_{\pi_0}\| \geq \|\Lambda_\pi\|.
  \end{align*}
  Thus, $\rho = \rho_\pi$ by \eqref{eq:exponent-triangularity}.
  In particular, $n(\pi',\rho) = 0$ in \eqref{eq:standard-expansion} for every other Langlands quotient $\pi'$ with $c'_x(\pi') > 0$.

  Since $\langle\rho_\pi,\ell_*\tau'\rangle \ne 0$, we have $M_\pi \subset M_{\ell_*\tau'}$ up to conjugacy by Proposition~\ref{proposition:elliptic-support}(2).
  Since $\|\Lambda_\pi\| = \|\Lambda_{\pi_0}\|$, we have $\dim^\natural M_\pi \geq \dim^\natural M_{\pi_0} = \dim^\natural M_{\ell_*\tau'}$ by our choice of $\pi_0$.
  Thus, the two Levi subgroups are conjugate, so $\ell_*\tau' = \tau_\pi$ by Proposition~\ref{proposition:elliptic-support}(2).
  Hence, $n(\pi,\ell_*\tau') > 0$ by \eqref{eq:positive-leading-coefficient}.
  Since $\gamma^{L'}_{M'_\ell}(\tau') > 0$ by \eqref{eq:Weyl-orbit-weight}, every nonzero summand of $C_{y_0,[\tau_{\pi_0}]}$ is positive.

  \item[(ii)] \emph{At least one summand is nonzero.}
  For $(x_0,\pi_0)$, we take $\ell$ to be the class of the image of $M_{\pi_0}$ and $\tau'$ to correspond to $(M_{\pi_0},\sigma_{\pi_0},1)$.
  Then, $\ell_*\tau' = \tau_{\pi_0}$, so this summand is positive by \eqref{eq:Weyl-orbit-weight}, \eqref{eq:positive-leading-coefficient} and our choice of $(x_0,\pi_0)$.
\end{enumerate}
This contradicts $C_{y_0,[\tau_{\pi_0}]} = 0$.\qed

\Needspace{11\baselineskip}
\subsection{The global vanishing theorem}\label{subsection:global}

Let $F$ be a number field with ring of ad\`{e}les $\A_F$ and Weil group $W_F$.
We denote by $S_{\R}$ the set of real places of $F$.
We fix a quasi-split connected reductive group $G$ over $F$, an $F$-pinning of $G$, and an $F$-automorphism $\theta$ of finite order preserving this pinning.
We identify the twisted space $\widetilde G = G \rtimes \theta$ with the coset $G\theta$ in $G \rtimes \langle\theta\rangle$.
Let
\begin{align*}
  \bfa \in H^1(W_F, Z(\widehat G))/\ker^1(W_F, Z(\widehat G))
\end{align*}
correspond to a unitary automorphic character $\omega$ of $G(\A_F)$ trivial on $Z(G)(\A_F)^\theta$.
As in \cite[VI.1.1]{MoeglinWaldspurger2016-StabilisationFormuleTracesTordue2}, we denote by $\ker^1(W_F,Z(\widehat G))$ the kernel of the localization map
\begin{align*}
  H^1(W_F,Z(\widehat G)) \longrightarrow \prod_v H^1(W_{F_v},Z(\widehat G)).
\end{align*}
We use the global $K$-space $K\widetilde G$ and the map $\pi_{\mathrm{sc}}$ of Definition~\ref{notation:K-space}.

\begin{lemma}\label{lemma:global-localization}
  The localization map from the set of global components of $K\widetilde G$ to the product of the sets of local components at the real places is a bijection
  \begin{align*}
    \pi_{\mathrm{sc}}H^1(F, G_{\mathrm{sc}}) \cap H^1(F, G)^\theta
    \xrightarrow{\ \sim\ }
    \prod_{v \in S_{\R}}
    \left(\pi_{\mathrm{sc}}H^1(F_v, G_{\mathrm{sc}}) \cap H^1(F_v, G)^\theta\right).
  \end{align*}
\end{lemma}

\begin{proof}
  This is \cite[VI.1.16, Lemma, p.~616]{MoeglinWaldspurger2016-StabilisationFormuleTracesTordue2}.
\end{proof}

We denote by $\cE_{\mathrm{ell}}(\widetilde G,\bfa)$ the set of equivalence classes of relevant elliptic endoscopic data.
We use the sets of places $V_{\mathrm{ram}}$ and $V_{\mathrm{ram}}(\mathbf{G'})$ of \cite[VI.1.1 and VI.3.1]{MoeglinWaldspurger2016-StabilisationFormuleTracesTordue2}.
For each $\mathbf{G'} \in \cE_{\mathrm{ell}}(\widetilde G,\bfa)$, we choose unitary auxiliary data unramified outside $V_{\mathrm{ram}}(\mathbf{G'})$ by \cite[VI.3.3, Lemma]{MoeglinWaldspurger2016-StabilisationFormuleTracesTordue2}.
As in Construction~\ref{construction:auxiliary-data}, we denote by $\Pi(\mathbf{G'})$ the set of isomorphism classes of irreducible admissible representations of $G'_1(\A_F)$ on which $C_1(\A_F)$ acts by $\lambda_1$.

We fix a nontrivial additive character $\psi = \prod_v \psi_v$ of $\A_F/F$ and include in $V_{\mathrm{ram}}$ the finite places where $\psi_v$ does not have conductor $\mathcal O_v$.
We use Construction~\ref{construction:transfer-factor-normalization} at each place $v$ with $\psi_v$, the fixed $F$-pinning and the same auxiliary extension $p\colon G'_1 \to G'$ over $F$.
Both terms of $V_{\widetilde G,\mbf{G'}}$ are defined over $\R$ and factor through a finite quotient of $\Gamma_F$.
Thus, by the Fr\"ohlich--Queyrut Theorem as proved in \cite[(1.2.1) and (1.6)]{Deligne1976-ConstantesLocalesEquationFonctionelleFonctionArtin} and \cite[(3.6.1)]{Tate1979-NumberTheoreticBackground}, we have
\begin{align*}
  \prod_v \epsilon_L(V_{\widetilde G,\mbf{G'}}|_{W_{F_v}},\psi_v) = 1.
\end{align*}

By \cite[Lemma 3.3.B]{KottwitzShelstad1999-FoundationsTwistedEndoscopy} and Zariski density, we may choose a rational matching pair satisfying \cite[VI.3.6, (Hyp) and (1)--(2)]{MoeglinWaldspurger2016-StabilisationFormuleTracesTordue2}, since $H^1(F,C_1) = 1$.
We use a common diagram and global $a$- and $\chi$-data.
Then, the $\Delta_{\mathrm{II}}$ have product $1$ and the pairings defining $\Delta_{\mathrm I}^{\mathrm{new}}$ and $\Delta_{\mathrm{III}}$ come from global classes.
Thus, the product of the local factors and the global factor both equal $1$ by \cite[Lemma C.1.B and (C.2.3)]{KottwitzShelstad1999-FoundationsTwistedEndoscopy} and \cite[VI.3.6, p.~658 and (12)--(13)]{MoeglinWaldspurger2016-StabilisationFormuleTracesTordue2}.
The product formula follows by taking ratios as in \cite[VI.3.6, Proposition (ii), VI.3.7 and VI.3.10]{MoeglinWaldspurger2016-StabilisationFormuleTracesTordue2}.

We fix a character $\chi_{G'_1}$ of the split central subgroup $A_{G'_1,\infty}$ of \cite[VI.1.3 and X.5.1]{MoeglinWaldspurger2016-StabilisationFormuleTracesTordue2} agreeing with $\lambda_1$ on $A_{G'_1,\infty} \cap C_1(\A_F)$.
For $\pi' = \bigotimes'_v \pi'_v \in \Pi(\mathbf{G'})$, we put $x_v = (\widetilde L_v,\mbf{L}'_v) = \cL_{\mathbf{G}'_v,+}(G'_v)$ and denote by $\pi_v$ the representation of the auxiliary group for $x_v$ corresponding to $\pi'_v$ as in Construction~\ref{construction:auxiliary-data}.
At each archimedean place $v$, the image of the infinitesimal character of $\pi'_v$ in \cite[X.5.3]{MoeglinWaldspurger2016-StabilisationFormuleTracesTordue2} is $s(x_v,\pi_v)$.

\begin{definition}\label{definition:global-Hecke-type}
  For a global Hecke type, we fix a finite set of places $S$ containing the archimedean places and those where $(G,\widetilde G,\bfa)$ is ramified.
  For each $\mathbf{G'}$ such that both $\mathbf{G'}$ and its auxiliary data are unramified outside $S$, we choose local Hecke types as in Definition~\ref{definition:local-Hecke-type} at the places in $S$ and hyperspecial subgroups elsewhere.
  The pair $(\mathbf{G'},\pi')$ contributes if $\pi'_v$ has a nonzero fixed vector under the chosen subgroup at every finite place and contains one of the prescribed types at every archimedean place.
\end{definition}

\begin{theorem}
  We fix an infinitesimal character\label{theorem:Arthur-3.5.1} $\zeta = (\zeta_v)_{v \mid \infty}$ of $\prod_{v \mid \infty} G(F_v)$.
  For each $\mathbf{G'} \in \cE_{\mathrm{ell}}(\widetilde G,\bfa)$, let $S_{\mathbf{G'}}$ be a stable distribution with an expansion
  \begin{align*}
    S_{\mathbf{G'}} = \sum_{\pi' \in \Pi(\mathbf{G'})}
    c_{\mathbf{G'}}(\pi')\tr(\pi'),\qquad c_{\mathbf{G'}}(\pi') \geq 0.
  \end{align*}
  \Needspace{5\baselineskip}
  Suppose that the following conditions hold.
  \begin{enumerate}
    \item If $c_{\mathbf{G'}}(\pi') \ne 0$, then $A_{G'_1,\infty}$ acts on $\pi'$ by $\chi_{G'_1}$.
    \item If $c_{\mathbf{G'}}(\pi') \ne 0$, then $s(x_v,\pi_v) = \zeta_v$ at every archimedean place $v$.
    \item For each global Hecke type, only finitely many pairs $(\mathbf{G'},\pi')$ with $c_{\mathbf{G'}}(\pi') \ne 0$ contribute to this type.
  \end{enumerate}
  For a decomposable test function $f \in \Cc(K\widetilde G(\A_F))$, we denote by $f_{\mathbf{G'}}$ its transfer to $\mathbf{G'}$.
  If
  \begin{align*}
    \sum_{\mathbf{G'} \in \cE_{\mathrm{ell}}(\widetilde G,\bfa)}
    S_{\mathbf{G'}}(f_{\mathbf{G'}}) = 0
  \end{align*}
  for every such $f$, then all the coefficients $c_{\mathbf{G'}}(\pi')$ vanish.
\end{theorem}

\begin{proof}
  As in \cite[Section 3.5, pp.~161--163]{Arthur2013-EndoscopicClassificationRepresentations}, we group the terms according to their localizations at a sufficiently large finite set $S \supset V_{\mathrm{ram}}$ of places.
  Since the choice of $S$ is part of the global Hecke type in Definition~\ref{definition:global-Hecke-type}, (3) applies also after enlarging $S$.
  At each place $v \notin S$, we take the characteristic function of $K_{G,v}\theta$, where $K_{G,v}$ is the hyperspecial subgroup associated to the pinning.

  Suppose that $\mathbf{G'}$ is ramified at a place $v \notin S$.
  By \cite[VII.2.1, (3), and X.7.5]{MoeglinWaldspurger2016-StabilisationFormuleTracesTordue2}, the associated character of $G_\sharp(F_v)$, where $G_\sharp = G/Z(G)^\theta$, is nontrivial on the integral points of the corresponding maximal torus in the hyperspecial subgroup.
  Since these points preserve $K_{G,v}\theta$ by conjugation, the transformation formula of \cite[I.2.7]{MoeglinWaldspurger2016-StabilisationFormuleTracesTordue1} implies that the transfer of this function is zero.

  Only finitely many relevant elliptic data are unramified outside $S$ by \cite[X.7.5]{MoeglinWaldspurger2016-StabilisationFormuleTracesTordue2}.
  We give the hyperspecial subgroups volume $1$, using the quotient measure in the presence of $C_1$.
  With the normalization of Construction~\ref{construction:transfer-factor-normalization}, the transferred unit of \cite[I.6.4]{MoeglinWaldspurger2016-StabilisationFormuleTracesTordue1} has trace $1$ on a spherical irreducible representation and $0$ on every other irreducible representation.

  At each place $v \in S$, we apply Lemma~\ref{lemma:transfer-descent} with $M' = G'_v$.
  Since the constant term along $G'_v$ is the identity, the transfer to $\mathbf{G}'_v$ is $T_+(f_v)_{x_v}$ even if $\mathbf{G}'_v$ is not elliptic.
  We put $x_S = (x_v)_{v \in S}$, $\pi_S = \bigotimes_{v \in S}\pi_v$, and
  \begin{align*}
    c_{x_S}(\pi_S) =
    \sum_{\substack{(\mathbf{G'},\pi') \mapsto (x_S,\pi_S)\\
    (\mathbf{G'},\pi')\ \mathrm{unramified\ outside}\ S}}
    c_{\mathbf{G'}}(\pi').
  \end{align*}

  At each place $v \in S$, let $G'_i$ be the auxiliary group chosen for $x_v$ and $G'_j$ the localization of the global auxiliary group for $\mathbf{G'}$.
  We use the projections $p_i$ and $p_j$ of $(G'_i \times_{G'_v} G'_j)(F_v)$ and the character $\lambda_{ij}$ of Construction~\ref{construction:auxiliary-data}.
  At a finite place, we take the image under $p_j$ of a compact open subgroup of $\ker\lambda_{ij}$ mapping into the prescribed subgroup under $p_i$.
  At infinity, we choose a maximal compact subgroup $K_{ij}$ of the fiber product with projections $K_i$ and $K_j$.
  We pull each prescribed $K_i$-type back to $K_{ij}$ by $p_i$ and tensor it with $\lambda_{ij}^{-1}$.
  By the prescribed central character, $K_{ij} \cap \ker p_j$ acts trivially, so the resulting representation descends to $K_j$.
  Thus, the local Hecke types for the $x_v$, $v \in S$, determine a global Hecke type for each $\mathbf{G'}$ in the sum.
  By (3), $c_{x_S}(\pi_S)$ is therefore a finite sum of nonnegative terms.

  At each place $v \in S$, let $h_v = (h_{v,x})_x \in \cJ^{\cE}$.
  By Lemma~\ref{lemma:ordinary-compatible-graded} and Proposition~\ref{proposition:transfer-isomorphisms}, we may choose $f_v$ such that the parabolic descent of $f_v$ to $\widetilde L$ transfers to $q_x h_{v,x}$ for every $x = (\widetilde L,\mbf{L'})$.
  By Lemma~\ref{lemma:global-localization} and \cite[VI.1.16]{MoeglinWaldspurger2016-StabilisationFormuleTracesTordue2}, we may choose the functions $f_v$ independently on all the components of the $K$-spaces at the real places.
  Since $S_{\mathbf{G'}}$ is stable, we may evaluate its character expansion on the classes $h_{v,x_v}$ at the places $v \in S$.
  By the product formula and the computation outside $S$, we obtain
  \begin{align*}
    \sum_{x_S,\pi_S} c_{x_S}(\pi_S)
      \prod_{v \in S} \tr\pi_v(h_{v,x_v}) = 0.
  \end{align*}

  By the invariance of $h_{v,x_v}$, we may replace $c_{x_S}(\pi_S)$ by its average $c'_{x_S}(\pi_S)$ over $\prod_{v \in S} A_{x_v}$.
  At infinity, we put $s_v = \zeta_v$ by (2) and the $A_{x_v}$-invariance of $s(x_v,\pi_v)$ in Definition~\ref{definition:local-invariant}.
  At each finite place $v \in S$, we fix $s_v$ and apply to $h_v$ the projection in the proof of Lemma~\ref{lemma:finite-sums}(3) with $m = \mathbf1_{\{s_v\}}$.
  Thus, we obtain
  \begin{align*}
    \sum_{\substack{x_S,\pi_S\\s(x_v,\pi_v) = s_v\ (v \in S)}}
      c'_{x_S}(\pi_S) \prod_{v \in S} \tr\pi_v(h_{v,x_v}) = 0.
  \end{align*}
  For fixed $(s_v)_{v \in S}$, the proof of Lemma~\ref{lemma:finite-sums}(1) gives finitely many inertial classes at the finite places in $S$ and finitely many $\pi_v$ at infinity.
  Thus, (3) and the finiteness of $\prod_{v \in S} A_{x_v}$ give a finite sum independently of the $h_v$.

  We now apply \eqref{eq:Levi-character-expansion} to $\tr\pi_v(h_{v,x_v})$ for each $v \in S$.
  For each $v \in S$, let $\ell_v$ be an $L'_v(F_v)$-conjugacy class of Levi subgroups of $L'_v$, represented by $M'_{\ell_v}$, and let $y_v = (\widetilde M_v,\mbf{M}'_v)$ represent $\cL_{\mbf{L}'_v,+}(\ell_v)$.
  We group the terms first by $y_S = (y_v)_{v \in S}$ and then by $[\tau_S] = ([\tau_v])_{v \in S}$, where $[\tau_v]$ is the $A_{y_v}$-orbit of $\C I_{\tau_v}^{M'_v}$ for $\tau_v \in T_{\mathrm{ell}}(\mbf{M}'_v)$ (Definition~\ref{notation:character-orbits}).
  Since each $h_{v,y_v}$ is $A_{y_v}$-invariant, we need only consider the pairs $(y_S,[\tau_S])$ for which
  \begin{align*}
    (I_{\tau_v}^{M'_v})^{A_{y_v}} \ne 0 \qquad (v \in S).
  \end{align*}
  As in \eqref{eq:fibre-grouped-coefficient}, the coefficient $C_{y_S,[\tau_S]}$ of $\prod_{v \in S} I_{[\tau_v]}^{M'_v}(h_{v,y_v})$ is the sum of the terms
  \begin{align*}
    c'_{x_S}(\pi_S) \prod_{v \in S}
    \gamma^{L'_v}_{M'_{\ell_v}}(\tau'_v)\,
    n(\pi_v,\ell_{v,*}\tau'_v).
  \end{align*}
  Here $\C I_{\tau'_v}^{M'_v} \in [\tau_v]$, and $\ell_{v,*}\tau'_v$ is the triple induced to $L'_v$ after identifying the data for $M'_v$ and $M'_{\ell_v}$ as in Definition~\ref{notation:induced-triple}.

  We prove $C_{y_S,[\tau_S]} = 0$ by applying the induction on $a_{y_v}$ in the proof of Theorem~\ref{theorem:Arthur-3.5.2} at each place $v \in S$ in turn.
  Keeping the other $h_w$ fixed, we vary $h_{v,y_v}$ among the classes of finite Hecke type in $\cI_{\mathrm{cusp}}(\mbf{M}'_v)^{A_{y_v}}$ by Lemma~\ref{lemma:ordinary-compatible-graded} and separate the orbits $[\tau_v]$ by Proposition~\ref{proposition:elliptic-separation}(2).

  Suppose, to the contrary, that $c'_{x_S}(\pi_S) > 0$ for some pair $(x_S,\pi_S)$.
  We fix $s_v = s(x_v,\pi_v)$ for $v \in S$ and order the places as $v_1,\ldots,v_m$.
  As in the proof of Theorem~\ref{theorem:Arthur-3.5.2}, $\dim^\natural M_{\pi_v}$ is the dimension of the image of $M_{\pi_v}$ in $L'_v$.
  Among the pairs with these $s_v$ and positive coefficient, we choose $(x_{S,0},\pi_{S,0})$ for which
  \begin{align*}
    \bigl((\|\Lambda_{\pi_{v_i}}\|,-\dim^\natural M_{\pi_{v_i}})\bigr)_{1 \leq i \leq m}
  \end{align*}
  is lexicographically maximal.
  For $x_{v,0} = (\widetilde L_{v,0},\mbf{L}'_{v,0})$ and the local factor $\pi_{v,0}$ of $\pi_{S,0}$, let $y_v$ be the datum of the image of $M_{\pi_{v,0}}$ in $L'_{v,0}$ and let $\tau_v = \tau_{\pi_{v,0}}$.
  By \eqref{eq:positive-leading-coefficient} and Lemma~\ref{lemma:finite-sums}(2), we have $s(y_v,[\tau_v]) = s_v$ for every $v \in S$.
  Moreover, $(I_{\tau_v}^{M'_v})^{A_{y_v}} \ne 0$ by Proposition~\ref{proposition:elliptic-separation}(3).
  Thus, $C_{y_S,[\tau_S]} = 0$.

  By Lemma~\ref{lemma:finite-sums}(2), every nonzero summand has the prescribed invariants $s_v$.
  We apply (i) of the proof of Theorem~\ref{theorem:Arthur-3.5.2} successively at $v_1,\ldots,v_m$.
  Once the preceding entries agree, lexicographic maximality gives the required inequality at $v_i$, and (i) gives equality and positivity of the local factor.
  Thus, every nonzero summand is positive, and $(x_{S,0},\pi_{S,0})$ contributes such a summand by (ii) applied at each place in $S$.
  This contradicts $C_{y_S, [\tau_S]} = 0$.

  Thus, $c'_{x_S}(\pi_S) = 0$ for every pair $(x_S,\pi_S)$.
  Since the coefficients $c_{x_S}(\pi_S)$ are nonnegative, they all vanish as well.
  For any global pair $(\mathbf{G'},\pi')$, we choose $S$ and the local Hecke types so that the pair contributes.
  Then, $0 \leq c_{\mathbf{G'}}(\pi') \leq c_{x_S}(\pi_S) = 0$, as desired.
\end{proof}

\vskip 10pt

\section{\texorpdfstring{Application to $\PGSO_8$ with triality automorphism}{Application to PGSO(8) with triality}}\label{section:triality}

Let $(V,q)$ be a split quadratic space of dimension $8$ over the number field $F$.
We put $G = \PGSO(V,q)$.
We fix an $F$-pinning of $G$ and choose a triality automorphism $\theta$ of order $3$ preserving this pinning.
We consider the quasi-split twisted space $\widetilde G = G \rtimes \theta$, with $\bfa = 1$ and $\omega = 1$.
As in Section~\ref{subsection:global}, we identify $\widetilde G$ with the coset $G\theta$ in $G \rtimes \langle\theta\rangle$.
As in Definition~\ref{notation:K-space}, the components $\widetilde G_z = G_z \rtimes \theta_z$ of the global $K$-space $K\widetilde G$ are indexed by
\begin{align*}
  z \in \pi_{\mathrm{sc}}H^1(F,\operatorname{Spin}_8) \cap H^1(F,\PGSO_8)^\theta.
\end{align*}
As in \cite[Sections 4.1 and 7.1]{Gan2026-TrialityAdjointLiftingGL3}, the octonion algebra corresponding to $z$ gives its norm form $(V_z,q_z)$, the group $G_z = \PGSO(V_z,q_z)$ and the triality automorphism $\theta_z$.
There is one component at each non-archimedean or complex place and there are two at each real place, corresponding to the split and division octonion algebras.
Thus, by Lemma~\ref{lemma:global-localization}, there are $2^{|S_{\R}|}$ global components.

\begin{definition}\label{definition:weak-lift}
 For an automorphic representation $\pi$ of a reductive group $J$ over $F$, we denote by $c_J(\pi) = (c_v(\pi_v))_v$ its family of Satake parameters at the unramified places.
 Here $c_v(\pi_v)$ is the $\widehat J$-conjugacy class in the Frobenius coset of ${}^LJ$ corresponding, under the normalized Satake isomorphism, to the character of the spherical Hecke algebra acting on the unramified vector.
 We identify two families if they agree outside a finite set of places.
 We denote by $\zeta_J(\pi_\infty)$ the infinitesimal character of $\pi_\infty$.

 We fix a finite set $S$ containing the archimedean places and the places where the groups, representations or $L$-groups under consideration are ramified.

 Let $K$ be a reductive group over $F$ and let $r\colon {}^LJ \to {}^LK$ be an $L$-homomorphism.
 Following \cite[Section 1.1]{Shin2024-WeakTransferClassicalGroupsGeneralLinearGroups}, we say that an automorphic representation $\Sigma$ of $K(\A_F)$ is a weak lift of $\pi$ with respect to $r$ if, after enlarging $S$ if necessary,
 \begin{align*}
  c_v(\Sigma_v)&= r_v(c_v(\pi_v))\qquad(v \notin S),\\
  \zeta_K(\Sigma_\infty)&= r_\infty(\zeta_J(\pi_\infty)),
 \end{align*}
 where $r_v$ and $r_\infty$ are the maps induced by $r$ on Satake parameters and infinitesimal characters, respectively.

 When we speak of a common weak lift of the members of a packet, we mean an automorphic representation satisfying these two equalities for every member of the packet.
\end{definition}

For a weak lift to $G_z$, we identify ${}^LG_z$ with ${}^LG$ by the inner twist.
When we write a weak lift as a normalized parabolically induced representation, we may take any irreducible constituent.
Indeed, by induction in stages and \cite[Lemma 1 and Proposition 2, pp.~203--207]{Langlands1979-NotionAutomorphicRepresentation}, each such constituent is automorphic.
All have the same Satake parameters at almost all places and the same infinitesimal character at infinity.

We recall that an isobaric automorphic representation of $\GL_n(\A_F)$ is a Langlands isobaric sum $\boxplus_i \tau_i |\det|^{s_i}$, where each $\tau_i$ is a unitary cuspidal automorphic representation of $\GL_{n_i}(\A_F)$, $s_i \in \R$, and $\sum_i n_i = n$.
At every place where the factors are unramified, its Satake parameter is the direct sum of the Satake parameters of $\tau_{i,v}|\det|^{s_i}$.

\subsection{Lifts from endoscopic groups} \label{subsection:endoscopic}

By \cite[Proposition 3.2]{Gan2026-TrialityAdjointLiftingGL3}, the elliptic endoscopic groups of $\widetilde G$ are the split groups $\rG_2$, $\SO_4$, and $\SL_3$.
The map ${}^L\SO_4\to{}^LG$ factors through ${}^L\rG_2$.
For $\SL_3$, the map on dual groups is the unique lift
\begin{align*}
 \Ad'\colon\PGL_3(\C)\longrightarrow\operatorname{Spin}_8(\C)
\end{align*}
of the $8$-dimensional adjoint representation, with its invariant quadratic form.
For each group $J$ below, we write $\iota_J^G\colon {}^LJ \to {}^LG$ for the composite of the indicated $L$-homomorphisms.
\vskip 5pt

We shall prove Theorem~\ref{theorem:weak-lifting} in Section~\ref{subsection:weak-liftings} by using the stabilization of the twisted trace formula for $\widetilde G$.
To apply Theorem~\ref{theorem:Arthur-3.5.1}, we first construct weak lifts to $G$ from the proper Levi subgroups and the proper elliptic endoscopic groups of each of these three groups.

\Needspace{11\baselineskip}
\subsubsection{Some Levi subgroups of $G$}
We begin by describing three Levi subgroups of $G$.
It will be convenient to refer to the Dynkin diagram of type $D_4$.
\begin{align*}
  \setlength{\unitlength}{1pt}
  \begin{picture}(100,72)
    \put(50,64){\makebox(0,0){$\alpha_1$}}
    \put(50,27){\makebox(0,0){$\alpha_0$}}
    \put(10,7){\makebox(0,0){$\alpha_2$}}
    \put(90,7){\makebox(0,0){$\alpha_3$}}
    \put(50,34){\line(0,1){23}}
    \put(18,11){\line(2,1){24}}
    \put(58,23){\line(2,-1){24}}
  \end{picture}
\end{align*}

\begin{itemize}
  \item Let $M$ be a maximal Levi subgroup of $G$ corresponding to the three satellite vertices $\alpha_1$, $\alpha_2$ and $\alpha_3$ in the Dynkin diagram above.
  Then,
  \begin{align*}
    M \cong \GL_2^3 / \ker({\rm mult}: \mathbb{G}_m^3 \rightarrow \mathbb{G}_m)
  \end{align*}
  where ${\rm mult}$ is the product map, so that the dual group of $M$ is
  \begin{align*}
    M^{\vee} \cong \GL_2(\C) \times_{\det} \GL_2(\C) \times_{\det} \GL_2(\C).
  \end{align*}
  Thus, an automorphic representation of $M(\A_F)$ is given by
  \begin{align*}
    \tau_1 \boxtimes \tau_2 \boxtimes \tau_3, \quad \text{with $\omega_{\tau_1} = \omega_{\tau_2} = \omega_{\tau_3}$,}
  \end{align*}
  where each $\tau_i$ is an automorphic representation of $\GL_2(\A_F)$ with central character $\omega_{\tau_i}$.

  \item Let $L_0$ be the Levi subgroup of $G$ of semisimple rank $1$ corresponding to the branch vertex $\alpha_0$ in the Dynkin diagram of type $D_4$.
  Then,
  \begin{align*}
    L_0 \cong (\GL_2 \times \mathbb{G}_m^3) / \mathbb{G}_m^{\nabla}
  \end{align*}
  with $\mathbb{G}_m^{\nabla} = \{ ( t \cdot {\rm id}, t^{-1}, t^{-1}, t^{-1}): t \in \mathbb{G}_m \}$,
  so that
  \begin{align*}
    L_0^{\vee} \cong \GL_2(\C) \times_{\det, {\rm mult}} (\C^{\times})^3
  \end{align*}
  where ${\rm mult}: (\C^{\times})^3 \rightarrow \C^{\times}$ is the product map.
  Thus, an automorphic representation of $L_0(\A_F)$ is of the form
  \begin{align*}
    \tau \boxtimes \chi_1 \boxtimes \chi_2 \boxtimes \chi_3 \quad \text{with $\omega_{\tau} = \chi_1 \chi_2 \chi_3$, }
  \end{align*}
  where $\tau$ is an automorphic representation of $\GL_2(\A_F)$ with central character $\omega_{\tau}$ and $\chi_i$'s are Hecke characters of $\A_F^{\times}$.

  \item Let $L_1$ be the Levi subgroup containing the root subgroups associated to $\alpha_0$ and $\alpha_1$.
  Then,
  \begin{align*}
    L_1 \cong (\GL_3 \times \mathbb{G}_m \times \mathbb{G}_m) / \mathbb{G}_m^{\nabla}
  \end{align*}
  with $\mathbb{G}_m^{\nabla} = \{ (t \cdot {\rm Id}, t^{-1}, t^{-1}): t \in \mathbb{G}_m\}$,
  so that
  \begin{align*}
    L_1^{\vee} \cong \GL_3(\C) \times_{\det, {\rm mult}} (\C^{\times} \times \C^{\times})
  \end{align*}
  where ${\rm mult}: \C^{\times} \times \C^{\times} \rightarrow \C^{\times}$ is the multiplication map.
  Thus, an automorphic representation of $L_1(\A_F)$ is of the form
  \begin{align*}
    \pi \boxtimes \chi_1 \boxtimes \chi_2 \quad \text{with $\omega_{\pi} = \chi_1 \chi_2$,}
  \end{align*}
  where $\pi$ is an automorphic representation of $\GL_3(\A_F)$ with central character $\omega_{\pi}$ and $\chi_i$'s are Hecke characters of $\A_F^{\times}$.
\end{itemize}

\noindent Note that the Levi subgroups $M$ and $L_0$ are $\theta$-stable but $L_1$ is not.
\vskip 5pt

\subsubsection{Levi subgroups and endoscopic groups of $\rG_2$}
We now consider the elliptic endoscopic group $J = \rG_2$ of $\widetilde G$.
The group $\rG_2$ has two conjugacy classes of maximal Levi subgroups $\GL_{2,l}$ and $\GL_{2,s}$ containing a long root subgroup and a short root subgroup, respectively.
Note that their dual groups are naturally embedded as Levi subgroups of $\rG_2^{\vee} = \rG_2(\C)$ and one has
\begin{align}\label{E:LeviG2}
  \GL_{2,l}^{\vee} = \GL_{2,s}(\C) \subset \rG_2(\C) \quad \text{and} \quad \GL_{2,s}^{\vee} = \GL_{2,l}(\C) \subset \rG_2(\C).
\end{align}
When restricted to the dual Levi subgroups $\GL_{2,l}^{\vee}$ and $\GL_{2,s}^{\vee}$, the embedding $\iota_{\rG_2}^G$ factors as follows.
\begin{align}\label{E:long}
  \begin{CD}
    \GL_{2,l}^{\vee} = \GL_{2,s}(\C) @>{\Delta}>> M^{\vee} \longrightarrow G^{\vee}
  \end{CD}
\end{align}
and
\begin{align}\label{E:short}
  \begin{CD}
    \GL_{2,s}^{\vee} = \GL_{2,l}(\C) @>j>> L_0^{\vee} \longrightarrow G^{\vee}.
  \end{CD}
\end{align}
Here the map into $M^{\vee}$ is given by the diagonal embedding, whereas the map $j$ into $L_0^{\vee}$ is given by
\begin{align}\label{E:short2}
  j: g \mapsto ( g \cdot \det(g), \det(g), \det(g), \det(g)).
\end{align}

We now construct weak lifts to $G$ of the representations of $\rG_2(\A_F)$ induced from these Levi subgroups.
For an automorphic representation $\tau$ of $\GL_2(\A_F)$ with central character $\omega_\tau$, we shall write
\begin{align*}
  I_{\GL_{2,l}}^{\rG_2} (\tau) \quad \text{and} \quad I_{\GL_{2,s}}^{\rG_2}(\tau)
\end{align*}
for the corresponding (normalized) parabolically induced representations of $\rG_2(\A_F)$.
Likewise, we have the parabolic induction functors $I^G_M$, $I^G_{L_0}$ and $I^G_{L_1}$ associated to the Levi subgroups of $G$ introduced above.
We write $\operatorname{Lift}_J^G(\pi)$ for a weak lift of $\pi$ with respect to $\iota_J^G$.
We write $\tau \cdot \omega_\tau$ for $\tau \otimes (\omega_\tau \circ \det)$.

\begin{proposition}\label{proposition:G2-Levi-standard-lifts}
  Let $\tau$ be an automorphic representation of $\GL_2(\A_F)$ with central character $\omega_\tau$.
  Then, we have
  \begin{align}\label{eq:G2-Levi-lifts}
    \operatorname{Lift}_{\rG_2}^G (I_{\GL_{2,l}}^{\rG_2}(\tau))
    &= I_M^G (\tau \boxtimes \tau \boxtimes \tau),\notag\\
    \operatorname{Lift}_{\rG_2}^G (I_{\GL_{2,s}}^{\rG_2}(\tau))
    &= I_{L_0}^G ( \tau \cdot \omega_{\tau} \boxtimes \omega_{\tau} \boxtimes \omega_{\tau} \boxtimes \omega_{\tau}).
  \end{align}
\end{proposition}

\begin{proof}
  By \eqref{E:long} and \eqref{E:short}, it suffices to construct a weak lift for each arrow.
  The weak lifts with respect to $\Delta$ in \eqref{E:long} and $j$ in \eqref{E:short2} are given by
  \begin{align*}
    \tau \mapsto \tau \boxtimes \tau \boxtimes \tau \in {\rm Irr}(M(\A_F))
  \end{align*}
  and
  \begin{align*}
    \tau \mapsto \tau \cdot \omega_{\tau} \boxtimes \omega_{\tau} \boxtimes \omega_{\tau} \boxtimes \omega_{\tau} \in {\rm Irr}(L_0(\A_F))
  \end{align*}
  respectively.
  For the second arrow in each case, we use normalized parabolic induction.
  In each case, the inclusion of the dual Levi subgroup into $G^\vee$ gives both the Satake parameters at the unramified places and the infinitesimal character at infinity of the induced representation.
\end{proof}

The proper elliptic endoscopic groups of $\rG_2$ are $\PGL_3$ and $\SO_4$.
The long roots of $\rG_2(\C)$ give the embedding of $\SL_3(\C)$, and an orthogonal pair of long and short roots gives the embedding of
\begin{align*}
  \SO_4(\C) = (\SL_{2,l}(\C) \times \SL_{2,s}(\C))/\Delta\mu_2.
\end{align*}
The composite of the first embedding with $\iota_{\rG_2}^G$ factors, up to conjugacy, as
\begin{align}\label{E:PGL3}
  \SL_3(\C) \longrightarrow L_1^{\vee} \longrightarrow G^{\vee},
  \qquad g \longmapsto (g,1,1).
\end{align}

For $\SO_4$, we use the factorization
\begin{align}\label{E:SO4}
  \SO_4(\C) \xrightarrow{i}
  (\Spin_3(\C) \times \Spin_4(\C))/\Delta\mu_2
  \xrightarrow{j} \Spin_7(\C) \xrightarrow{k} \Spin_8(\C).
\end{align}
Here $i([g_1,g_2]) = [g_2,g_1,g_2]$ under the identifications $\Spin_3(\C) = \SL_2(\C)$ and $\Spin_4(\C) = \SL_2(\C) \times \SL_2(\C)$.
The map $j$ is given by the orthogonal direct sum, and the image of $k$ is the stabilizer of a vector of nonzero norm in the $8$-dimensional orthogonal representation.
Indeed, the highest root of $D_4$ is orthogonal to the three outer simple roots.
Its root $\SL_2$ and the diagonal $\SL_2$ in the other three factors give the long and short root subgroups of $\rG_2(\C)$, respectively.
In the subgroup $(\Spin_4(\C) \times \Spin_4(\C))/\Delta\mu_2$ of $\Spin_8(\C)$ we thus obtain $[g_1,g_2,g_2,g_2]$.
The diagonal $\SL_2(\C)$ in the last two factors is $\Spin_3(\C)$.
We denote by $\Std_7$ the pullback of the standard representation of $\SO_7(\C)$ to $\Spin_7(\C)$ and by $\Std_{\SO_4}$ the standard representation of $\SO_4(\C)$.
Since the tensor square of the standard representation of $\SL_{2,s}(\C)$ is the sum of the adjoint and trivial representations, we have
\begin{align}\label{E:SO4-2}
  \Std_7 \circ j \circ i = \Ad_{\SL_{2,s}} \oplus \Std_{\SO_4}.
\end{align}

We write $\GSO_4 = (\GL_2 \times \GL_2)/\{(tI_2,t^{-1}I_2)\}$ and denote its similitude character by $\lambda$.
Let $\tau_1,\tau_2$ be automorphic representations of $\GL_2(\A_F)$ with $\omega_{\tau_1} = \omega_{\tau_2}$.
We denote by $[\tau_1 \otimes \tau_2]$ the packet consisting of the irreducible constituents of the restriction of $\tau_1 \otimes \tau_2$ from $\GSO_4(\A_F)$ to $\SO_4(\A_F)$, with the factors ordered as in \eqref{E:SO4}.
A simultaneous twist of $\tau_1$ and $\tau_2$ by a Hecke character does not change the restriction.

\begin{proposition}\label{proposition:G2-endoscopic-standard-lifts}
  (a) Let $\pi(\tau)$ be a weak endoscopic lift to $\rG_2$ of an automorphic representation $\tau$ of $\PGL_3$.
  Then, we have
  \begin{align*}
    \operatorname{Lift}_{\rG_2}^G(\pi(\tau)) = I_{L_1}^G(\tau \boxtimes 1 \boxtimes 1).
  \end{align*}

  (b) The members of $[\tau_1 \otimes \tau_2]$ have a common weak lift to $G$ with respect to $\iota_{\SO_4}^G$ in \eqref{E:SO4}.
  If $\pi[\tau_1 \otimes \tau_2]$ is a weak endoscopic lift of a member of this packet to $\rG_2$, the same representation of $G(\A_F)$ is a weak lift of $\pi[\tau_1 \otimes \tau_2]$.
\end{proposition}

\begin{proof}
  By \eqref{E:PGL3}, (a) follows as in the proof of Proposition~\ref{proposition:G2-Levi-standard-lifts}.

  To prove (b), suppose first that one of the $\tau_i$ is not cuspidal.
  Let $\chi,\chi'$ be the two Hecke characters in its cuspidal support and let $\tau_k$ be the other representation.
  Since $\chi\chi' = \omega_{\tau_k}$, the representation $\tau_k \otimes (\chi^{-1} \circ \det)$ has central character $\chi'/\chi$.
  On the dual side, this amounts to replacing the corresponding $\SL_2$ in $\SO_4(\C)$ by its diagonal torus.
  After twisting both factors by $\chi^{-1}$, the pair is given on this torus and the other $\SL_2$ by the parameter of $\tau_k \otimes (\chi^{-1} \circ \det)$.
  Their product modulo $\Delta\mu_2$ is a maximal Levi subgroup of $\rG_2(\C)$.
  Thus, the assertion follows from Proposition~\ref{proposition:G2-Levi-standard-lifts}.

  Suppose now that both $\tau_i$ are cuspidal.
  By a simultaneous twist, we may assume that they are unitary.

  We first construct a weak lift to $\PGSp_6$ with respect to $j \circ i$ in \eqref{E:SO4}, using $\PGSp_6^\vee = \Spin_7(\C)$.
  The endoscopic group of $\GSp_6$ corresponding to $j$ is
  \begin{align*}
    \GSp_2 \times_{\GL_1} \GSO_4
    = \{(g,h) \in \GL_2 \times \GSO_4 : \det g = \lambda(h)\}
  \end{align*}
  by \cite[Section 2.1.3, p.~88]{Xu2018-LPacketsQuasisplitGSp2nGO2n}.
  We restrict $\tau_2^\vee \boxtimes (\tau_1 \otimes \tau_2)$ to this group.
  The diagonal scalar torus acts by $\omega_{\tau_2}^{-1}\omega_{\tau_1} = 1$.

  We identify $\GSpin_3(\C)$ with $\GL_2(\C)$ and $\GSpin_4(\C)$ with $\GL_2(\C) \times_{\det} \GL_2(\C)$.
  We realize $(\Spin_3(\C) \times \Spin_4(\C))/\Delta\mu_2$ as
  \begingroup
  \thickmuskip=4mu
  \begin{align*}
    \{(D,A,B) \in \GSpin_3(\C) \times \GSpin_4(\C) : \det D \cdot \det A = 1\}
    / \{(t^{-1}I_2,tI_2,tI_2) : t \in \C^\times\}.
  \end{align*}
  \endgroup
  On dual groups, the class of $(A,B)$ modulo scalars maps to $[B^\vee,A,B]$, where $B^\vee = {}^tB^{-1}$.
  By self-duality of the standard representation of $\SL_2(\C)$, this gives $i$ in \eqref{E:SO4} up to conjugacy.

  Let $\phi_3$ and $\phi_4$ be the parameters for $\Sp_2$ and $\SO_4$ associated to $\tau_2^\vee$ and $\tau_1 \otimes \tau_2$, respectively, as in \cite[Proposition 6.1.1 and its proof]{GeeTaibi2019-ArthurSMultiplicityFormulaGSp4Restriction}.
  By \eqref{E:SO4-2}, the parameter for $\Sp_6$ is $\phi = \phi_3 \boxplus \phi_4$.
  We apply \cite[Theorem 4.6]{Xu2025-GlobalLPacketsQuasisplitGSp2nGO2n} to $\phi$ and $\diag(I_3,-I_4)$.
  Indeed, $\phi_3$ has no simple constituent of $\GL$-type by \cite[Definition 4.4 and Remark 4.5]{Xu2025-GlobalLPacketsQuasisplitGSp2nGO2n}, so $\diag(I_3,-I_4)$ acts by $-1$ on the sum of all such constituents of $\phi$.

  By \cite[Theorem 4.1(1) and Section 9.1.2]{Xu2025-GlobalLPacketsQuasisplitGSp2nGO2n}, we may take the global $L$-packet obtained by restricting the product of the packets containing $\tau_2^\vee$ and $\tau_1 \otimes \tau_2$.
  Its transfer contains an automorphic representation of $\GSp_6(\A_F)$ with trivial central character, which descends to $\PGSp_6(\A_F)$.

  We next consider the last arrow $k$ in \eqref{E:SO4}.
  We regard $\GSp_6$ as a twisted endoscopic group of $\GSO_8$ for the outer involution $\theta_0$ induced by a reflection, as in \cite[Section 2.1.3, p.~88]{Xu2018-LPacketsQuasisplitGSp2nGO2n}.
  We apply \cite[Theorem 4.6]{Xu2025-GlobalLPacketsQuasisplitGSp2nGO2n} to $\phi \boxplus \mathbf1$ and $\diag(I_7,-1)$.
  This element acts trivially on all the simple constituents of $\GL$-type, since its $(-1)$-eigenspace affords the trivial character.
  Thus, we obtain an automorphic representation of $\GSO_8(\A_F)$ with trivial central character, which descends to $G(\A_F)$.

  By \cite[Theorem 4.1(1)]{Xu2025-GlobalLPacketsQuasisplitGSp2nGO2n}, in both cases the global $L$-packet on the endoscopic group is unique up to twisting by a Hecke character composed with the similitude character.
  The same Hecke character gives the corresponding twist on $\GSp_6$ or $\GSO_8$.
  Indeed, the maps on dual groups are given by multiplication in the Clifford algebra and by the inclusion $\GSpin_7(\C) \hookrightarrow \GSpin_8(\C)$, respectively.
  On the quotients by the derived groups, these maps induce multiplication and the identity, respectively, which gives the assertions on central characters.

  At the archimedean places and almost all finite places, we have compatibility with the local Langlands correspondence by \cite[Section 8.4, proof of Proposition 8.7, p.~444]{Xu2025-GlobalLPacketsQuasisplitGSp2nGO2n}.
  For $j$, conjugation by a reflection on the $4$-dimensional summand extends to conjugation by an element of $\SO_7(\C)$ by acting by $-I_3$ on the other summand.
  For $k$, the dual involution $\widehat\theta_0$ fixes $k(\Spin_7(\C))$ pointwise.
  Thus, the ambiguity up to outer conjugacy does not affect the Satake parameters or the infinitesimal character of the lift.
  The last assertion follows by composition.
\end{proof}

\subsubsection{Levi subgroups and endoscopic groups of $\SO_4$}\label{subsection:SO4-tori}
The endoscopic embedding of $\SO_4$ for $\widetilde G$ factors through $\rG_2(\C)$ as in \eqref{E:SO4}.
Every discrete automorphic representation of $\SO_4(\A_F)$ occurs in the restriction of a discrete automorphic representation of $\GSO_4(\A_F)$ by \cite[Theorem 4.14 and Remark 4.23]{HiragaSaito2012-LPacketsInnerFormsSLn}.
For a proper Levi subgroup of $\SO_4$, the image of its dual group lies in a proper Levi subgroup of $\rG_2(\C)$ as in the first case of the proof of Proposition~\ref{proposition:G2-endoscopic-standard-lifts}(b).

To rule out the torus terms in the proof of Theorem~\ref{theorem:weak-lifting}, we also need weak lifts from the proper elliptic endoscopic tori $T$ of $\SO_4$.
By \cite[Section 2.1.3, p.~88]{Xu2018-LPacketsQuasisplitGSp2nGO2n}, we have $T = T_E \times T_E$, where $T_E = (\Res_{E/F}\GL_1)^1$ for a quadratic extension $E/F$.
For an automorphic character $\xi_1 \boxtimes \xi_2$ of $T(\A_F)$, we extend each $\xi_i$ to a Hecke character $\tilde{\xi}_i$ of $E$ by \cite[Theorem 4.13]{HiragaSaito2012-LPacketsInnerFormsSLn}.
Let $\sigma$ be the nontrivial element of $\operatorname{Gal}(E/F)$.

We take the packet $[\tau_1 \otimes \tau_2]$ of $\SO_4$ with
\begin{align*}
  \tau_1 = \mathrm{AI}_{E/F}(\tilde{\xi}_1\tilde{\xi}_2),\qquad
  \tau_2 = \mathrm{AI}_{E/F}(\tilde{\xi}_1^\sigma\tilde{\xi}_2).
\end{align*}
The inducing characters agree on $\A_F^\times$, so $\omega_{\tau_1} = \omega_{\tau_2}$.
In the model $(A,B) \cdot X = AXB^{-1}$ on $(\mathrm{M}_2(\C),\det)$ as in \cite[(8.3.4)]{GeeTaibi2019-ArthurSMultiplicityFormulaGSp4Restriction}, the characters of $W_E$ on the first row are $\tilde{\xi}_i/\tilde{\xi}_i^\sigma$ for $i = 1,2$.
A lift of $\sigma$ interchanges the two coordinate lines in each of the diagonal and anti-diagonal planes, giving the endoscopic embedding of $T$.
Thus, we obtain the required Satake parameters and infinitesimal character by \cite[Chapter 1, Section 7, and Chapter 3, Theorems 5.1 and 6.2]{ArthurClozel1989-SimpleAlgebrasBaseChangeAdvancedTheory}.

\begin{proposition}\label{proposition:SO4-standard-lifts}
  Let $J$ be $\SO_4$ or a proper elliptic endoscopic torus of $\SO_4$.
  Then, every automorphic representation of $J(\A_F)$ has a weak lift to $G$ with respect to $\iota_J^G$.
\end{proposition}

\begin{proof}
  This follows from Propositions~\ref{proposition:G2-Levi-standard-lifts} and~\ref{proposition:G2-endoscopic-standard-lifts}(b).
\end{proof}

\subsubsection{Levi subgroups and endoscopic groups of $\SL_3$}\label{subsection:SL3-tori}
Finally, we consider the endoscopic group $J = \SL_3$.
The group $\SL_3$ has a unique (up to conjugacy) maximal Levi subgroup $M_{\SL_3} \cong \GL_2$.
We embed $M_{\SL_3}^{\vee} \cong \GL_2(\C)$ in $\PGL_3(\C)$ by $A \mapsto [\operatorname{diag}(A,1)]$.
The restriction of the adjoint representation to $M_{\SL_3}^{\vee}$ is
\begin{align*}
  \Ad_{\GL_2} \oplus \mathbf1 \oplus \Std_{\GL_2} \oplus \Std_{\GL_2}^{\vee}.
\end{align*}
Thus, up to conjugacy in $G^{\vee}$, the restriction of $\iota_{\SL_3}^G$ to $M_{\SL_3}^{\vee}$ agrees with the restriction of $\iota_{\rG_2}^G$ to the short root Levi subgroup
$\GL_{2,l}^{\vee} = \GL_{2,s}(\C)$ in \eqref{E:LeviG2}.
Hence, the desired weak lift follows from the first formula in \eqref{eq:G2-Levi-lifts}.

\begin{proposition} \label{proposition:SL3-Levi-standard-lifts}
  For an automorphic representation $\tau$ of $M_{\SL_3}(\A_F) = \GL_2(\A_F)$,
  \begin{align*}
    \operatorname{Lift}_{\SL_3}^G(I_{M_{\SL_3}}^{\SL_3}(\tau)) = I_M^G(\tau \boxtimes \tau \boxtimes \tau).
  \end{align*}
\end{proposition}

It remains to treat the case of endoscopic representations of $\SL_3$.
The proper elliptic endoscopic data of $\SL_3$ can be described as follows.
Let $E/F$ be a cyclic extension of degree $3$ and let $\omega_{E/F}$ be either of the two nontrivial characters of $\operatorname{Gal}(E/F)$, viewed as a Hecke character of $F$ by global class field theory.
We put
\begin{align*}
  T_E = (\Res_{E/F}\GL_1)^1 = \ker\bigl(N_{E/F}\colon \Res_{E/F}\GL_1 \longrightarrow \GL_1\bigr).
\end{align*}
As $E$ varies, we obtain all the proper elliptic endoscopic groups of $\SL_3$, and the two endoscopic data for $T_E$ correspond to the two generators of $\operatorname{Gal}(E/F)$.
For each of the associated $L$-embeddings, we write the projection to the dual group as
\begin{align*}
  \operatorname{pr}_{\PGL_3} \circ \iota_{T_E}^{\SL_3}\colon T_E^{\vee} \rtimes W_F \longrightarrow \PGL_3(\C).
\end{align*}
The image of $T_E^{\vee}$ is the diagonal torus of $\PGL_3(\C)$.
We fix a generator $\sigma$ of $\operatorname{Gal}(E/F)$.
The image of $W_F$ factors through $\operatorname{Gal}(E/F)$, with $\sigma$ acting by a cyclic permutation matrix $P_\sigma$.

We now describe the endoscopic $L$-packets of $\SL_3$ associated to an automorphic character $\xi$ of $T_E(\A_F)$.
Extending $\xi$ to a Hecke character $\tilde{\xi}$ of $E$, we consider the automorphic induction $\mathrm{AI}_{E/F}(\tilde{\xi})$
\cite[Chapter 3, Theorem 6.2, p.~215]{ArthurClozel1989-SimpleAlgebrasBaseChangeAdvancedTheory}, which is an automorphic representation of $\GL_3$.
We denote by $[\mathrm{AI}_{E/F}(\tilde{\xi})]$ the endoscopic $L$-packet of $\SL_3$ consisting of the irreducible constituents of the restriction of $\mathrm{AI}_{E/F}(\tilde{\xi})$ to $\SL_3(\A_F)$.
This packet is independent of the choice of the extension $\tilde{\xi}$ of $\xi$.

To explain this construction, we introduce the torus
\begin{align*}
  \tilde{T}_E = {\rm Res}_{E/F}(\mathbb{G}_m).
\end{align*}
The inclusion $T_E \hookrightarrow \tilde{T}_E$ gives rise to a surjective morphism of $L$-groups:
\begin{align*}
  {}^L\tilde{T}_E = (\C^{\times})^3 \rtimes W_F \longrightarrow ((\C^{\times})^3 / \Delta \C^{\times}) \rtimes W_F = {}^LT_E
\end{align*}
whose associated functorial lifting is the restriction of automorphic characters from $\tilde{T}_E(\A_F)$ to $T_E(\A_F)$.
In particular, given an automorphic character $\xi$ of $T_E(\A_F)$, with associated global $L$-parameter $\phi_{\xi}$, the choice of the Hecke character $\tilde{\xi}$ extending $\xi$ amounts to the choice of a lifting of $\phi_{\xi}$ to a map into ${}^L\tilde{T}_E$.
We have the following commutative diagram, where we omit the projection to $W_F$ on the right.
\begin{align*}
  \begin{CD}
    {}^L\tilde{T}_E @>>> \GL_3^{\vee} = \GL_3(\C) \\
    @VVV @VVV \\
    {}^LT_E @>>> \PGL_3(\C)
  \end{CD}
\end{align*}
We obtain the endoscopic $L$-packet associated to $\xi$ as follows.

\begin{itemize}
  \item We lift $\phi_{\xi}$ to ${}^L\tilde{T}_E$ by extending $\xi$ to $\tilde{\xi}$.
  \item The upper horizontal arrow gives the automorphic induction $\mathrm{AI}_{E/F}(\tilde{\xi})$.
  \item The right vertical arrow gives the restriction to $\SL_3(\A_F)$.
\end{itemize}

We now construct a weak lift of $\xi$ to $G$ with respect to the composite $L$-homomorphism, whose projection to $G^\vee$ is
\begin{align*}
  \operatorname{pr}_{G^\vee} \circ \iota_{T_E}^G\colon {}^LT_E \longrightarrow \PGL_3(\C) \longrightarrow G^{\vee} = \Spin_8(\C).
\end{align*}
We factor this projection as
\begin{align}\label{E:SL3endo}
  \begin{CD}
    {}^LT_E @>i>> L_1^{\vee} @>>> G^{\vee}
  \end{CD}
\end{align}
where the map $i$ can be described as follows.
We first describe the composite $\tilde i$ of the projection ${}^L\tilde{T}_E \to {}^LT_E$ with $i$.
\begin{align*}
  \tilde i\colon {}^L\tilde{T}_E = (\C^{\times})^3 \rtimes W_F \twoheadrightarrow (\C^{\times})^3 \rtimes {\rm Gal}(E/F) \longrightarrow L_1^{\vee}.
\end{align*}
Then,
\begin{align*}
  \tilde i(\operatorname{diag}(a,b,c)) = (\operatorname{diag}(a/b,b/c,c/a),1,1) \in L_1^{\vee}
\end{align*}

and for the generator $\sigma$ we have
\begin{align*}
  \tilde i(\sigma) = (P_\sigma,\omega_{E/F}(\sigma),\omega_{E/F}(\sigma)^2).
\end{align*}
The matrix $P_\sigma$ acts on the diagonal entries by the same cyclic permutation as $\sigma$.
Since $\tilde i$ is trivial on the diagonal copy of $\C^\times$, it factors through ${}^LT_E$.

Thus, for an extension $\tilde{\xi}$ of $\xi$ to $\tilde{T}_E(\A_F) = \A_E^\times$, the weak lift of $\xi$ to $L_1$ with respect to $i$ is
\begin{align*}
  i_*(\xi) = \mathrm{AI}_{E/F}(\tilde{\xi}^{\sigma}/ \tilde{\xi}) \boxtimes \omega_{E/F} \boxtimes \omega_{E/F}^{-1}.
\end{align*}
This representation descends to $L_1(\A_F)$ since $\mathrm{AI}_{E/F}(\tilde{\xi}^\sigma/\tilde{\xi})$ has trivial central character.

For $\eta = \tilde{\xi}$ or $\tilde{\xi}^{\sigma} / \tilde{\xi}$, the base change of $\mathrm{AI}_{E/F}(\eta)$ to $E$ is $\eta \boxplus \eta^\sigma \boxplus \eta^{\sigma^2}$ at every place by \cite[Chapter 3, Theorems 5.1 and 6.2, pp.~212, 215--216]{ArthurClozel1989-SimpleAlgebrasBaseChangeAdvancedTheory}.
Since every archimedean place $v$ of $F$ splits completely in $E$, the local parameter of $\mathrm{AI}_{E/F}(\eta)_v$ is $\bigoplus_{w \mid v}\eta_w$.
For the inclusion $L_1^\vee \hookrightarrow G^\vee$, we use normalized parabolic induction, as in Proposition~\ref{proposition:G2-Levi-standard-lifts}.

\begin{proposition}\label{proposition:cubic-torus-standard-lift}
  Let $\xi$ be an automorphic character of $T_E(\A_F)$.
  We extend $\xi$ to a Hecke character $\tilde{\xi}$ of $E$ and put $\chi_{\xi} = \tilde{\xi}^\sigma/\tilde{\xi}$.
  Then, a common weak lift of the members of $[\mathrm{AI}_{E/F}(\tilde{\xi})]$ to $G$ with respect to $\iota_{\SL_3}^G$ is given by
  \begin{align*}
    I_{L_1}^G \left( \mathrm{AI}_{E/F}(\chi_{\xi}) \boxtimes \omega_{E/F} \boxtimes \omega_{E/F}^{-1} \right).
  \end{align*}
\end{proposition}

To summarize our discussion in Section~\ref{subsection:endoscopic}, we have shown the following:
\begin{proposition}\label{proposition:known-PGSO8-lifts}
  Let $\tau$ be an automorphic representation of $J(\A_F)$, where $J$ is one of the following groups.
  \begin{enumerate}
    \item A proper Levi subgroup of $\rG_2$, $\SO_4$ or $\SL_3$.
    \item The proper elliptic endoscopic group $\SO_4$ or $\PGL_3$ of $\rG_2$.
    \item A proper elliptic endoscopic torus of $\SO_4$ or $\SL_3$.
  \end{enumerate}
  Then, $\tau$ has a weak lift to $G = \PGSO_8$ with respect to $\iota_J^G$.
\end{proposition}

\begin{proof}
  This follows from Propositions~\ref{proposition:G2-Levi-standard-lifts}, \ref{proposition:G2-endoscopic-standard-lifts}, \ref{proposition:SO4-standard-lifts}, \ref{proposition:SL3-Levi-standard-lifts} and \ref{proposition:cubic-torus-standard-lift}.
\end{proof}

\subsection{\texorpdfstring{Weak transfer from $H$ to $\PGSO_8$}{Weak transfer from H to PGSO(8)}}\label{subsection:weak-liftings}

We fix a $\theta$-invariant infinitesimal character $\zeta$ at infinity as in Theorem~\ref{theorem:Arthur-3.5.1} and a family $c$ of Satake parameters at the unramified places for $G$ as in Definition~\ref{definition:weak-lift}.
For a fixed global Hecke type as in Definition~\ref{definition:global-Hecke-type} with $S \supset V_{\mathrm{ram}}$, we sum \cite[X.8.1, (2)]{MoeglinWaldspurger2016-StabilisationFormuleTracesTordue2} over the $\theta$-invariant quasi-automorphic characters $c^S$ of the spherical Hecke algebra outside $S$ representing $c$.
By \cite[X.4.1, p.~1176]{MoeglinWaldspurger2016-StabilisationFormuleTracesTordue2}, quasi-automorphic characters include those obtained by successive elliptic endoscopic transfers.
For fixed $\zeta$, only finitely many contribute on either side by \cite[X.5.3, (iii)--(iv)]{MoeglinWaldspurger2016-StabilisationFormuleTracesTordue2}.

On enlarging $S$, we insert the spherical units at the additional places and group the characters by restriction.
By \cite[X.5.6 and X.5.8, p.~1217]{MoeglinWaldspurger2016-StabilisationFormuleTracesTordue2}, this gives the same identity on the original test functions.

For an $L$-homomorphism $\iota_J^G\colon {}^LJ \to {}^LG$, the subscript $(\zeta,c)$ denotes the sum over the pairs $(\zeta_J,c_J)$ such that
\begin{align*}
  (\iota_J^G)_\infty(\zeta_J) = \zeta,\qquad \iota_J^G(c_J) = c.
\end{align*}
At the archimedean places, transfer respects infinitesimal characters by \cite[I.2.8, Corollary]{MoeglinWaldspurger2016-StabilisationFormuleTracesTordue1} and \cite[Section 2.4, p.~40]{Shin2024-WeakTransferClassicalGroupsGeneralLinearGroups}.

We use the transfer factors of Section~\ref{subsection:global}.
Let $\mbf H = (H,\cH,\widetilde s,\xi)$ be an elliptic endoscopic datum for $\widetilde G$.
Since $G$ is split, the cocycle $a$ of $\mbf H$ factors through the idele class group of $F$.
Since $\bfa = 1$, the restriction of $a$ to $F_v^\times$ is trivial for every place $v$.
Thus, $a = 1$ by continuity.

We identify $\widehat H$ with its image under $\xi$.
Since $\widehat G = \operatorname{Spin}_8(\C)$ is simply connected, $\Cent(\widetilde s,\widehat G)$ is connected by Steinberg's Theorem \cite[Theorem 8.1]{Steinberg1968-EndomorphismsLinearAlgebraicGroups}.
Since $a = 1$, each element of $\xi(\cH)$ above $w \in W_F$ differs from $(1,w)$ by an element of $\Cent(\widetilde s,\widehat G) = \widehat H$.
Thus, $\xi(\cH) = \widehat H \times W_F$.
We use the split section and the identity auxiliary extension of $H$.
Writing $\widetilde s = s\widehat\theta$, we have $\widehat\theta(h) = s^{-1}hs$ for $h \in \widehat H$.
Thus, the images of the infinitesimal character and the Satake parameters of a representation of $H(\A_F)$ are $\theta$-invariant up to conjugacy.

\begin{theorem}\label{theorem:weak-lifting}
  Let $H$ be an elliptic endoscopic group of $\widetilde G$ and let $\pi$ be a discrete automorphic representation of $H(\A_F)$.
  Then, for some component $\widetilde G_z = G_z \rtimes \theta_z$ of $K\widetilde G$, the representation $\pi$ has a weak lift to $G_z(\A_F)$ with respect to $\iota_H^G$.
\end{theorem}

\begin{proof}
  We put
  \begin{align*}
    (\zeta,c) = \bigl((\iota_H^G)_\infty(\zeta_H(\pi_\infty)),\iota_H^G(c_H(\pi))\bigr).
  \end{align*}
  Suppose that no automorphic representation of any $G_z(\A_F)$ has infinitesimal character $\zeta$ and Satake parameters $c$.
  Since $G_z = G$ for the trivial class $z$, Proposition~\ref{proposition:known-PGSO8-lifts} excludes any automorphic representation of a group in that proposition whose infinitesimal character and Satake parameters map to $(\zeta,c)$.

  We apply the stabilization of the twisted trace formula in \cite[X.8.1, (2)]{MoeglinWaldspurger2016-StabilisationFormuleTracesTordue2} at $(\zeta,c)$.
  For a test function $f = (f_z)_z$ on $K\widetilde G(\A_F)$, we denote by $f_J$ its transfer to $J$ for $J = \rG_2,\SO_4,\SL_3$.
  With the coefficients of \cite[(7.1)]{Gan2026-TrialityAdjointLiftingGL3}, we obtain
  \begin{align}\label{eq:triality-stable-trace}
    \sum_z I_{\disc,\zeta,c}^{\widetilde G_z}(f_z)
    = S_{\disc,\zeta,c}^{\rG_2}(f_{\rG_2})
    + \tfrac12 S_{\disc,\zeta,c}^{\SO_4}(f_{\SO_4})
    + S_{\disc,\zeta,c}^{\SL_3}(f_{\SL_3}).
  \end{align}
  For $J = \rG_2,\SO_4,\SL_3$, we denote by $R_{\disc,\zeta,c}^{J}$ the trace on the discrete automorphic spectrum of $J$ at $(\zeta,c)$.
  As in \cite[Section 7.4, p.~33]{Gan2026-TrialityAdjointLiftingGL3}, we write
  \begin{align*}
    S_{\disc,\zeta,c}^{J} = R_{\disc,\zeta,c}^{J} + E_{J,\zeta,c}.
  \end{align*}
  We expand the distribution $E_{J,\zeta,c}$ by \cite[X.5.1 and X.5.8, Proposition (2), p.~1217]{MoeglinWaldspurger2016-StabilisationFormuleTracesTordue2}.
  At each step, we sum over the pairs mapping to $(\zeta,c)$ as above.

  The terms from proper Levi subgroups of $J$ vanish by Proposition~\ref{proposition:known-PGSO8-lifts}(1).
  For the maximal Levi subgroups of $\rG_2$, we use \eqref{E:long} and \eqref{E:short}.

  Let $T$ be a proper elliptic endoscopic torus of $\SO_4$ or $\SL_3$.
  We use the embeddings described in Sections~\ref{subsection:SO4-tori} and~\ref{subsection:SL3-tori}, respectively.
  A change of section amounts to twisting the automorphic character of $T(\A_F)$.
  Since $T$ is a torus, we have $S_{\disc,\zeta,c}^T = I_{\disc,\zeta,c}^T = R_{\disc,\zeta,c}^T$.
  By Proposition~\ref{proposition:known-PGSO8-lifts}(3), no automorphic character of $T(\A_F)$ maps to $(\zeta,c)$.
  Thus, $S_{\disc,\zeta,c}^T = 0$.

  By \eqref{E:SO4}, the embedding for $\SO_4$ as a twisted endoscopic group of $\widetilde G$ is the composite through $\rG_2$.
  Hence, $S_{\disc,\zeta,c}^{\SO_4} = R_{\disc,\zeta,c}^{\SO_4} = 0$ by our hypothesis and Proposition~\ref{proposition:known-PGSO8-lifts}(2).
  This also eliminates the transfer from $\SO_4$ in the expansion for $\rG_2$.

  The only remaining proper elliptic endoscopic group of $\rG_2$ is $\PGL_3$, with the embedding in \eqref{E:PGL3}.
  Since the centralizer of a noncentral semisimple element of $\SL_3(\C)$ is a connected Levi subgroup with positive-dimensional center fixed by $\Gamma_F$, the group $\PGL_3$ has no proper elliptic endoscopic group.
  The inducing data for its proper Levi subgroups give isobaric sums on $\GL_3$ with trivial central character and hence automorphic representations of $\PGL_3$.
  Thus, our hypothesis excludes this contribution as well by Proposition~\ref{proposition:known-PGSO8-lifts}(2).
  Hence, $E_{J,\zeta,c} = 0$ for all three groups $J$.

  On the other hand, the term for $G_z$ itself in the expansion of $I_{\disc,\zeta,c}^{\widetilde G_z}$ vanishes by assumption.
  For a proper Levi subgroup $M$ of $G_z$, the corresponding terms involve normalized parabolic induction from the discrete spectrum of $M$ by \cite[Section 7.2, pp.~28--29]{Gan2026-TrialityAdjointLiftingGL3} and \cite[X.5.1]{MoeglinWaldspurger2016-StabilisationFormuleTracesTordue2}.
  If such a term contributed, an irreducible constituent of the induced representation would be automorphic with infinitesimal character $\zeta$ and Satake parameters $c$ by \cite[Lemma 1 and Proposition 2]{Langlands1979-NotionAutomorphicRepresentation}.
  Thus, the left-hand side of \eqref{eq:triality-stable-trace} vanishes identically.

  The maps on infinitesimal characters have finite fibers since the maps on the duals of Cartan subalgebras are injective and the Weyl groups are finite.
  For fixed $\zeta$, we choose one $K$-type in each of the finitely many archimedean representations given by Lemma~\ref{lemma:finite-fixed-support}.
  By \cite[X.5.3--X.5.4, pp.~1207--1212]{MoeglinWaldspurger2016-StabilisationFormuleTracesTordue2}, only finitely many representations contribute for fixed compact open subgroups at the finite places.
  By continuity of transfer and of the finite sums of characters, the identities extend by density to all smooth test functions invariant under these compact open subgroups.

  We now apply Theorem~\ref{theorem:Arthur-3.5.1} to the right-hand side of \eqref{eq:triality-stable-trace}.
  The coefficients of the discrete automorphic characters are nonnegative.
  Since $J$ is semisimple and we use the identity auxiliary extension, $A_{J,\infty} = 1$.
  The condition on infinitesimal characters holds by the choice of $\zeta$.

  Since the coefficient of $\tr\pi$ in the term for $H$ is positive, the right-hand side of \eqref{eq:triality-stable-trace} does not vanish identically.
  This contradicts the vanishing of the left-hand side.
\end{proof}

\subsection{\texorpdfstring{Weak transfer to $\GL_8$}{Weak transfer to GL(8)}}\label{subsection:lifts}

We write $\Std_8$ for the composite
\begin{align*}
  \Spin_8(\C) \longrightarrow \SO_8(\C) \longrightarrow \GL_8(\C).
\end{align*}
By a standard weak lift to $\GL_8$ we mean a weak lift with respect to the standard representation of $\SO_8(\C)$ for $\SO(V_z,q_z)$ and with respect to $\Std_8$ for $G_z$.
For $\GL_3$, the weak adjoint lift uses the $8$-dimensional adjoint representation, which factors through $\PGL_3(\C)$.

\begin{proposition}\label{proposition:orthogonal-standard-transfer}
  For each $z$, every automorphic representation of $\SO(V_z,q_z)(\A_F)$ or $G_z(\A_F)$ has a standard weak lift to an isobaric automorphic representation of $\GL_8(\A_F)$.
\end{proposition}

\begin{proof}
  For a discrete automorphic representation of $\SO(V_z,q_z)(\A_F)$, this is \cite[Corollary 2.5.3]{Shin2024-WeakTransferClassicalGroupsGeneralLinearGroups}.
  For $G_z$, we first pull a discrete automorphic representation back to $\GSO(V_z,q_z)(\A_F)$.
  Since the kernel is the split central torus $\mathbb G_m$, the pullback is discrete modulo the center.
  By \cite[Lemma 4.19 and Remark 4.20]{HiragaSaito2012-LPacketsInnerFormsSLn}, the restrictions of these automorphic forms to $\SO(V_z,q_z)(\A_F)$ are square-integrable.
  Since some right translate has nonzero restriction, we may take a discrete automorphic constituent of the restriction.

  At almost all finite places $v$, we obtain the restriction of an unramified principal series of $\GSO(V_z,q_z)(F_v)$ to $\SO(V_z,q_z)(F_v)$ by restricting the inducing character, as in \cite[proof of Lemma 4.9, p.~23]{HiragaSaito2012-LPacketsInnerFormsSLn}.
  Thus, the Satake parameters of this constituent are the images of those of the given representation under $\Spin_8(\C) \to \SO_8(\C)$.
  The central isogeny $\SO(V_z,q_z) \to G_z$ identifies the infinitesimal characters.

  In general, we take the cuspidal support of the given representation.
  Let $M_1$ be the corresponding Levi subgroup of $\SO(V_z,q_z)$, taking the inverse image under the central isogeny in the case of $G_z$.
  We write
  \begin{align*}
    M_1 = \GL_{n_1} \times \cdots \times \GL_{n_r} \times \SO(V_0),
    \qquad 2\sum_{i=1}^r n_i + \dim V_0 = 8.
  \end{align*}
  In the case of $G_z$, we apply the same restriction argument to the inverse image of the Levi subgroup in $\GSO(V_z,q_z)$.
  Restriction preserves cuspidality since the unipotent radicals are the same.
  As in \cite[Section 5.1]{GeeTaibi2019-ArthurSMultiplicityFormulaGSp4Restriction}, we twist the inducing representation to make its central character trivial on the split central subgroup and undo the twist after restriction.
  Thus, we obtain a cuspidal representation $\tau_1 \boxtimes \cdots \boxtimes \tau_r \boxtimes \rho$ of $M_1(\A_F)$, allowing twists by powers of the absolute value.

  For $\dim V_0 \geq 4$, let $\Sigma_0$ be a standard weak lift of $\rho$ given by \cite[Corollary 2.5.3]{Shin2024-WeakTransferClassicalGroupsGeneralLinearGroups}.
  If $\dim V_0 = 2$, then $V_0$ is a hyperbolic plane since $V_z$ has trivial discriminant, and we view $\rho$ as a character of $\GL_1(\A_F)$ and put $\Sigma_0 = \rho \boxplus \rho^{-1}$.
  We omit $\rho$ and $\Sigma_0$ if $V_0 = 0$.
  Restricting the standard representation to the dual Levi subgroup, we obtain the standard weak lift
  \begin{align}\label{eq:proper-Levi-standard-lift}
    \left(\mathop{\boxplus}_{i=1}^r \tau_i\right)
    \boxplus \Sigma_0
    \boxplus \left(\mathop{\boxplus}_{i=1}^r \tau_i^\vee\right).
  \end{align}
  Indeed, normalized parabolic induction gives both the prescribed Satake parameters and the infinitesimal character at infinity.
\end{proof}

\begin{corollary}\label{corollary:endoscopic-standard-weak-lift}
 Let $H$ be an elliptic endoscopic group of $\widetilde G$ and let $\pi$ be a discrete automorphic representation of $H(\A_F)$.
 There exists an isobaric automorphic representation $\Pi$ of $\GL_8(\A_F)$ which is a weak lift of $\pi$ with respect to $\Std_8 \circ \iota_H^G$.
\end{corollary}

\begin{proof}
 By Theorem~\ref{theorem:weak-lifting}, we may take a weak lift of $\pi$ to $G_z(\A_F)$ for some $z$.
 We apply Proposition~\ref{proposition:orthogonal-standard-transfer} to this lift.
\end{proof}

\vskip 5pt

For $H = \SL_3$, Corollary~\ref{corollary:endoscopic-standard-weak-lift} gives the weak adjoint lift for $\GL_3$ without the local hypothesis of \cite[Theorem 7.2]{Gan2026-TrialityAdjointLiftingGL3}.

\begin{corollary}\label{corollary:GL3-unitary-adjoint-weak-lift}
 Every cuspidal automorphic representation $\pi$ of $\GL_3(\A_F)$ has a weak adjoint lift to an isobaric automorphic representation of $\GL_8(\A_F)$ whose isobaric summands are unitary cuspidal automorphic representations.
\end{corollary}

\begin{proof}
 Since twisting $\pi$ by a power of $|\det|$ does not change its adjoint parameter, we may assume that $\pi$ is unitary.
 By \cite[Lemma 4.7]{HiragaSaito2012-LPacketsInnerFormsSLn}, the restriction of a cusp form in $\pi$ to $\SL_3(\A_F)$ is cuspidal.
 Since some right translate has nonzero restriction, we may take a cuspidal automorphic constituent $\sigma$ of the restriction of $\pi$.

 By restricting the inducing characters at almost all finite places as in \cite[proof of Lemma 4.9, p.~23]{HiragaSaito2012-LPacketsInnerFormsSLn}, we see that the Satake parameters of $\sigma$ are the images of those of $\pi$ under $\GL_3(\C) \to \PGL_3(\C)$.
 The infinitesimal character of $\sigma_\infty$ is the restriction of that of $\pi_\infty$.
 Corollary~\ref{corollary:endoscopic-standard-weak-lift} gives the weak adjoint lift of $\pi$ to $\GL_8(\A_F)$, since the adjoint representation factors through $\PGL_3(\C)$.

 We write the lift as $\boxplus_i \Sigma_i |\det|^{s_i}$, where $\Sigma_i$ is a unitary cuspidal automorphic representation of $\GL_{n_i}(\A_F)$ and $s_i \in \R$.
 We enlarge $S$ in Definition~\ref{definition:weak-lift} so that each $\Sigma_i$ is unramified outside $S$.

 Let $\epsilon > 0$.
 By \cite[Definition 3.6 and Proposition 3.7]{Kim2003-FunctorialityExteriorSquareGL4SymmetricFourthGL2}, we may choose a finite place $v$ outside $S$ at which the Satake eigenvalues of $\pi_v$ have absolute values between $q_v^{-\epsilon/2}$ and $q_v^{\epsilon/2}$.
 Here $q_v$ is the cardinality of the residue field of $F_v$.

 The eigenvalues of the adjoint parameter at the place $v$ are ratios of the Satake eigenvalues of $\pi_v$ and hence have absolute values between $q_v^{-\epsilon}$ and $q_v^\epsilon$.
 Since the central character of $\Sigma_i$ is unitary, the product of the $n_i$ eigenvalues contributed by $\Sigma_{i,v}|\det|^{s_i}$ has absolute value $q_v^{-n_i s_i}$.
 Thus, $|s_i| \leq \epsilon$ for every $i$.
 Since $\epsilon$ is arbitrary, we obtain $s_i = 0$ for every $i$.
\end{proof}

In \cite{Takanashi2026-TrialityAdjointLifting}, the third author uses the stabilization of the twisted trace formula for triality to determine the fibers of the weak adjoint lift from $\GL_3$ to $\GL_8$ and to describe the local Langlands parameters of the representations in its image at every place.

\begin{Ac}
  WTG is supported by a Tan Chin Tuan Centennial Professorship at NUS.
  SWS was partially supported by NSF grant DMS-2401353, NSF RTG grant DMS-2342225, and Simons Travel Grant.
  YT was supported by JSPS KAKENHI Grant Number JP26KJ0167.
\end{Ac}

\begin{AIdisclosure}
  SWS and YT used ChatGPT (most recently Astra 6.3) only to proofread and revise the manuscript.
\end{AIdisclosure}

\raggedbottom

\end{document}